\documentclass[12pt,leqno]{amsart}
\usepackage{amssymb,amsmath,amsthm,bm}
\usepackage{graphicx}
\usepackage{color}
 \usepackage[textsize=tiny]{todonotes}
\usepackage[normalem]{ulem}
\usepackage[bookmarksopen,bookmarksdepth=3,colorlinks,citecolor=red,pagebackref,hypertexnames=true]{hyperref}
\usepackage[msc-links,nobysame,sorted-cites,initials]{amsrefs}
\usepackage[inline]{enumitem}
\setlist[enumerate]{font=\upshape}
\usepackage{mathtools}
\mathtoolsset{showonlyrefs}
\usepackage{tikz}
\usetikzlibrary{arrows.meta,calc}

\renewcommand{\eprint}[1]{\href{https://arxiv.org/abs/#1}{arXiv:#1}}

\definecolor{darkblue}{RGB}{0,0,160}

\usepackage[lining]{libertine}
\usepackage{cabin}
\usepackage[libertine]{newtxmath}

\def\eps{\varepsilon}
\def\d{{\mathrm d}}
\def\dist{\mathrm {dist}}

\def\R {\mathbb{R}}

\def\Q {{\mathcal Q}}
\def\M {{\mathrm M}}
\def\Z {{\mathbb Z}}

\def\ind{\mathbf{1}}
\def\Span{\mathrm{span}}

\newcommand{\supp}{\operatorname{supp}}

\newcommand{\pv}{\mathop{\mathrm{p.v.}}\nolimits}
\newcommand{\cP}{\mathcal P}
\newcommand{\cW}{\mathcal W}
\newcommand{\bT}{\mathbf T}

\newcommand{\size}{\operatorname{size}}
\newcommand{\sgn}{\operatorname{sgn}}
\newcommand{\Mod}{\operatorname{Mod}}
\newcommand{\av}[2]{\langle #1\rangle_{#2}}
\newcommand{\wchi}{\chi}

   \def\XXint#1#2#3{{\setbox0=\hbox{$#1{#2#3}{\int}$}
       \vcenter{\hbox{$#2#3$}}\kern-.5\wd0}}

\makeatletter
\DeclareRobustCommand\widecheck[1]{{\mathpalette\@widecheck{#1}}}
\def\@widecheck#1#2{%
    \setbox\z@\hbox{\m@th$#1#2$}%
    \setbox\tw@\hbox{\m@th$#1%
       \widehat{%
          \vrule\@width\z@\@height\ht\z@
          \vrule\@height\z@\@width\wd\z@}$}%
    \dp\tw@-\ht\z@
    \@tempdima\ht\z@ \advance\@tempdima2\ht\tw@ \divide\@tempdima\thr@@
    \setbox\tw@\hbox{%
       \raise\@tempdima\hbox{\scalebox{1}[-1]{\lower\@tempdima\box
\tw@}}}%
    {\ooalign{\box\tw@ \cr \box\z@}}}
\makeatother

\newcounter{counter}

\numberwithin{equation}{section}
\numberwithin{counter2}{section}

\newtheorem{theorem}[counter]{Theorem}

\numberwithin{withinsub}{subsection}

\numberwithin{corollary}{counter}
\newtheorem{lemma}[subsection]{Lemma}

\newtheorem{proposition}[subsection]{Proposition}

\theoremstyle{definition}
\newtheorem{definition}[subsection]{Definition}

\newtheorem*{remark*}{Remark}
\newtheorem*{warn*}{A word of warning}

\newtheorem{remark}[subsection]{Remark}

\theoremstyle{definition}

 \theoremstyle{plain}

\numberwithin{figure}{section}
\numberwithin{table}{section}

\begin{document}

\title[Uniform bounds]{Uniform bounds for bilinear multipliers singular along a line}

  \author[F.\ Di Plinio]{Francesco Di Plinio}
\address[F.\ Di Plinio]{Dipartimento di Matematica e Applicazioni ``R.\ Caccioppoli'' \\ \newline\indent Universit\`a di Napoli ``Federico II'', Via Cintia, Monte S.\ Angelo 80126 Napoli, Italy}
\email{\href{mailto:francesco.diplinio@unina.it}{\textnormal{francesco.diplinio@unina.it}}} \thanks{The author is partially supported by the FRA 2022--2026 Program of University of Napoli Federico II, project ReSinAPAS --
Regularity and Singularity in Analysis, PDEs, and Applied Sciences. }
\thanks{The main text was submitted for publication in October 2026, and is unchanged.  Appendix~\ref{a:GL} was added in December 2026, after Grafakos and Li posted \eprint{2612.39957}.}

\subjclass{Primary: 42B20. Secondary: 42A50}
\keywords{Bilinear Hilbert transform, uniform bounds, time-frequency analysis, modulation invariance}

\begin{abstract}
We prove that the bilinear multipliers with symbols singular along a line in the class of Muscalu, Tao and Thiele, including the bilinear Hilbert transforms, map $L^{p_1}(\mathbb R)\times L^{p_2}(\mathbb R)$ into $L^p(\mathbb R)$ with bounds independent of the line, in the full open range \[1<p_1,p_2<\infty, \qquad  \frac1p=\frac1{p_1}+\frac1{p_2}<\frac32,\] provided that the line degenerates in the coordinate of one of the two inputs. In particular, this recovers the specific case of the bilinear Hilbert transforms due to Uraltsev and Warchalski. The proof combines the phase plane analysis of Muscalu, Tao and Thiele with a multi-frequency Calder\'on--Zygmund decomposition of the input below $L^2$, by Gabor projections onto the frequency bands of the trees. Its errors are controlled by a spatial separation, which grows as the sizes of the trees decrease, and by a Cotlar estimate for the truncations of a single tree sum.
\end{abstract}
\maketitle
\setcounter{tocdepth}{1}
%\tableofcontents

\section{Introduction}\label{s:intro}
This paper concerns the stability of the estimates for bilinear multiplier operators with singularity along a line in the frequency plane, in the sense of the estimates \eqref{e:symbol} below, \emph{as this singular line degenerates}. The line is \emph{degenerate} if one of the frequencies of either of the two inputs, or of the output function, vanishes identically on it. Translating the symbol along the singular line amounts to a simultaneous modulation of the inputs and the output. The symbol estimates are invariant under such translations, whence,  although an individual symbol need not be invariant, the class has modulation symmetry.  
The motivating example is the family of bilinear Hilbert transforms
\begin{equation}\label{e:bhtop}
 B_\beta(f,g)(x)\coloneqq\pv\int_\R f(x-t)\,g(x+\beta t)\,\frac{\d t}t,\qquad x\in\R,\quad \beta \in \R \setminus \{-1,0\},
\end{equation}
whose symbols $-\pi i\sgn(\xi-\beta\eta)$, in the frequencies $\xi$ of $f$ and $\eta$ of $g$, are singular along the lines $\xi=\beta\eta$. The operator $B_\beta$ maps $L^{p_1}(\R)\times L^{p_2}(\R)$ into $L^p(\R)$ when
\begin{equation}
\label{e:classicrange}
 \textstyle \frac1p=\frac1{p_1}+\frac1{p_2},\qquad  1<p_1,p_2\leq\infty, \qquad \frac23<p<\infty.
\end{equation}
This is the theorem of Lacey and Thiele \cites{LT97,LT99}. As $\beta\to0$, the singular line approaches the line $\xi=0$, on which the frequency of the input $f$ vanishes, and the operators $B_\beta$ tend to \[(f,g)\mapsto\pi Hf\cdot g,\] where $H$ is the Hilbert transform. This limit is bounded in the same range, except at $p_1=\infty$, by the boundedness of $H$ and H\"older's inequality. The bounds of \cites{LT97,LT99}, however, grow as $\beta\to0$. Bounds independent of $\beta$ are connected with Calder\'on's approach to the Cauchy integral on Lipschitz curves, see \cite{Thi02} and \cite{MTT}*{Section~1}.
If instead $\beta\to-1$, the singular line tends to $\xi+\eta=0$, where the output frequency vanishes, and $B_\beta(f,g)\to\pi H(fg)$, which is unbounded into $L^p$ for $p\leq1$ \cite{Li06}*{Section~1}. Thus, uniform bounds with $p\leq1$ require the line to degenerate in an input coordinate. Hence, this paper focuses on the degeneracy $\beta \to 0$. 

We describe the class of \cite{MTT} in its trilinear formalism, detailed in \S\ref{s:main}. Note that for nondegenerate lines, the $L^p$ theory of \eqref{e:bhtop}  \cites{LT97,LT99} extends to this class \cite{MTT-JAMS}, with bounds which grow as the line approaches a degenerate position. The focus is thus on the near degenerate case.  Let
\[
 \Gamma\coloneqq\{\xi=(\xi_1,\xi_2,\xi_3)\in\R^3:\xi_1+\xi_2+\xi_3=0\},
\]
with the measure $\d\xi\coloneqq\d\xi_1\,\d\xi_2$. Consider   trilinear forms with symbol $m \in L^\infty(\Gamma)$ 
\begin{equation}\label{e:form}
 \Lambda_m(f_1,f_2,f_3)\coloneqq \int_\Gamma m(\xi)\left(\prod_{j=1}^{3}\widehat{f_j}(\xi_j)\right)\,\d\xi ,
\end{equation}
acting on  triples $(f_1,f_2,f_3)\in\mathcal S(\R)^3$.
 Say $v\in\Gamma$ is nondegenerate if $v_i\neq0$ for $1\leq i\leq3$, and let $\Gamma'\coloneqq\Span(v)$. With the distance adapted to $v$
\[
 d_v(\xi,\zeta)\coloneqq\max_{1\leq i\leq3}\frac{|\xi_i-\zeta_i|}{|v_i|},\qquad
 d_v(\xi,\Gamma')\coloneqq\inf_{\zeta\in\Gamma'}d_v(\xi,\zeta),
\]
the class of \cite{MTT} is defined by the normalized conditions \cite{MTT}*{(7)}
\begin{equation}\label{e:symbol}
 |\partial^\alpha m(\xi)|\leq  \prod_{i=1}^3\big(|v_i|\,d_v(\xi,\Gamma')\big)^{-\alpha_i},\qquad\xi\in\Gamma\setminus\Gamma',
\end{equation}
for all partial derivatives $\partial^\alpha$ on $\Gamma$ of order $|\alpha|\leq {\mathsf{N}}$, in the sense of \S\ref{s:main}. The class order ${\mathsf{N}}$ is a large parameter, which will be allowed to depend on the exponents. We do not track this dependence. 

The conditions \eqref{e:symbol} do not change if $v$ is multiplied by a nonzero scalar.
In the coordinates $\xi_i/v_i$, in which $\Gamma'$ becomes the diagonal of $\R^3$, these are, up to constants, the usual symbol estimates of order ${\mathsf{N}}$ with respect to the distance to the diagonal. For instance, Fourier inversion gives
\[
 \int_\R B_\beta(f_1,f_2)\,f_3=-\pi i\,\Lambda_{m_\beta}(f_1,f_2,f_3),\qquad m_\beta(\xi)\coloneqq\sgn(\xi_1-\beta\xi_2),
\]
and $m_\beta$, which is constant on the two half-planes of $\Gamma\setminus\Gamma'$ for $\Gamma'$ spanned by $v_\beta\coloneqq(1,\frac1\beta,-\frac{1+\beta}\beta)$, satisfies \eqref{e:symbol} of every order.
We break the  trilinear symmetry, which can always be restored by permutation of the coordinates of $m$, by choosing to work with the  specific adjoint of \eqref{e:form}
\begin{equation}\label{e:Bm}  
 \int_\R B_m(f_1,f_2)f_3\coloneqq  \Lambda_m(f_1,f_2,f_3),\qquad f_3\in\mathcal S(\R),
\end{equation}
and focus on the input degeneracy by assuming 
\begin{equation}\label{e:vnormal}
 |v_1|=1=\min_{1\leq i\leq3}|v_i|,\qquad 2^{M_i}\coloneqq|v_i|,
\end{equation}
so that $M_1=0$, and the line $\Gamma'$ approaches the degenerate line $\Gamma\cap\{\xi_1=0\}$ as $M_2,M_3\to\infty$. We call coordinate $1$ the \emph{thin} coordinate and coordinates $2,3$ the \emph{broad} coordinates. As \[v_2+v_3=-v_1,\] we have $|2^{M_2}-2^{M_3}|\leq1$. The main result of this paper, Theorem~\ref{t:main} below, addresses the \emph{degenerate regime}
\begin{equation}\label{e:degenerate}
 \min\big\{2^{M_2},2^{M_3}\big\}\geq2^6 .
\end{equation}
In the complementary range of the parameters $M_i$, the three coordinates have comparable scales, and the nondegenerate theory of \cite{MTT-JAMS} applies. 

\begin{theorem}\label{t:main}
Let $1<p_1,p_2<\infty$ with $\frac1p\coloneqq\frac1{p_1}+\frac1{p_2}<\frac32$. There is a finite order ${\mathsf{N}}$, depending only on $p_1$ and $p_2$, with the following property. Let $v$ satisfy \eqref{e:vnormal} and \eqref{e:degenerate}, and let $m$ satisfy \eqref{e:symbol} of order ${\mathsf{N}}$. Then
\[
 \|B_m(f_1,f_2)\|_p\lesssim\|f_1\|_{p_1}\|f_2\|_{p_2},\qquad f_1,f_2\in\mathcal S(\R),
\]
with an implicit constant depending only on $p_1,p_2$.
\end{theorem}
For the Muscalu--Tao--Thiele class \eqref{e:symbol}, uniform bounds were previously known only in the local $L^2$ range \cite{MTT}. Theorem~\ref{t:main} extends the result of \cite{MTT} to the open range of exponents in \eqref{e:classicrange}, including the quasi-Banach range $\frac23<p<1$. For the class \eqref{e:symbol}, this range is sharp, up to the estimates on its boundary; see \cite{CDPO}*{Remark~1.4}. Theorem~\ref{t:main} goes beyond the highly symmetric case of the bilinear Hilbert transforms, as the symbols of the class \eqref{e:symbol} need not be invariant under translations along the singular line.
 For the bilinear Hilbert transforms, $B_\beta=-\pi i\,B_{m_\beta}$, and the vector $v_\beta$ satisfies \eqref{e:vnormal} with $2^{M_2}=\beta^{-1}$ and $2^{M_3}=1+\beta^{-1}$, and \eqref{e:degenerate} reads $\beta\leq2^{-6}$. Thus Theorem~\ref{t:main} gives the uniform bounds for $0<\beta\leq2^{-6}$. For $2^{-6}<\beta\leq1$, the three coordinates have comparable scales, and uniform bounds follow from \cites{LT97,LT99} and \cite{Li06}. Together, these give the following consequence of Theorem~\ref{t:main}, due to Uraltsev and Warchalski \cite{UW}*{Theorem~1}.

\begin{theorem}\label{t:bht}
Let $1<p_1,p_2<\infty$ with $\frac1p\coloneqq\frac1{p_1}+\frac1{p_2}<\frac32$. Then
\begin{equation}
\label{e:bhtbeta}
\sup_{0<\beta\leq1}\|B_\beta(f,g)\|_p\lesssim\|f\|_{p_1}\|g\|_{p_2},\qquad f,g\in\mathcal S(\R),
\end{equation}
with an implicit constant depending only on $p_1$ and $p_2$.
\end{theorem}

\subsection*{Previous results and perspective of this work}
The bulk of the past work on uniform estimates has addressed the family $B_\beta$ of bilinear Hilbert transforms. Thiele \cite{Thi02} proved the first bound independent of $\beta$, from $L^2\times L^2$ into the weak space $L^{1,\infty}$. Grafakos and Li \cite{GL04} proved uniform bounds as in \eqref{e:bhtbeta} in the local $L^2$ range $2<p_1,p_2,p'<\infty$, and Li \cite{Li06} in the range $1<p_1,p_2<2$, $\frac23<p<1$. Finally, the preprint \cite{UW} by Uraltsev and Warchalski contains a proof of uniform bounds for the bilinear Hilbert transforms \eqref{e:bhtop} in the full open range of \eqref{e:classicrange}. Their proof is rooted in \cite{UW}*{Theorem~3}, a uniform embedding theorem for iterated Do--Thiele outer Lebesgue spaces; it covers part of the range directly, and the rest is obtained by interpolation with the bounds of \cite{Li06}, see \cite{UW}*{Section~1}. See \cite{DoT15} for an introduction to outer Lebesgue theory in Harmonic Analysis. 

In the generality of the class \eqref{e:symbol}, Muscalu, Tao and Thiele \cite{MTT} obtained the uniform estimates of the local $L^2$ range, with a uniform estimate for paraproducts \cite{MTTP} being one of  the main new ingredients. The work of Oberlin and Thiele \cite{OT} is particularly important for the present paper. For a Walsh model of the bilinear Hilbert transforms, they proved uniform bounds in the full open range of \eqref{e:classicrange}, relying upon a Walsh analogue of the phase plane analysis of \cite{MTT} and, in addition, on a discrete version of the multi-frequency Calder\'on--Zygmund decomposition of Nazarov, Oberlin and Thiele \cite{NOT}, which originated in an extension of a lemma of Bourgain \cite{Bou89}.

The extension of the multi-frequency approach to the analysis of the \emph{Fourier phase plane}, beyond the replacement by complex exponentials of \cite{NOT}, has been a significant challenge even in contexts where no degeneracy occurs; see, for instance, the modulation invariant Carleson embeddings outside local $L^2$ \cite{DPOu} and near $L^1$ \cite{DF}, and the singular multipliers on Zygmund sets \cite{Zyg}. This article pursues the combination of the phase plane analysis of \cite{MTT} with a Gabor version of the decomposition of \cite{NOT}. Our proof borrows from past literature: in particular the model sums, the trees, the sizes and the tree estimate of \cite{MTT}, and the uniform paraproduct estimate of \cite{MTTP}. The multi-frequency wave packet projections of \S\ref{s:gabor}, built on the fixed-scale Gabor frame, are related to those appearing in \cite{Zyg}. On the other hand, the tail terms produced by the multi-frequency replacement have no counterpart in the Walsh model of \cite{OT}, and their handling is new. In particular, the estimate of \S\ref{s:singletree} adapts to the truncations of a single tree sum the classical device behind Cotlar's inequality, which compares the truncations of a singular integral with smooth cutoffs of the untruncated operator. For nondegenerate lines \cite{Lac00}, and in the Walsh model \cite{OT}, these truncations are exact cutoffs of the whole tree sum. Near  degeneracy, the comparison leaves error terms, which we control uniformly in $v$ (\S\ref{s:singletree}). The position and novelty of our Cotlar-type inequality in comparison to past analogues are discussed at length in Remark \ref{rem:cot}.

In higher dimensions, Fraccaroli, Saari and Thiele \cite{FST24} recently proved uniform bounds in the strict local $L^2$ range for a class of symbols with linear, $K$-quasiconformally embedded singularity. We expect that the replacement argument of this paper, combined with the phase space projections of \cite{FST22} and the tree selection of \cite{FST24}, extends the bounds of \cite{FST24} beyond the local $L^2$ range; this is left to future work.

\subsection*{Outline of the proof}
The core of the proof is the estimate in the strip
\begin{equation}\label{e:introstrip}
 \|B_m(f_1,f_2)\|_p\lesssim\|f_1\|_r\|f_2\|_q,\qquad r>2,\quad 1<q<2,\quad \frac1p=\frac1r+\frac1q,
\end{equation}
in which the input of a broad coordinate lies below $L^2$. By the symmetry of the form \eqref{e:form}, we may place this input in the coordinate $3$ (\S\ref{s:main}). Theorem~\ref{t:model} bounds the model forms of \cite{MTT} for $f_1\in L^r$ and $f_3\in L^q$, when $f_2$ is restricted to a major subset of a given set, and a restricted variant of the argument moves $f_1$ below $L^2$ as well (Theorem~\ref{t:thin}). Theorem~\ref{t:main} follows from these estimates by duality and interpolation (\S\ref{s:proof} and Figure~\ref{f:regions}).  When the thin input lies below $L^2$, and in particular when both inputs do, it rests on Theorem~\ref{t:thin}, and not on the estimate of \cite{Li06}, which concerns the family \eqref{e:bhtop}.

The proof of Theorem~\ref{t:model} builds upon the phase plane analysis of \cite{MTT}. The tri-tiles are selected into forests ${\mathcal{F}_k}$, $k\geq0$, on which the size of $f_1$ is $O(2^{-k})$, and whose tops satisfy a packing condition with constant $2^{2k}$. On each forest, the tree estimates add up to a bound with $f_3$ in a Lorentz space $L^{p_\gamma,1}$, $p_\gamma$ slightly larger than $2$ (\S\ref{s:exceptional}). An input $f_3\in L^q$, $q<2$, does not lie in such a space. In the broad coordinates, a tri-tile $P$ acts at the spatial scale $2^{-M_3}\ell(I_P)$, much finer than its interval $I_P$, and the sizes of $f_3$ are not controlled by its averages in $L^1$ uniformly in $v$. The new part of the argument is the replacement of $f_3$ on its exceptional sets, which rests on three tools.

\subsubsection*{Gabor projections.} At level $k$, $f_3$ is bounded by $2^{\eps k}$ times a constant outside an exceptional set ${G_k}$, and the forest estimate applies to this part. On each Whitney interval $H$ of ${G_k}$, the piece $f_3\ind_H$ is replaced by its wave packet projection at the scale $\ell(H)$ onto the frequency bands of the trees of ${\mathcal{F}_k}$ which see $H$ (\S\ref{s:level}). These projections are not idempotent, but they reproduce exactly the functions with Fourier support in the bands. Hence the replacement is exact on the tri-tiles of these trees which are \emph{coarse} for $H$, namely those whose broad spatial scale is at least $\ell(H)$, that is
\[
 2^{-M_3}\ell(I_P)\geq\ell(H).
\]
The projections lie in $L^2$, at the cost of the power $\frac1q-\frac12$ of the number of their frequency bins, which is controlled by the overlap of the tops, $O(2^{2k})$ on average. As the size of $f_1$ is $O(2^{-k})$, the forest estimate bounds the contribution of the projections by a constant times
\begin{equation}\label{e:schematic}
 2^{-k}\big(2^{2k}\big)^{\frac1q-\frac12}=2^{-(2-\frac2q)k},
\end{equation}
up to small losses (Proposition~\ref{p:level}).

\subsubsection*{Separation.} The errors of the replacement are controlled by spatial separation (\S\ref{s:replacement}). The neighborhoods of width $2^{\eps k}\ell(H)$ of the Whitney intervals $H$ of ${G_k}$ are removed from the support of $f_2$. Their total measure is finite, as $|{G_k}|$ decays like $2^{-q\eps k}$, while the separation produces large powers of $2^{-\eps k}$, which pay for crude summations over the trees of ${\mathcal{F}_k}$.

\subsubsection*{A Cotlar estimate.} The one error which is not localized near the sets ${G_k}$ pairs the tails of the projections with the tri-tiles of each tree which are \emph{fine} for $H$, namely those at the unboundedly many scales \[\ell(I_P)<2^{M_3}\ell(H).\] As this truncation level depends on $H$, we control the error by a Cotlar estimate for the maximal truncation of a single tree sum (\S\ref{s:singletree}). Its uniformity in $v$ rests on the uniform paraproduct estimate of \cite{MTTP} and on freezing the broad symbols in the low-pass parts of the truncations: the intermediate scales, whose number grows with $M_3$, then collapse into a single block of Littlewood--Paley pieces of one function.

\subsubsection*{Delayed selection.} This part of the argument is more classical, and is needed only for Theorem~\ref{t:thin}. Let $|f_1|\leq\ind_{E_1}$ with $|E_1|\leq1$, normalized as $|E_1|^{-\frac1r}f_1$, with $r$ close to $2$. Its sizes are controlled by averages in $L^1$ (Lemma~\ref{l:initialsize}), and, as the averages of $\ind_{E_1}$ in $L^1$ are the squares of those in $L^2$, they are $O(|E_1|^{\frac1r})$ away from an exceptional set; compare the remark following \cite{MTT}*{Proposition~6.3}. Hence the selection starts late: the forests ${\mathcal{F}_k}$ with $2^k$ below a small multiple of $|E_1|^{-\frac1r}$ are empty, and the remaining levels contribute $|E_1|^{\frac1r(2-\frac2q)}$, up to small losses, by \eqref{e:schematic}. With the normalization, the exponent of $|E_1|$ tends to $\frac32-\frac1q$ as $r\to2$ and the losses vanish, which gives Theorem~\ref{t:thin}.

\subsection*{Structure of the paper}
The conventions on the symbols and the model estimates are stated in \S\ref{s:main}, and the notation is collected in \S\ref{s:prelim}. The model of \cite{MTT} is recalled in \S\ref{s:model} and \S\ref{s:trees}, and its numbered statements are cited with precise references; \S\ref{s:trees} also states a Cotlar estimate for tree sums, Proposition~\ref{p:stm}. The exceptional sets, the forests and the forest estimate are introduced in \S\ref{s:exceptional}. Section~\ref{s:level} introduces the replacement, states the level estimate, Proposition~\ref{p:level}, and deduces Theorems~\ref{t:model} and~\ref{t:thin}. The wave packet projections are realized in the Gabor frame in \S\ref{s:gabor}, the level estimate is proved in \S\ref{s:replacement}, and the Cotlar estimate in \S\ref{s:singletree}. Theorems~\ref{t:main} and~\ref{t:bht} are proved in \S\ref{s:proof}. Section~\ref{a:standard} contains the proofs of the known estimates, in the form needed here, which are stated in \S\S\ref{s:trees}--\ref{s:exceptional}.

\section{Conventions and model estimates}\label{s:main}
This section recalls the conventions on the class \eqref{e:symbol} and on the forms \eqref{e:form}, and states the model estimates.

The partial derivatives on $\Gamma$ in \eqref{e:symbol} are those of $m$ as a function of two of the three coordinates, the third being determined by $\xi_1+\xi_2+\xi_3=0$. We omit the coordinate at which $|v_i|$ is maximal, which is unique as $v$ is nondegenerate, and the corresponding entry of $\alpha$ is zero. With this convention, \eqref{e:symbol} is equivalent, up to constants depending on ${\mathsf{N}}$, to the isotropic symbol estimates of order ${\mathsf{N}}$, with respect to the distance to the diagonal of $\R^3$, for the function \[\eta\mapsto m(v_1\eta_1,v_2\eta_2,v_3\eta_3)\] on the plane $v_1\eta_1+v_2\eta_2+v_3\eta_3=0$. The reduction of \cite{MTT}*{Section~2} starts from a smooth extension of this function to the complement of the diagonal, with isotropic estimates of order $N^5$, which these estimates provide if ${\mathsf{N}}\geq N^5$. Here $N$ is the integer of \S\ref{ss:frequency}, chosen depending only on the exponents, in \S\ref{ss:parameters} for Theorem~\ref{t:model} and in \S\ref{ss:proofD} for Theorem~\ref{t:thin}; the models in these two theorems are those with this $N$. Thus the finite order ${\mathsf{N}}$ required by our estimates depends only on their exponents.
The coordinates of \cite{MTT}, with $n=3$, are ordered in their labeling by $|v_1|\geq\cdots\geq|v_n|=1$: our coordinate $1$ is their coordinate $n$, and every statement quoted from \cite{MTT} is translated accordingly. The degenerate regime \eqref{e:degenerate} implies \[|M_2-M_3|\leq1.\]

For $f_1,f_2\in\mathcal S(\R)$, the Fourier transform of $B_m(f_1,f_2)$ is bounded and integrable, so that $B_m(f_1,f_2)\in L^2(\R)$, and the integral \eqref{e:form} converges absolutely also for $f_3\in L^2(\R)$. The form \eqref{e:form}, the model forms of \S\ref{s:model}, and the conditions \eqref{e:symbol}, \eqref{e:vnormal} and \eqref{e:degenerate} are symmetric in the broad coordinates $2$ and $3$. Thus the estimates for these forms, uniform in $v$ and $m$, are not affected by the exchange of $f_2$ and $f_3$. In the model estimates below and in their proofs, $f_3$ is the input below $L^2$ and $f_2$ is the restricted function.

The strip estimate \eqref{e:introstrip} is a consequence of the following uniform estimate for the model tri-tile forms \eqref{e:model} of \S\ref{s:model}, of restricted type in a broad entry.

\begin{theorem}\label{t:model}
Let $r>2$ and $1<q<2$. Let $E\subset\R$ be a measurable set with $|E|=1$, and let $f_1\in L^r(\R)$, $f_3\in L^q(\R)$ with $\|f_1\|_r=\|f_3\|_q=1$. There exists a measurable set $E'\subset E$ with $|E'|\geq\frac12$, depending only on $r,q,E,f_1,f_3$, such that
\[
 |\Lambda_{\mathbf P}(f_1,f_2,f_3)|\lesssim1\qquad\text{whenever }|f_2|\leq\ind_{E'},
\]
for every $v$ as in Theorem~\ref{t:main} and every model. The implicit constant depends only on $r$ and $q$.
\end{theorem}
The set $E'$ is common to all models and to all $v$. This is what allows the reduction of \cite{MTT} to pass from Theorem~\ref{t:model} to the strip estimate, Proposition~\ref{p:strip}. The second estimate is of restricted type also in the thin input, which is allowed below $L^2$.

\begin{theorem}\label{t:thin}
Let $1<q<2$ and $0<\alpha<\frac32-\frac1q$. Let $E,E_1\subset\R$ be measurable sets with $|E|=1$ and $|E_1|<\infty$, and let $f_3\in L^q(\R)$ with $\|f_3\|_q=1$. There exists a measurable set $E'\subset E$ with $|E'|\geq\frac12$, depending only on $q,\alpha,E,E_1,f_3$, such that
\[
 |\Lambda_{\mathbf P}(f_1,f_2,f_3)|\lesssim|E_1|^\alpha\qquad\text{whenever }|f_1|\leq\ind_{E_1}\text{ and }|f_2|\leq\ind_{E'},
\]
for every $v$ as in Theorem~\ref{t:main} and every model. The implicit constant depends only on $q$ and $\alpha$.
\end{theorem}
With $\alpha=\frac1{p_1}$, Theorem~\ref{t:thin} concerns the thin input in $L^{p_1}(\R)$ with \[\textstyle \frac1{p_1}+\frac1q<\frac32,\] including exponents $p_1<2$. It yields the estimates for the operators $B_m$ in the region \[\textstyle\frac12<\frac1{p_1},\qquad \frac12<\frac1{p_2}, \qquad \frac1p<\frac32,\]see Proposition~\ref{p:strip}. Theorems~\ref{t:model} and~\ref{t:thin} are proved in \S\S\ref{ss:proofB}--\ref{ss:proofD}, from the level estimate of \S\ref{s:level}, which is proved in \S\S\ref{s:level}--\ref{s:singletree} and in \S\ref{a:standard}. The proof of Theorem~\ref{t:thin} runs the argument of Theorem~\ref{t:model} for the inputs $|E_1|^{-\frac1r}u$ with $|u|=\ind_{E_1}$, and with $r$ close to $2$, and the parameters of \S\ref{ss:parameters} adjusted, if $|E_1|\leq1$.

\section{Notation and preliminaries}\label{s:prelim}
\subsection{Notation}\label{ss:notation}
We only discuss the items which are nonstandard or not immediately intuitive. Two intervals are called disjoint if they intersect at most in an endpoint. For an interval $I$ and $A>0$, $AI$ is the interval with the same center as $I$ and length $A\ell(I)$. We use the weight of \cite{MTT}*{Section~5}
\[
 \wchi_I(x)\coloneqq\left(1+\frac{\dist(x,I)}{\ell(I)}\right)^{-1}, \qquad x \in \mathbb R,
\]
though we drop the tilde. A bump function \emph{adapted} to an interval $I$ is a function $\varphi_I\in \mathcal C^K(\R)$, supported in $I$, whose $k$-th derivative is bounded by $\ell(I)^{-k}$ for $0\leq k\leq K$, where $K$ is a large order, fixed in \S\ref{ss:frequency}.
 The Fourier transform is
\[
 \widehat f(\xi)\coloneqq\int_\R f(x)e^{-2\pi ix\xi}\,\d x .
\]
For a bounded function $m$ on $\R$, $T_m$ is the Fourier multiplier with symbol $m$, that is, $\widehat{T_mf}=m\widehat f$, and $\Mod_\xi f(x)\coloneqq e^{2\pi i\xi x}f(x)$. We write $\langle f,g\rangle\coloneqq\int_\R f\,\overline g$.

Hereafter, $\M$ is the uncentered Hardy--Littlewood maximal function, and $\M_pf\coloneqq(\M|f|^p)^{\frac1p}$. The notation for averages is
\[
 \av{f}{p,I}\coloneqq\Big(\frac1{|I|}\int_I|f|^p\Big)^{\frac1p}, \qquad
 \av{f}{p,I,\pm D}\coloneqq\Big(\frac1{|I|}\int_\R\big|\wchi_I^{\pm D}f\big|^p\Big)^{\frac1p}, \qquad 0<p<\infty,\quad D\geq0,
\]
with the usual modification $\av{f}{\infty,I,\pm D}\coloneqq\|\wchi_I^{\pm D}f\|_\infty$ for $p=\infty$, and we write $\av{f}{p,I,\pm}\coloneqq\av{f}{p,I,\pm10}$. The tailed averages $\av{f}{p,I,+D}$ and the localized averages $\av{f}{p,I,-D}$ are variants of those of \cite{Zyg}; the latter are finite only if $f$ decays rapidly away from $I$. Outside the interval $(2^{m+1}+1)I$, which contains $3I$ and has length at most $2^{m+2}\ell(I)$, the weight $\wchi_I$ is at most $2^{-m}$. Summing over $m\geq0$, we obtain
\begin{equation}\label{e:tailmax}
 \av{f}{p,I,+D}\lesssim_{D,p}\inf_{3I}\M_pf,\qquad 1\leq p<\infty,\quad Dp>1 .
\end{equation}
In particular, \[\left|\int_\R\wchi_I^Dh \right|\lesssim_D\int_I\M h, \qquad D>1.\] By duality and the maximal theorem, for every countable collection $\mathcal I$ of intervals and $a_I\geq0$,
\begin{equation}\label{e:dualmax}
 \Big\|\sum_{I\in\mathcal I}a_I\wchi_I^D\Big\|_p\lesssim_{D,p}\Big\|\sum_{I\in\mathcal I}a_I\ind_I\Big\|_p,\qquad 1<p<\infty,\quad D>1 .
\end{equation}
For $1<p<\infty$ we use the Lorentz norm and the weak quasi-norm
\[
 \|h\|_{p,1}\coloneqq p\int_0^\infty|\{|h|>t\}|^{\frac1p}\,\d t,\qquad
 \|u\|_{p',\infty}\coloneqq\sup_{t>0}t\,|\{|u|>t\}|^{\frac1{p'}} .
\]
As $\|h\|_{p,1}=\int_0^\infty s^{\frac1p-1}h^*(s)\,\d s$, where $h^*$ is the decreasing rearrangement of $h$, $\|\cdot\|_{p,1}$ is a norm, and
\[
 \Big\|\sum_n|h_n|\Big\|_{p,1}\leq\sum_n\|h_n\|_{p,1}
\]
for countable families. The layer cake formula gives
\begin{equation}\label{e:lorentzholder}
 \int_\R|uh|\leq \|u\|_{p',\infty}\|h\|_{p,1}.
\end{equation}

An open set $F\subsetneq\R$ with $|F|<\infty$ has the \emph{Whitney partition} $\cW(F)$, the collection of the maximal dyadic intervals $H$ with $7H\subset F$. The intervals of $\cW(F)$ are pairwise disjoint and cover $F$, and
\[
 15H\not\subset F\quad(H\in\cW(F)),\qquad \sum_{H\in\cW(F)}\ind_{3H}\leq 9 .
\]
In particular, $\av{f}{q,H}\lesssim\lambda$ for $H\in\cW(\{\M_qf>\lambda\})$. The choice of these constants is not important.

 Generic constants $C$ and implicit constants in $\lesssim$ are termed \emph{admissible} when they depend only on the exponents, on the parameters of \S\ref{ss:frequency}, and on those introduced in \S\ref{s:exceptional}, except the height $\Theta$. In particular, admissible constants never depend  on the vector $v$ of \S\ref{s:intro}, on the model, or on the functions involved. The sign $\lesssim_a$ indicates an implicit dependence on the parameter $a$, and $A\simeq B$ means $A\lesssim B\lesssim A$.

\subsection{Almost orthogonality and a Gabor frame}\label{ss:frame}
We use two facts from \cite{Zyg}*{Section~3.1}. The first is the almost orthogonality of functions localized near disjoint intervals \cite{MTT}*{Lemma~5.1}, in the form of \cite{Zyg}*{Lemma~3.1.2}.

\begin{lemma}\label{l:disjoint}
Let $\mathcal H$ be a finite collection of pairwise disjoint intervals, and let $F_H\in L^2(\R)$ for $H\in\mathcal H$. Then
\[
 \Big\|\sum_{H\in\mathcal H}F_H\Big\|_2\lesssim\Big(\sum_{H\in\mathcal H}|H|\Big)^{\frac12}\sup_{H\in\mathcal H}\av{F_H}{2,H,-} .
\]
\end{lemma}

The second is a fixed-scale Gabor frame. Let $\vartheta$ be a Schwartz function with
\[
 \supp\widehat\vartheta\subset[0,1],\qquad \sum_{\nu\in\Z}\Big|\widehat\vartheta\Big(\xi-\frac \nu2\Big)\Big|^2=1,\qquad\xi\in\R,
\]
as in \cite{Zyg}*{(3.1)}. For an interval $I$ with center $c_I$ and $\nu\in\Z$, the $L^1$-normalized wave packet
\[
 \vartheta_{I,\nu}(x)\coloneqq\frac1{|I|}\,e^{\pi i\nu\frac{x-c_I}{\ell(I)}}\,\vartheta\Big(\frac{x-c_I}{\ell(I)}\Big)
\]
has Fourier support in $\ell(I)^{-1}[\frac \nu2,\frac \nu2+1]$. Let $\mathcal D_m$ be the collection of dyadic intervals of length $2^{-m}$. By \cite{Zyg}*{(3.2)}, for every $m\in\Z$ and $f\in L^2(\R)$,
\begin{equation}\label{e:frame}
 f=\sum_{I\in\mathcal D_m}\sum_{\nu\in\Z}|I|\,\langle f,\vartheta_{I,\nu}\rangle\,\vartheta_{I,\nu}\qquad\text{in }L^2(\R).
\end{equation}

\section{The model}\label{s:model}
Our estimates concern the discrete model of \cite{MTT}*{Sections~2--3}. This section defines its elements and the model form \eqref{e:model}.

\subsection{Frequency boxes}\label{ss:frequency}
Fix
\[
 C_0\coloneqq2^{100},\qquad J\coloneqq2^{C_0},
\]
and a large integer $N$, as in \cite{MTT}*{Section~2} with $n=3$. The bump functions of the model have order $K\coloneqq N^3$, as in \cite{MTT}*{Section~2}. For a box $Q=Q_1\times Q_2\times Q_3\subset\R^3$ we write
\[
 \mathsf Q\coloneqq v^{-1}Q\coloneqq v_1^{-1}Q_1\times v_2^{-1}Q_2\times v_3^{-1}Q_3
\]
for the normalized box, and similarly $\mathsf Q'\coloneqq v^{-1}Q'$. The map $\xi\mapsto v^{-1}\xi$ takes $\Gamma'$ onto the diagonal of $\R^3$. The normalized boxes carry a tilde in \cite{MTT}; we use a sans-serif letter instead, for typographical reasons.

\begin{definition}\label{d:model}
A \emph{model} consists of
\begin{enumerate}[label=(\arabic*),leftmargin=2em]
\item a finite collection $\Q$ of boxes $Q\subset\R^3$ such that each $\mathsf Q$ is a cube of side length $\ell(\mathsf Q)=2^{Jj_Q}$, with $j_Q\in\Z$;
\item for each $Q\in\Q$ and $1\leq i\leq3$, an interval $\overline{\mathsf Q}_i$ with $1000\mathsf Q_i\subset\overline{\mathsf Q}_i\subset1020\mathsf Q_i$;
\item for each $Q\in\Q$ and $1\leq i\leq3$, a Fourier multiplier $\pi_{Q_i}$ whose symbol is a bump function adapted to $Q_i$;
\item an integer $k_0$, which confines the intervals of the tri-tiles of \S\ref{ss:tiles} to $[-2^{Jk_0},2^{Jk_0}]$,
\end{enumerate}
such that, for all $Q,Q'\in\Q$ and $1\leq i,i'\leq3$,
\begin{enumerate}[label=(\alph*),leftmargin=2em]
\item\label{i:whitney} $\bigcap_{l=1}^3C_0\mathsf Q_l=\varnothing$ and $\bigcap_{l=1}^34C_0\mathsf Q_l\neq\varnothing$;
\item\label{i:sparse} if $j_Q=j_{Q'}$ and $\mathsf Q_i\neq\mathsf Q_i'$, then $\dist(\mathsf Q_i,\mathsf Q_i')\geq2^J\ell(\mathsf Q)$;
\item\label{i:sparse2} if $\mathsf Q_i=\mathsf Q_i'$, then $Q=Q'$;
\item\label{i:gooddyadic} if $j_Q<j_{Q'}$ and $10\overline{\mathsf Q}_i\cap\overline{\mathsf Q}{}'_{i'}\neq\varnothing$, then $10\overline{\mathsf Q}_l\subset\overline{\mathsf Q}{}'_{i'}$ for $1\leq l\leq3$.
\end{enumerate}
\end{definition}
Condition (a) says that the normalized boxes are Whitney cubes for the diagonal \cite{MTT}*{(10)--(11)}. Conditions (b) and (c) are the sparseness conditions \cite{MTT}*{(14)--(15)}. The remaining one, \cite{MTT}*{(13)}, holds because the side lengths are integer powers of $2^J$. Condition (d) is the good dyadic property \cite{MTT}*{Lemma~2.2}. The cubes $\mathsf Q$ and the intervals $\overline{\mathsf Q}_i$ live in the normalized coordinates, where intervals of different coordinates can be compared.

The boxes $Q\in\Q$ are the \emph{frequency boxes} of the model, and $j_Q$ is the \emph{frequency parameter} of $Q$. Thus $\ell(Q_i)=2^{M_i+Jj_Q}$. In the reduction of \cite{MTT}*{Section~2}, the frequency parameters of a sparse collection lie in a fixed translate $\frac cJ+\Z$ of $\Z$, with an integer $0\leq c<J$; as in \cite{MTT}*{p.~263}, we take $c=0$ for notational convenience, since the general case is identical.

\subsection{Tiles and the model form}\label{ss:tiles}
A \emph{tri-tile} {\cite{MTT}*{Definition~3.1}} is a triple $P=(P_1,P_2,P_3)$ of rectangles $P_i=I_P\times\omega_{P_i}$, where \[Q_P\coloneqq\omega_{P_1}\times\omega_{P_2}\times\omega_{P_3}\in\Q\] and $I_P$ is a dyadic interval with $\ell(I_P)=2^{-Jj_P}$, $j_P\coloneqq j_{Q_P}$. The rectangle $P_i$ is the \emph{$i$-tile} of $P$; its area is $\ell(I_P)\ell(\omega_{P_i})=2^{M_i}$.
We write $\pi_{P_i}\coloneqq\pi_{(Q_P)_i}$ and $\overline\omega_{P_i}\coloneqq\overline{\mathsf Q}_i$, where $\mathsf Q=v^{-1}Q_P$. 
Let $\eta$ be a positive function with   
\begin{equation}\label{e:eta} \int\eta=1, \qquad  \supp\widehat\eta\subset[-2^{-2J},2^{-2J}], 
 \qquad \eta \simeq \chi_{[-1,1]}^{N^2}. 
\end{equation}
For $j\in\Z$ and a measurable set $E\subset\R$ let
\[
 \eta_j(x)\coloneqq2^{Jj}\eta(2^{Jj}x),\qquad \chi_{E,j}\coloneqq\ind_E*\eta_j ,
\]
which corrects a misprint in the display preceding \cite{MTT}*{(17)}. Then, as in \cite{MTT}*{(17)--(19)},
\begin{equation}\label{e:chiadd} \begin{split}
&\supp\widehat{\chi_{E,j}}\subset[-2^{Jj-2J},2^{Jj-2J}],  \\
&\chi_{E,j}=\sum_{\alpha}\chi_{E_\alpha,j}\quad\text{if }E=\textstyle\bigsqcup_\alpha E_\alpha, \\ &
 \sum_{I \in \mathcal D_{Jj}}\chi_{I,j}=1, 
 \\ & |\chi_{E,j}(x)-\ind_E(x)|\lesssim\big(1+2^{Jj}\dist(x,\partial E)\big)^{-N^2+1}.
 \end{split}
\end{equation}
Let $\mathbf P$ be the set of tri-tiles $P$ with $I_P\subset[-2^{Jk_0},2^{Jk_0}]$, which is finite since $\Q$ is. For $\cP\subset\mathbf P$, the \emph{model form} is
\begin{equation}\label{e:model}
 \Lambda_\cP(f_1,f_2,f_3)\coloneqq\sum_{P\in\cP}\int_\R\chi_{I_P,j_P}(x)\prod_{i=1}^3\pi_{P_i}f_i(x)\,\d x .
\end{equation}
The forms \eqref{e:model} are the object of our estimates. The constants of these estimates are admissible: in particular, they do not depend on the model or on $v$ subject to \eqref{e:degenerate}. By the reduction of \cite{MTT}*{Sections~2--3}, such uniform estimates for the forms $\Lambda_{\mathbf P}$ imply the corresponding estimates for the forms \eqref{e:form} with symbols satisfying \eqref{e:symbol}.

\section{Trees, sizes and tree estimates}\label{s:trees}
This section recalls the trees and sizes of \cite{MTT}*{Sections~4, 6, 9, 10} and the estimates imported from \cites{MTT,MTTP}, and states a new Cotlar estimate for tree sums, which is proved in \S\ref{s:singletree}.

\subsection{Trees}
A dyadic interval is \emph{$J$-dyadic} if its length is $2^{Jj}$ for some $j\in\Z$; the intervals $I_P$ are $J$-dyadic. Each $\xi\in\Gamma'$ is a multiple of $v$, and we write $\xi=t_\xi v$ with $t_\xi\in\R$. Thus $v^{-1}\xi=(t_\xi,t_\xi,t_\xi)$: the three normalized coordinates of $\xi$ coincide with $t_\xi$.

For $\xi\in\Gamma'$, a $J$-dyadic interval $I$ and $1\leq i\leq3$, let $\omega_{i,\xi,I}$ be the interval of center $\xi_i$ and length $2^{M_i}\ell(I)^{-1}$, and let $\overline\omega_{\xi,I}$ be the interval of center $t_\xi$ and length $1000\,\ell(I)^{-1}$. Thus $\omega_{i,\xi,I}$ has the length of the frequency intervals $\omega_{P_i}$ of the tri-tiles with $\ell(I_P)=\ell(I)$. Like the intervals $\overline\omega_{P_i}$, the interval $\overline\omega_{\xi,I}$ lies in the normalized coordinates of \S\ref{ss:frequency}.

\begin{definition}[{\cite{MTT}*{Definitions~4.1, 4.3, 4.13}}]\label{d:tree}
For tri-tiles $P,P'$ we write $P\leq P'$ if $I_P\subset I_{P'}$ and $\overline\omega_{P_i}\supset\overline\omega_{P'_i}$ for some $1\leq i\leq3$. A nonempty set $T$ of tri-tiles is a \emph{tree} with \emph{top data} $(\xi_T,I_T)$, where $\xi_T\in\Gamma'$ and $I_T$ is $J$-dyadic, if
\[
 I_P\subset I_T\quad\text{and}\quad \overline\omega_{\xi_T,I_T}\subset\overline\omega_{P_i}\ \text{for some }1\leq i\leq3,\qquad P\in T.
\]
A tri-tile $P\in T$ is \emph{$i$-lacunary} if $(\xi_T)_i\notin2\omega_{P_i}$. For $A\subset\{1,2,3\}$, $T_A$ is the set of $P\in T$ which are $i$-lacunary exactly for $i\in A$.
\end{definition}
The relation $\leq$ is transitive \cite{MTT}*{Lemma~4.2}. For a tree $T$ we write $\omega_{i,T}\coloneqq\omega_{i,\xi_T,I_T}$ and $\Q_T\coloneqq\{Q_P:P\in T\}$, and, as in \cite{MTT}*{(21)},
\[
 E_{Q,T}\coloneqq\bigcup\{I_P:P\in T,\ Q_P=Q\},\qquad Q\in\Q_T .
\]
Two trees are \emph{distinct} if they have no tri-tile in common, and inclusions between trees refer to their tri-tiles only.

\begin{lemma}\label{l:tree}
Let $T$ be a tree.
\begin{enumerate}[label=(\roman*),leftmargin=2em]
\item For each $j\in\Z$ there is at most one $Q\in\Q_T$ with $j_Q=j$.
\item If $P\in T$ and $1\leq i\leq3$, then $\omega_{P_i}$ is contained in the interval of center $(\xi_T)_i$ and length $10C_0\,\ell(\omega_{P_i})$.
\item $T_\varnothing=\varnothing$. If $T_A\neq\varnothing$, then $T_A$ is a tree with the top data of $T$, and $E_{Q,T_A}=E_{Q,T}$ for $Q\in\Q_{T_A}$.
\end{enumerate}
\end{lemma}
\begin{proof}
Statements (i) and (iii) are \cite{MTT}*{Lemmas~4.4, 4.14, 4.15}. For (ii), let $\mathsf Q\coloneqq v^{-1}Q_P$, $\ell\coloneqq\ell(\mathsf Q)$ and $t\coloneqq t_{\xi_T}$. The tree condition gives $t\in\overline{\mathsf Q}_a\subset1020\mathsf Q_a$ for some $a$, and Definition~\ref{d:model}\ref{i:whitney} gives a point within $2C_0\ell$ of the centers of $\mathsf Q_1,\mathsf Q_2,\mathsf Q_3$. Hence every point of $\mathsf Q_i$ lies within $(4C_0+511)\ell\leq5C_0\ell$ of $t$. Multiplication by $v_i$ maps $\mathsf Q_i$ onto $\omega_{P_i}$ and $t$ to $(\xi_T)_i$, and multiplies distances by $|v_i|=\ell(\omega_{P_i})/\ell$.
\end{proof}

By Lemma~\ref{l:tree}(i), $\Q_T=\{Q^j:j\in J_T\}$, where $J_T\coloneqq\{j_Q:Q\in\Q_T\}$ and $j_{Q^j}=j$. As in \cite{MTT}*{(45)}, for $j\in J_T$ let
\begin{equation}\label{e:treecutoff}
 \wchi_j\coloneqq\chi_{E_{Q^j,T},j},\qquad \pi_{j,i}\coloneqq\pi_{Q^j_i}.
\end{equation}
Then $\supp\widehat{\wchi_j}\subset[-2^{Jj-2J},2^{Jj-2J}]$ and, by \eqref{e:chiadd},
\[
 \Lambda_T(f_1,f_2,f_3)=\sum_{j\in J_T}\int_\R\wchi_j\prod_{i=1}^3\pi_{j,i}f_i .
\]

\subsection{Convexity and greedy selection}
The trees of the proof are produced by greedy selection from convex collections.

\begin{definition}[{cf.\ \cite{MTT}*{Definition~9.1}}]\label{d:convex}
A collection $\cP\subset\mathbf P$ is \emph{convex} if
\[
 P\in\cP,\quad P'\in\mathbf P,\quad P\leq P'\quad\Longrightarrow\quad P'\in\cP .
\]
The \emph{maximal tree} in $\cP$ with top data $(\xi,I)$ is the set of all $P\in\cP$ with $I_P\subset I$ and $\overline\omega_{\xi,I}\subset\overline\omega_{P_i}$ for some $1\leq i\leq3$. A tree is \emph{convex} if it is the maximal tree with its own top data in a convex collection.
\end{definition}

\begin{definition}[{\cite{MTT}*{Definitions~4.5, 4.6}}]\label{d:greedy}
Let $\cP\subset\mathbf P$. A \emph{greedy selection process} starting from $\cP$ chooses trees $T_1,T_2,\ldots$, where $T_k$ is the maximal tree in $\cP\setminus(T_1\cup\cdots\cup T_{k-1})$ with top data $(\xi^{(k)},I^{(k)})$, and these top data are chosen iteratively. If $\cP$ is convex, a union $T_{k_1}\cup\cdots\cup T_{k_2}$ with $k_1\leq k_2$ is called a \emph{consecutive block}, with trees $T_{k_1},\ldots,T_{k_2}$.
\end{definition}

\begin{lemma}\label{l:convex}
The following statements hold.
\begin{enumerate}[label=(\roman*),leftmargin=2em]
\item If $\cP$ is convex and $T$ is the maximal tree in $\cP$ with some top data, then $\cP\setminus T$ is convex.
\item Every convex collection is of the form $\mathbf P\setminus(T_1\cup\cdots\cup T_n)$, where $T_1,\ldots,T_n$ are the trees of a greedy selection process starting from $\mathbf P$.
\item The maximal trees in $\mathbf P$ are downward closed. For $P\in\mathbf P$, let $\xi_P\in\Gamma'$ be such that $t_{\xi_P}$ is the center of $\mathsf Q_1$, where $\mathsf Q\coloneqq v^{-1}Q_P$. Then $\{P\}$ is a tree with top data $(\xi_P,I_P)$, and the maximal tree in $\mathbf P$ with these top data is $\{P'\in\mathbf P:P'\leq P\}$.
\end{enumerate}
\end{lemma}
\begin{proof}
We first prove (iii). Let $D$ be the maximal tree in $\mathbf P$ with top data $(\xi,I)$. Then $D$ is downward closed. Indeed, if $P'\leq P\in D$ and $P'\neq P$, then $j_{P'}>j_P$ by Definition~\ref{d:model}\ref{i:sparse}--\ref{i:sparse2}, and $\overline\omega_{P'_a}\supset\overline\omega_{P_a}$ for some $a$; Definition~\ref{d:model}\ref{i:gooddyadic} gives $\overline\omega_{P'_a}\supset\overline\omega_{P_l}$ for $1\leq l\leq3$, so that $P'\in D$. Now let $P\in\mathbf P$, $\mathsf Q\coloneqq v^{-1}Q_P$, and let $\xi_P\in\Gamma'$ be such that $t_{\xi_P}$ is the center of $\mathsf Q_1$; then $\overline\omega_{\xi_P,I_P}=1000\mathsf Q_1\subset\overline\omega_{P_1}$. We claim that the maximal tree in $\mathbf P$ with top data $(\xi_P,I_P)$ is $\{P'\in\mathbf P:P'\leq P\}$. It contains this set, being downward closed. Conversely, let $P'$ be one of its elements, so that $1000\mathsf Q_1\subset\overline\omega_{P'_b}$ for some $b$. If $j_{P'}>j_P$, Definition~\ref{d:model}\ref{i:gooddyadic} gives $\overline\omega_{P_b}\subset\overline\omega_{P'_b}$, that is, $P'\leq P$. If $j_{P'}=j_P$, then $I_{P'}=I_P$, and the center of $\mathsf Q_1$ lies within $10\ell(\mathsf Q)$ of the center of $\mathsf Q'_b$, where $\mathsf Q'\coloneqq v^{-1}Q_{P'}$; by Definition~\ref{d:model}\ref{i:whitney}, it lies within $(4C_0+10)\ell(\mathsf Q)$ of the center of $\mathsf Q'_1$, and $P'=P$ by Definition~\ref{d:model}\ref{i:sparse}--\ref{i:sparse2}. 

For (i), $T=\cP\cap D$, where $D$ has the top data of $T$; if $P\in\cP\setminus T$ and $P\leq P'$, then $P'\in\cP$ by convexity, and $P'\notin D$, otherwise $P\in D$. For (ii), let $\cP$ be convex. Then $\mathbf P\setminus\cP$ is downward closed, and it is the union of the sets $\{P'\leq P\}$ with $P$ maximal in $\mathbf P\setminus\cP$. Selecting the maximal trees with the top data $(\xi_P,I_P)$ of these $P$, one at a time, is a greedy selection process starting from $\mathbf P$, with remainder $\cP$.
\end{proof}

In \cite{MTT}*{Definition~9.1}, convexity is defined through greedy selection processes starting from $\mathbf P$: the convex collections are the remainders $\mathbf P\setminus(T_1\cup\cdots\cup T_k)$, and the convex trees are the selected trees. Definition~\ref{d:convex} is intrinsic, and gives the same notions. Indeed, these remainders are convex by Lemma~\ref{l:convex}(i), every convex collection is such a remainder by Lemma~\ref{l:convex}(ii), and in both definitions the convex trees are the maximal trees with their own top data in convex collections. Thus the results of \cite{MTT} on convex trees and convex collections apply. In particular, convex trees have nested supports \cite{MTT}*{Lemma~4.7}, in the sense that
\[
 E_{Q,T}\supset E_{Q',T}\qquad\text{if $T$ is convex, $Q,Q'\in\Q_T$ and $j_Q<j_{Q'}$.}
\]
The greedy selection processes of the proof are concatenations of the selection passes of \S\ref{ss:passes}, which select trees of large size.

\subsection{Sizes}\label{ss:sizes}
For an interval $\omega$ and $\zeta\in\R$, let $\mathfrak M(\omega,\zeta)$ be the set of functions $m\in\mathcal C^{N^2}(\R)$ supported in $10\omega$ with
\begin{equation}\label{e:sizesymbol}
 |\partial^km(\xi)|\leq\frac{|\xi-\zeta|^{1-k}}{\ell(\omega)},\qquad\xi\in\R,\quad0\leq k\leq N^2 ;
\end{equation}
in particular $m(\zeta)=0$. For $\zeta\in\R$, $H^\pm_\zeta$ is the Fourier projection onto the half-line $\{\xi:\pm(\xi-\zeta)>0\}$.

\begin{definition}[{\cite{MTT}*{Definition~6.1, (96)}}]\label{d:size}
Let $1\leq i\leq3$ and $u\in L^2(\R)+L^\infty(\R)$. For a tri-tile $P$ and $\zeta\in\R$, and for a tree $T$, let
\begin{align}
 \|u\|_{P_i,\zeta}&\coloneqq|I_P|^{\frac12}\sup_{m\in\mathfrak M(\omega_{P_i},\zeta)}\av{T_mu}{2,I_P,+},\label{e:tilenorm}\\
 \size_i(T;u)&\coloneqq\Big(\frac1{|I_T|}\sum_{P\in T}\|u\|^2_{P_i,(\xi_T)_i}\Big)^{\frac12}+\sup_{m\in\mathfrak M(\omega_{i,T},(\xi_T)_i)}\av{T_mu}{2,I_T,+},\label{e:size}
\end{align}
and, if $u\in L^p(\R)$ for some $2\leq p<\infty$, $\size_{i,\pm}(T;u)\coloneqq\size_i(T;H^\pm_{(\xi_T)_i}u)$. For a collection $\cP$ of tri-tiles, the \emph{maximal sizes} are
\begin{equation}\label{e:maxsize}
 \mathsf s_i(\cP;u)\coloneqq\sup_{T\subset\cP}\size_i(T;u),\qquad \mathsf s_{i,\pm}(\cP;u)\coloneqq\sup_{T\subset\cP}\size_{i,\pm}(T;u),
\end{equation}
the suprema over all trees contained in $\cP$, with arbitrary top data.
\end{definition}
The maximal size $\mathsf s_i(\cP;u)$ is the quantity $\size_i^*(\cP)$ of \cite{MTT}*{(36)}. It does not increase when $\cP$ is replaced by a subcollection.
Let $\varphi$ be a smooth function supported in $\{\frac12\leq|\xi|\leq2\}$, with $\sum_{s\in\Z}\varphi(2^s\xi)=1$ for $\xi\neq0$. As in the decomposition preceding \cite{MTT}*{(106)}, every $m\in\mathfrak M(\omega,\zeta)$ has the dyadic decomposition around $\zeta$
\begin{equation}\label{e:dyadicsymbol}
 m=\sum_{s\in\Z}2^{-s}m_s,\qquad m_s\coloneqq2^s\,m\,\varphi\Big(\frac{2^s(\cdot-\zeta)}{\ell(\omega)}\Big).
\end{equation}
By \eqref{e:sizesymbol}, $m_s$ is supported in two intervals of length $\simeq2^{-s}\ell(\omega)$, at distance $\simeq2^{-s}\ell(\omega)$ from $\zeta$, and $|\partial^km_s|\lesssim(2^{-s}\ell(\omega))^{-k}$ for $0\leq k\leq N^2$. If $10\omega\subset\{|\xi-\zeta|\leq6C_0\ell(\omega)\}$, then $m_s=0$ unless $2^{-s}\leq12C_0$.

The sizes and the signed sizes satisfy
\begin{equation}\label{e:signedsizes}
 \mathsf s_{i,\pm}\lesssim \mathsf s_i\leq \mathsf s_{i,+}+\mathsf s_{i,-},
\end{equation}
compare the display following \cite{MTT}*{(96)}. The second bound is the triangle inequality. For the first, let $m\in\mathfrak M(\omega,\zeta)$, and let $\theta$ be a smooth function with $\theta=0$ on $(-\infty,1]$ and $\theta=1$ on $[2,\infty)$. For $\kappa>0$, the function $m\,\theta((\cdot-\zeta)/\kappa)$ is a constant multiple of a function of $\mathfrak M(\omega,\zeta)$. Its difference with $m\ind_{(\zeta,\infty)}$ is the sum of the functions $2^{-s}m_s(\theta((\cdot-\zeta)/\kappa)-\ind_{(\zeta,\infty)})$ with $2^{-s}\ell(\omega)<4\kappa$, whose kernels have $L^1$ norms $\lesssim2^{-s}$; hence the multiplier with this symbol has norm $\lesssim\kappa/\ell(\omega)$ on $L^2(\R)$ and on $L^\infty(\R)$. Letting $\kappa\to0$, we obtain $\|H^+_\zeta u\|_{P_i,\zeta}\lesssim\|u\|_{P_i,\zeta}$, and the same argument applies to $H^-_\zeta$ and to the second summand in \eqref{e:size}.

\begin{remark}\label{r:modulation}
Let $\zeta\in\Gamma'$. Translate the frequency boxes by $-\zeta$, the intervals $\overline{\mathsf Q}_i$ by $-t_\zeta$, and the symbols of the multipliers $\pi_{Q_i}$ accordingly. As the normalized coordinates are translated along the diagonal, this gives a model, with the same relation $\leq$, hence the same convex collections and convex trees; a tree with top data $(\xi,I)$ becomes a tree with top data $(\xi-\zeta,I)$, with the same sets $T_A$. If each $f_i$ is replaced by $\Mod_{-\zeta_i}f_i$, the sizes and the forms $\Lambda_\cP$ do not change, as $\zeta_1+\zeta_2+\zeta_3=0$.
\end{remark}

\begin{lemma}[{\cite{MTT}*{(39), Proposition~6.3}}]\label{l:sizebounds}
Let $1\leq i\leq3$ and $u\in L^2(\R)+L^\infty(\R)$.
\begin{enumerate}[label=(\roman*),leftmargin=2em]
\item If $T$ is a tree, $P\in T$, $\zeta\in\R$ and $m\in\mathfrak M(\omega_{P_i},\zeta)$, then $\av{T_mu}{2,I_P,+}\lesssim \mathsf s_i(T;u)$.
\item $\mathsf s_i(\mathbf P;u)\lesssim\|u\|_\infty$.
\end{enumerate}
\end{lemma}

\subsection{Selection passes}\label{ss:passes}
The selection passes of \cite{MTT}*{Section~10} remove the trees of large size one at a time, in the order of their top frequencies.

\begin{definition}\label{d:pass}
Let $1\leq i\leq3$, $u\in L^p(\R)$ for some $2\leq p<\infty$, $\tau>0$, let $\pm$ be a sign, and let $\cP\subset\mathbf P$. The \emph{selection pass} at threshold $\tau$ starting from $\cP_0\coloneqq\cP$ chooses trees $T_1,T_2,\ldots$ as follows. If $\cP_n$ contains a tree $T$ with $\size_{i,\pm}(T;u)\geq\tau$, choose such a tree with $\pm(\xi_T)_i$ maximal, let $T_{n+1}$ be the maximal tree in $\cP_n$ with  top data $(\xi_T, I_T)$, and set $\cP_{n+1}\coloneqq\cP_n\setminus T_{n+1}$. Otherwise the pass stops, with \emph{final collection} $\cP_n$.
\end{definition}
The maximum exists by compactness, as in \cite{MTT}*{Section~10}, as $p<\infty$ makes $\size_{i,\pm}(T;u)$ small when $|I_T|$ is large and the tri-tiles of $T$ are fixed. Each $T_{n+1}$ contains the chosen tree $T$, so that $\size_{i,\pm}(T_{n+1};u)\geq\tau$, and the top frequencies $\pm(\xi_{T_n})_i$ do not increase with $n$. A selection pass is a greedy selection process starting from $\cP$; if $\cP$ is convex, its trees and its final collection are convex, by Lemma~\ref{l:convex}(i). The total length of the tops of the selected trees is controlled by the following $L^2$ estimate.

\begin{proposition}[{cf.\ \cite{MTT}*{Proposition~10.1}}]\label{p:selection}
Let $1\leq i\leq3$, $u\in L^2(\R)$, $\tau>0$, let $\pm$ be a sign, and let $\cP\subset\mathbf P$ with $\mathsf s_{i,\pm}(\cP;u)\leq2\tau$. The trees $\bT$ of the selection pass at threshold $\tau$ starting from $\cP$ satisfy
\[
 \sum_{T\in\bT}|I_T|\lesssim\frac{\|u\|_2^2}{\tau^2},
\]
and the final collection $\cP'$ satisfies $\mathsf s_{i,\pm}(\cP';u)<\tau$.
\end{proposition}
\begin{proof}
The second statement is the stopping rule of the pass. In \cite{MTT}*{Proposition~10.1}, the collection $\cP$ is convex, the threshold is $\tau=2^{\frac{m-1}2}\|u\|_2$ with $m\in\Z$, and the initial bound is $\mathsf s_{i,\pm}(\cP;u)<2^{\frac m2}\|u\|_2$. Its proof applies to our setting, as it only uses the following properties of the selected trees $T$. First, $\size_{i,\pm}(T;u)\geq\tau$ and $\mathsf s_{i,\pm}(T;u)\leq2\tau$. The latter gives \cite{MTT}*{(105)}, through the signed version of \cite{MTT}*{(39)}, which has the same proof: for $P\in T$ with $(\xi_T)_i\in100\,\omega_{P_i}$, the set $\{P\}$ is a tree with top frequency $\xi_T$ and a top of length $2^J|I_P|$, while $H^\pm_{(\xi_T)_i}$ is $0$ or the identity on $10\,\omega_{P_i}$ if $(\xi_T)_i\notin100\,\omega_{P_i}$. Second, the trees are selected in the order of their top frequencies, and each $T$ is maximal in the collection from which it is selected, which contains the tri-tiles of the trees selected after $T$; the proofs of the disjointness properties of \cite{MTT}*{Lemmas~4.16--4.18} only use these facts. Third, for each length $t$, the intervals $I_P$ of the tri-tiles $P\in T$ with $\ell(I_P)=t$ are pairwise disjoint and contained in $I_T$, which is used in the summation following \cite{MTT}*{(109)}. The third property holds for every tree, by Lemma~\ref{l:tree}(i), as distinct tri-tiles with the same box have distinct intervals. Convexity of $\cP$ is only used in \cite{MTT} to make the selected trees convex.
\end{proof}

The selection passes are concatenated as follows. By \eqref{e:signedsizes}, there is an admissible constant $C_2\geq1$ such that $\mathsf s_{i,\pm}\leq C_2\mathsf s_i$ for $1\leq i\leq3$, all collections and all $u\in L^p(\R)$, $2\leq p<\infty$. We fix an integer $l_0$ with $2^{l_0}\geq8C_2$.

\begin{definition}\label{d:reduction}
Let $1\leq i\leq3$, $u\in L^p(\R)$ for some $2\leq p<\infty$, $\sigma>0$, and let $\cP\subset\mathbf P$ with $\mathsf s_i(\cP;u)\leq\sigma$. The \emph{reduction step} at level $\sigma$ starting from $\cP$ consists of the selection passes at the thresholds $\tau_l\coloneqq C_2\sigma2^{-l}$, $1\leq l\leq l_0$, with the signs $+$ and $-$, in the order $(\tau_1,+),(\tau_1,-),(\tau_2,+),\ldots,(\tau_{l_0},-)$, each starting from the final collection of the previous one.
\end{definition}
Each pass of a reduction step starts from a collection whose signed size, for the sign of the pass, is at most twice the threshold of the pass: for $l=1$ because $\mathsf s_{i,\pm}(\cP;u)\leq C_2\sigma$, and for $l>1$ by the stopping rule of the previous pass of the same sign, as sizes do not increase when tri-tiles are removed. Hence the final collection $\cP'$ satisfies
\begin{equation}\label{e:reduction}
 \mathsf s_i(\cP';u)\leq \mathsf s_{i,+}(\cP';u)+\mathsf s_{i,-}(\cP';u)<2\tau_{l_0}\leq\frac\sigma4 .
\end{equation}
A reduction step is a greedy selection process starting from $\cP$; if $\cP$ is convex, its trees and $\cP'$ are convex. If $u\in L^2(\R)$, Proposition~\ref{p:selection}, applied to each pass, shows that the trees $\bT$ of the reduction step satisfy
\[
 \sum_{T\in\bT}|I_T|\lesssim\frac{\|u\|_2^2}{\sigma^2}.
\]

The trees of a selection pass in the thin coordinate obey the following localized form of Proposition~\ref{p:selection}, which is proved in \S\ref{ss:packing}. For bounded $u$, it is a Carleson packing condition for the tops, as in \cite{OT}*{Lemma~2.2} and \cite{DPT}*{Lemma~5.2}; compare \cite{DF}*{Lemma~4.5} for a packing of densities localized by the maximal function.
\begin{lemma}\label{l:packing}
Let $u\in L^p(\R)$ for some $2\leq p<\infty$, $\tau>0$, let $\pm$ be a sign, and let $\cP\subset\mathbf P$ with \[\mathsf s_{1,\pm}(\cP;u)\leq2\tau.\] The trees $\bT$ of the selection pass at threshold $\tau$ starting from $\cP$, with $i=1$, satisfy, for every interval $I$,
\begin{equation}\label{e:bmo} \frac{\tau^2 }{|I|}
\sum_{\substack{T\in\bT \\ I_T\subset I}}|I_T|\lesssim\av{u}{2,I,+1}^2 \lesssim\inf_I\M\big(|u|^2\big).
\end{equation}
\end{lemma}

\subsection{Imported estimates}\label{ss:imported}
The four statements of this subsection are imported from \cites{MTT,MTTP}, in the normalization of this paper.

\begin{proposition}[{\cite{MTT}*{Proposition~1.3}, \cite{MTTP}}]\label{p:paraproduct}
Let $A_1,A_2,A_3\in\R$. For $1\leq i\leq3$ and $k\in\Z$ let $m_{k,i}$ be a bump function adapted to $\{|\xi|\leq2^{k+A_i}\}$, and suppose that for each $k$ at least one of the functions $m_{k,1},m_{k,2},m_{k,3}$ vanishes at the origin. Then
\[
 \sum_{k\in\Z}\Big|\int_\R\prod_{i=1}^3T_{m_{k,i}}f_i\Big|\lesssim\prod_{i=1}^3\|f_i\|_{p_i}
\]
whenever $1<p_i<\infty$ and $\frac1{p_1}+\frac1{p_2}+\frac1{p_3}=1$, with a constant independent of $A_1,A_2,A_3$, provided $N$ is large enough depending on $p_1,p_2,p_3$.
\end{proposition}
Zero symbols are allowed, so that the sum may run over any set of scales; this is how Proposition~\ref{p:paraproduct} is applied in \S\ref{ss:stmlac}. Proposition~\ref{p:paraproduct} underlies the tree estimate below; we apply it directly only in \S\ref{s:singletree}.

\begin{proposition}[{\cite{MTT}*{Proposition~7.1}}]\label{p:tree}
Let $T$ be a convex tree, $0<\theta_2,\theta_3<1$ and $2\leq p<\infty$. For $f_1\in L^p(\R)$ and $f_2,f_3\in L^p(\R)\cap L^\infty(\R)$,
\[
 |\Lambda_T(f_1,f_2,f_3)|\lesssim_{\theta_2,\theta_3}|I_T|\,\mathsf s_1(T;f_1)\prod_{i=2,3}\mathsf s_i(T;f_i)^{\theta_i}\|f_i\|_\infty^{1-\theta_i},
\]
provided $N$ is large enough depending on $\theta_2,\theta_3$.
\end{proposition}
\begin{proof}
This is \cite{MTT}*{Proposition~7.1} with $\theta_n=1$, applied to $f_i/\|f_i\|_\infty$; their condition $\theta_2+\theta_3<2$ is automatic. Both sides are homogeneous of degree one in each $f_i$, and the factor $\|f_1\|_\infty$ cancels because the thin coordinate carries the power one. As $T$ is finite, the tops of the trees contained in $T$ have length at least $\min_{P\in T}|I_P|$, so that $\mathsf s_i(T;h)\lesssim_{T,p}\|h\|_p$; hence both sides are continuous along approximations in $L^p(\R)$ by test functions with no larger $L^\infty$ norms.
\end{proof}

\begin{proposition}[{\cite{MTT}*{Proposition~7.4}}]\label{p:thinprojection}
Let $T$ be a convex tree, $A\ni1$ with $T_A\neq\varnothing$, and $f_1\in L^{p_0}(\R)$ for some $2\leq p_0<\infty$. The function
\[
 \Pi f_1\coloneqq\sum_{j\in J_{T_A}}\wchi_j\,\pi_{j,1}f_1
\]
satisfies \[\|\Pi f_1\|_p\lesssim_p|I_T|^{\frac1p}\mathsf s_1(T_A;f_1), \qquad  2\leq p<\infty.\] For $j\in J_{T_A}$, the Fourier transform of $\wchi_j\pi_{j,1}f_1$ is supported in
\[
 \Big\{\xi:\frac{2^{Jj}}{10}\leq|\xi-(\xi_T)_1|\leq5000C_0\,2^{Jj}\Big\},
\]
and these regions are pairwise disjoint.
\end{proposition}
\begin{proof}
By Remark~\ref{r:modulation} with $\zeta=\xi_T$, we may assume $\xi_T=0$, as in the proof of \cite{MTT}*{Proposition~7.1}. The function $\Pi f_1$ is then the projection \cite{MTT}*{(56)} of \cite{MTT}*{Proposition~7.4}, for their coordinate $n$ in the lacunary case. The bound for $p=2$ is \cite{MTT}*{(57)}, and for $p>2$ it follows by interpolation between \cite{MTT}*{(57)} and the $J$-dyadic BMO bound \cite{MTT}*{(59)}, as in the proof of \cite{MTT}*{(48)} with $\theta_n=1$. The normalization $\|f_1\|_\infty\leq1$ of \cite{MTT}*{(42)} is removed by linearity and approximation in $L^{p_0}(\R)$, as in the proof of Proposition~\ref{p:tree}.

Let $j\in J_{T_A}$. As the tri-tiles of $T_A$ with box $Q^j$ are $1$-lacunary, $0\notin2Q^j_1$ by Definition~\ref{d:tree}, so that $|\xi|>2^{Jj}/2$ on $Q^j_1$. Together with Lemma~\ref{l:tree}(ii), this gives
\[
 Q^j_1\subset\Big\{\xi:\frac{2^{Jj}}2<|\xi|\leq5C_0\,2^{Jj}\Big\}.
\]
The symbol of $\pi_{j,1}$ is supported in $Q^j_1$, and $\widehat{\wchi_j}$ in $[-2^{Jj-2J},2^{Jj-2J}]$, which gives the support claim. The regions are pairwise disjoint, as $2^J>5\cdot10^4C_0$.
\end{proof}

\begin{lemma}[{cf.\ \cite{MTT}*{Lemma~7.2}}]\label{l:thinpointwise}
Let $T$ be a tree, $j\in J_T$ and $f_1\in L^2(\R)+L^\infty(\R)$. Then \[\left|\wchi_j^{\frac16}\pi_{j,1}f_1\right|\lesssim \mathsf s_1(T;f_1)\] pointwise everywhere on $\R$.
\end{lemma}
\begin{proof}
This is the bound for the coordinate $n$ in the proof of \cite{MTT}*{Lemma~7.2}. It follows from Lemma~\ref{l:sizebounds}(i) and the weighted Bernstein inequality \cite{MTT}*{Lemma~5.4}, and uses neither convexity nor a bound on $\|f_1\|_\infty$.
\end{proof}

\subsection{A Cotlar estimate for tree sums}\label{ss:cotlar}
For a tri-tile $P$, $f_1\in L^2(\R)+L^\infty(\R)$ and $f_2\in L^\infty(\R)$, let
\[
 \Psi_P(f_1,f_2)\coloneqq\pi_{P_3}^*\Big(\overline{\chi_{I_P,j_P}\,\pi_{P_1}f_1\,\pi_{P_2}f_2}\Big),
\]
where $\pi^*_{P_3}$ is the Fourier multiplier with the conjugate symbol, so that $\Lambda_{\{P\}}(f_1,f_2,u)=\langle u,\Psi_P\rangle$. For a tree $T$ and $s>0$, the truncation of the tree sum below the spatial scale $s$ of the thin coordinate is
\begin{equation}
\label{e:Psitrunc}
 \Psi_{T,<s}(f_1,f_2)\coloneqq\sum_{\substack{P\in T\\\ell(I_P)<s}}\Psi_P(f_1,f_2) ,
\end{equation}
so that $\langle u,\Psi_{T,<s}\rangle$ is the part of the tree form $\Lambda_T(f_1,f_2,u)$ at the scales below $s$. Alongside the tree estimate, Proposition~\ref{p:tree}, we use the following bound for all the truncations at once, which is proved in \S\ref{s:singletree}.

\begin{proposition}[A Cotlar estimate for tree sums]\label{p:stm}
Let $T$ be a convex tree, $f_1\in L^{p_0}(\R)$ for some $2\leq p_0<\infty$, and $f_2\in L^\infty(\R)$. Then
\[
 \Big\langle\sup_{s>0}|\Psi_{T,<s}(f_1,f_2)|\Big\rangle_{2,I_T,-}\lesssim \mathsf s_1(T;f_1)\,\|f_2\|_\infty ,
\]
provided $N$ is large enough.
\end{proposition}
It is an analogue of Cotlar's inequality, which bounds the maximal truncation of a Calder\'on--Zygmund operator by the maximal functions of its output and of its input, see \cite{Stein93}*{Chapter~I, \S7.3}. It is featured in the proof of Proposition~\ref{p:Fg}, where the fine tri-tiles of each tree are paired with the far parts of the projections. The  truncation level therein varies with the Whitney interval, and an absolute summation over the unboundedly many scales of the tree is not available. Its proof, in \S\ref{s:singletree}, compares the truncations with smooth frequency cutoffs of the whole tree sum, and its uniformity in $v$ rests on two observations. When the thin coordinate is lacunary, the Fourier localization of Proposition~\ref{p:thinprojection} turns the whole tree sum into a paraproduct, bounded uniformly by \cite{MTTP}. In the low-pass parts of the truncations, the third symbol may be frozen at the origin, and so may the second one at the intermediate scales, whose number grows with $M_3$. These scales then collapse into a single block of Littlewood--Paley pieces of one function, so that their number does not enter the estimate, while the deep scales are controlled by square functions.

\begin{remark}
\label{rem:cot}Truncations of tree sums at a scale which depends on the point are classical  in the time-frequency analysis of \emph{maximal} multilinear operators. For instance, the maximal multilinear averages of \cite{DTT} lead to the model sums of \cite{MTT-JAMS} with the wave packets of one coordinate truncated at a scale depending on the point. For nondegenerate lines, the frequency supports of the tri-tiles of a lacunary tree can be separated across scales, and each truncation of the tree sum is then a frequency cutoff of the whole tree sum, see \cite{Lac00}*{(3.32)} and \cite{DOP17}*{Lemma~9.4}. In the Walsh model, the truncations are dyadic averages of the whole tree sum, also in the uniform tree estimate \cite{OT}*{Lemma~2.1}. Maximal truncations of paraproducts are bounded uniformly in the separation of their scales by \cite{MTTP}*{Theorem~1.1}, for pointwise products of inputs in $L^{p_i}(\R)$, $1<p_i<\infty$. A maximal truncation of a singular integral of the thin input alone enters the uniform single tree estimate \cite{UW}*{Theorem~2}, through the size of \cite{UW}*{Definition~3.11}, which is controlled by the square function and maximal sizes of the same input \cite{UW}*{Proposition~6.1}. In Proposition~\ref{p:stm}, instead, the truncated sum is bilinear, with the bounded broad input $f_2$ and the output projections $\pi^*_{P_3}$, and, unlike in the identities above, the low-pass parts of its truncations do not vanish. They are instead   error terms of Cotlar's argument, which \S\ref{s:singletree} controls uniformly in $v$.
\end{remark}
\section{Exceptional sets and forests}\label{s:exceptional}
Throughout \S\S\ref{s:exceptional}--\ref{s:replacement} and in \S\ref{a:standard}, we fix $r>2$, $1<q<2$, a measurable set $E\subset\R$ with $|E|=1$, and functions $f_1\in L^r(\R)$, $f_3\in L^q(\R)$ with $\|f_1\|_r\leq1$ and $\|f_3\|_q=1$, and write
\[
 \rho\coloneqq\frac r2>1,\qquad \delta\coloneqq\frac2q-1\in(0,1).
\]
We also fix $v$ as in Theorem~\ref{t:main} and a model.
For a tri-tile $P$ and $1\leq i\leq3$, the length \[2^{-M_i}\ell(I_P)=\ell(\omega_{P_i})^{-1}\] is the \emph{spatial scale} of $P$ in the $i$-th coordinate, and  the kernel of $\pi_{P_i}$ is concentrated at this scale. In the thin coordinate it is $\ell(I_P)$. In the broad coordinates it is $2^{-M_3}\ell(I_P)$, up to a factor $2$, because $|M_2-M_3|\leq1$. The spatial scale $2^{-M_3}\ell(I_P)$ of the third coordinate, which carries $f_3$, is compared with the lengths of the Whitney intervals of the exceptional sets from \S\ref{s:level} on.

The parameters
\[
 0<\gamma<\tfrac14,\qquad 0<\eps<\tfrac14,\qquad \Theta\geq1
\]
are fixed in \S\ref{ss:parameters}, in this order, depending only on $r$, $q$ and an auxiliary parameter $0<\kappa\leq1$, which equals $1$ except in the proof of Theorem~\ref{t:thin}. The \emph{Lorentz exponent} $\gamma$ is the loss in the forest estimate of \S\ref{ss:forestest}, which holds in $L^{p_\gamma,1}$, $p_\gamma\coloneqq\frac2{1-\gamma}$, at the cost of the power $\gamma$ of the total length of the tree tops. The \emph{growth rate} $\eps$ governs the levels, that is, at level $k$, the height of the exceptional set ${G_k}$ defined in \S\ref{ss:graded} below, the width of the neighborhoods of ${G_k}$ removed from $E$, and the dilation of the tree tops in the band selection of \S\ref{ss:bands} grow like $2^{\eps k}$. The \emph{height} $\Theta$ is chosen last, so large that the set removed from $E$ has measure at most $\frac12$. Admissible constants do not depend on $\Theta$, whose powers are always explicit. The two effects of the growth rate, the small total measure of the removed neighborhoods and the decay produced by the separation, are quantified by
\begin{equation}\label{e:growth}
\begin{split}
 \sum_{k\geq0}2^{\eps k}|{G_k}|&\lesssim\sum_{k\geq0}2^{\eps k}\big(2^{\eps k}\Theta\big)^{-q}\lesssim\Theta^{-q},\\  \Big(1+\frac{\dist(x,H)}{\ell(H)}\Big)^{-N}&\leq2^{-\eps Nk}\quad\text{if }\dist(x,H)\geq2^{\eps k}\ell(H) . \end{split} 
\end{equation}
The first bound, which follows from Lemma~\ref{l:graded}(i) below, shows that the neighborhoods have total measure $\lesssim\Theta^{-q}$. In the second, $H$ is a Whitney interval of ${G_k}$, which lies at distance at least $2^{\eps k}\ell(H)$ from the support of $f_2$, and $N$ is the order of decay of the kernels at the scale $\ell(H)$; as $N$ is chosen large depending on $\gamma$ and $\eps$, these factors pay for the crude summations over the trees of the forests in \S\ref{s:replacement}.

\subsection{Graded exceptional sets}\label{ss:graded} Here, we define the exceptional sets $G_k$ and the associated splitting of the collection $\mathbf P $ and of the input functions.
\begin{definition}\label{d:graded}
For $k\geq0$ let
\begin{equation}
\label{e:Gk}
 {G_k}\coloneqq\{\M_2f_1>2^{\eps k}\Theta\}\cup\{\M_qf_3>2^{\eps k}\Theta\}.
\end{equation}
Let $\mathcal B_k$ be the collection of the maximal dyadic intervals contained in ${G_k}$, and let $\cW_k\coloneqq\cW({G_k})$. Set
\[
 {G^\sharp}\coloneqq\bigcup_{k\geq0}\ \bigcup_{B\in\mathcal B_k}\big\{x\in\mathbb R:\dist(x,B)<2^{\eps k}\ell(B)\big\},\qquad E'\coloneqq E\setminus {G^\sharp},
\]
and
\[
 \cP_{\mathrm{bad}}\coloneqq\{P\in\mathbf P:I_P\subset G_0\},\qquad \cP_{\mathrm{good}}\coloneqq\mathbf P\setminus\cP_{\mathrm{bad}} .
\]
\end{definition}
The set $E'$ depends only on $E$, $f_1$, $f_3$ and the parameters, and not on the model or on $v$. The collection $\cP_{\mathrm{good}}$ is convex, because $P\leq P'$ implies $I_P\subset I_{P'}$.

\begin{lemma}\label{l:graded}
With the notation of Definition~\ref{d:graded}, the following statements hold.
\begin{enumerate}[label=(\roman*),leftmargin=2em]
\item $|{G_k}|\lesssim(2^{\eps k}\Theta)^{-q}$ and $|{G^\sharp}|\lesssim\Theta^{-q}$.

\item $\av{f_3}{q,H}\lesssim2^{\eps k}\Theta$ for $H\in\cW_k$, and the function $g_{0,k}\coloneqq f_3\ind_{\R\setminus {G_k}}$ satisfies
\[
 \|g_{0,k}\|_\infty\leq2^{\eps k}\Theta,\qquad \|g_{0,k}\|_2^2\leq(2^{\eps k}\Theta)^{2-q}.
\]
\item If $|f_2|\leq\ind_{E'}$ and $H\in\cW_k$, then $f_2$ vanishes on $\{x\in \R:\dist(x,H)<2^{\eps k}\ell(H)\}$.
\end{enumerate}
\end{lemma}
\begin{proof}
For (i) the maximal theorem  gives \[|{G_k}|\lesssim(2^{\eps k}\Theta)^{-r}\|f_1\|_r^r+(2^{\eps k}\Theta)^{-q}\|f_3\|_q^q\lesssim\Theta^{-q} 2^{-\eps q  k},\] as $r>q$. The intervals of $\mathcal B_k$ are pairwise disjoint and contained in ${G_k}$, and for $B\in\mathcal B_k$ the set $\{\dist(\cdot,B)<2^{\eps k}\ell(B)\}$ has measure at most $3\cdot2^{\eps k}\ell(B)$. Hence
\[
 |{G^\sharp}|\leq3\sum_{k\geq0}2^{\eps k}|{G_k}|\lesssim\Theta^{-q}\sum_{k\geq0}2^{-(q-1)\eps k}\lesssim\Theta^{-q}.
\]
To prove (ii), note that $15H$ contains a point outside ${G_k}$, where $\M_qf_3\leq2^{\eps k}\Theta$, so that the first bound follows as in \S\ref{ss:notation}. Outside ${G_k}$, $|f_3|\leq\M_qf_3\leq2^{\eps k}\Theta$ almost everywhere, and therefore \[\int_{\R\setminus {G_k}}|f_3|^2\leq(2^{\eps k}\Theta)^{2-q}\int_\R|f_3|^q.\]
For (iii), let $B\in\mathcal B_k$ contain $H$. Then $\{x:\dist(x,H)<2^{\eps k}\ell(H)\}\subset\{x:\dist(x,B)<2^{\eps k}\ell(B)\}\subset {G^\sharp}$, which does not meet $E'$.
\end{proof}

\subsection{The bad tri-tiles}\label{ss:bad}
For $\lambda>0$ and $1\leq p<\infty$ write
\[
 \mathrm S_{\lambda,p}f\coloneqq\big(w_\lambda*|f|^p\big)^{\frac1p},\qquad w_\lambda(z)\coloneqq\frac1\lambda\Big(1+\frac{|z|}\lambda\Big)^{-N}.
\]
The following single-scale estimate is classical; its proof is in \S\ref{a:standard}.
\begin{lemma}\label{l:singlescale}
Let $\lambda>0$, and let $\{\pi_\nu\}$ be Fourier multipliers whose symbols are bump functions adapted to pairwise disjoint frequency intervals of length $\simeq\lambda^{-1}$. For $1\leq p\leq2$,
\[
 \big\|\{\pi_\nu f(x)\}_\nu\big\|_{\ell^{p'}}\lesssim\mathrm S_{\lambda,p}f(x),\qquad x\in\R.
\]
\end{lemma}
By Definition~\ref{d:model}\ref{i:sparse}--\ref{i:sparse2}, Lemma~\ref{l:singlescale} applies to the multipliers $\pi_{P_i}$ of the tri-tiles $P$ with $I_P=I$, in each coordinate $i$, with $\lambda=2^{-M_i}\ell(I)$, the spatial scale of the $i$-th coordinate, hence with $\lambda=2^{-M_3}\ell(I)$ in both broad coordinates. Let $1\leq s\leq2$ with $\frac1s+\frac1q\leq\frac32$, and define $a\in(1,2]$ by $\frac1{s'}+\frac1{a'}+\frac1{q'}=1$. Lemma~\ref{l:singlescale}, with the exponents $s$, $a$ and $q$ in the three coordinates, and H\"older's inequality in the sum over $P$ give, for every $J$-dyadic interval $I$ and all functions $u_1,u_2,u_3$,
\begin{equation}\label{e:badpointwise}
 \sum_{P:\,I_P=I}\ \prod_{i=1}^3|\pi_{P_i}u_i|\lesssim\mathrm S_{\ell(I),s}u_1\,\mathrm S_{\lambda,a}u_2\,\mathrm S_{\lambda,q}u_3,\qquad \lambda\coloneqq2^{-M_3}\ell(I).
\end{equation}
The exponents $s=2$ and $q$ are those of the maximal functions in \eqref{e:Gk}; exponents $s<2$ are used only in the proof of Theorem~\ref{t:thin}. As $\wchi_I(x)\leq\wchi_I(y)(1+|x-y|/\ell(I))$, $s\leq2$ and $\lambda\leq\ell(I)$, every function $f$ satisfies
\begin{equation}\label{e:Sweight}
 \left\|\wchi_I^{\frac N2}\mathrm S_{\ell(I),s}f\right\|_\infty\leq\av{f}{s,I,+N/2},\qquad \left\|\wchi_I^{\frac N2}\mathrm S_{\lambda,q}f\right\|_1\lesssim|I|\av{f}{q,I,+N/(2q)},
\end{equation}
the second bound by H\"older's inequality. The intervals of the bad tri-tiles lie in $G_0$, which is separated from the support of $f_2$, and \eqref{e:badpointwise} and \eqref{e:Sweight} give the following estimate, which is proved in \S\ref{a:standard}.

\begin{proposition}\label{p:bad}
Let $1\leq s\leq2$ with $\frac1s+\frac1q\leq\frac32$, and let $\Theta_s>0$ be such that $\M_sf_1\leq\Theta_s$ outside $G_0$. If $|f_2|\leq\ind_{E'}$, then
\[
 \sum_{P\in\cP_{\mathrm{bad}}}\int_\R\Big|\chi_{I_P,j_P}\prod_{i=1}^3\pi_{P_i}f_i\Big|\lesssim\Theta_s\Theta|G_0| .
\]
\end{proposition}
As $\M_2f_1\leq\Theta$ outside $G_0$, Proposition~\ref{p:bad} applies with $s=2$ and $\Theta_s=\Theta$, and bounds the contribution of the bad tri-tiles by a constant times $\Theta^2|G_0|$.

\subsection{Thin forests}\label{ss:thin}
The good tri-tiles are organized into forests by selection passes in the thin coordinate, starting from the convex collection $\cP_{\mathrm{good}}$. The selection starts at the level of the initial thin size, which is controlled by averages in $L^1$.

\begin{lemma}[{Initial thin size, cf.\ \cite{DPLMV}*{Lemma~3.12}}]\label{l:initialsize}
Let $f\in L^2(\R)+L^\infty(\R)$ and $\cP\subset\mathbf P$. Then
\[
 \mathsf s_1(\cP;f)\lesssim\sup_{P\in\cP}\ \inf_{I_P}\M f .
\]
In particular, $\mathsf s_1(\cP_{\mathrm{good}};f_1)\lesssim\Theta$.
\end{lemma}
This is a localized form of Lemma~\ref{l:sizebounds}(ii), in which the thin size is controlled by averages in $L^1$. It is the counterpart, for the sizes of \S\ref{ss:sizes}, of \cite{DPLMV}*{Lemma~3.12}, which is the same bound for the energies of tree operators; compare also \cite{DPT}*{Lemma~3.5} and \cite{DF}*{Proposition~3.11} for sizes of wave packet coefficients, and the remark following \cite{MTT}*{Proposition~6.3}. Its proof, in \S\ref{a:standard}, follows that of \cite{DPLMV}*{Lemma~3.12}.

\begin{proposition}\label{p:thinforests}
A greedy selection process starting from $\cP_{\mathrm{good}}$ decomposes $\cP_{\mathrm{good}}$ into forests ${\mathcal{F}_k}$, $k\geq0$, of convex trees, all but finitely many of them empty, and a remainder. For $k\geq0$, let $\cP_k$ be the union of the trees of ${\mathcal{F}_k}$, let $N_k\coloneqq\sum_{T\in{\mathcal{F}_k}}\ind_{I_T}$ be the counting function of their tops, and
\[
 \mathsf M_k\coloneqq\max\big\{1,\|N_k\|_1\big\}.
\]
Each nonempty $\cP_k$ is a consecutive block with trees ${\mathcal{F}_k}$. Moreover:
\begin{enumerate}[label=(\roman*),leftmargin=2em]
\item $\pi_{P_1}f_1=0$ for every $P$ in the remainder;
\item $\mathsf s_1(\cP_k;f_1)\lesssim2^{-k}\Theta$;
\item $\displaystyle \sup_{I \subset \mathbb R} \frac{1}{|I|}\sum_{\substack{T\in{\mathcal{F}_k}\\ I_T\subset I}}|I_T|\lesssim2^{2k}$;
\item $\|N_k\|_\rho\lesssim2^{2k}$, and consequently $\mathsf M_k\lesssim2^{2\rho k}$; moreover, $\|N_k\|_p\lesssim_p2^{2k}\mathsf M_k^{\frac1p}$ for $1\leq p<\infty$;
\item there is an admissible constant $c_0>0$ such that ${\mathcal{F}_k}=\varnothing$ whenever $\mathsf s_1(\cP_{\mathrm{good}};f_1)<c_02^{-k}\Theta$.
\end{enumerate}
\end{proposition}
Statement (iii) is a Carleson packing condition for the tops of the trees of ${\mathcal{F}_k}$. Of (iii) and (iv), only the moments (iv) are used in the sequel; the forests are not decomposed further into forests with bounded counting functions. Statement (v) delays the selection, and is used only in the proof of Theorem~\ref{t:thin}, for the inputs $|E_1|^{-\frac1r}u$ with $|u|=\ind_{E_1}$, whose initial thin size is $O(\Theta^2|E_1|^{\frac1r})$, by Lemma~\ref{l:initialsize} and the definition of $G_0$; see \S\ref{ss:proofD}. Compare the decomposition of \cite{DPT}*{(6.3)--(6.6)}. Proposition~\ref{p:thinforests} is proved in \S\ref{ss:thinproof}, with the weighted packing estimate of Lemma~\ref{l:packing}.

\subsection{The forest estimate}\label{ss:forestest}
The forest estimate sums the tree estimate of Proposition~\ref{p:tree} over a consecutive block. It holds with the third input in the Lorentz space $L^{p_\gamma,1}$, at the cost of the power $\gamma$ of the total length of the tops. It is proved in \S\ref{ss:forestproof}.

\begin{proposition}\label{p:forest}
Let $\mathcal K$ be a consecutive block with trees $\mathcal F$, and let $\sigma>0$ and $\mathsf M\geq1$ satisfy $\mathsf s_1(\mathcal K;f_1)\leq\sigma$ and $\sum_{T\in\mathcal F}|I_T|\leq\mathsf M$. If $|f_2|\leq\ind_{E'}$, then
\[
 |\Lambda_{\mathcal K}(f_1,f_2,a)|\lesssim\sigma\,\mathsf M^\gamma\,\|a\|_{p_\gamma,1},\qquad a\in L^{p_\gamma,1}(\R),
\]
where $p_\gamma=\frac2{1-\gamma}$.
\end{proposition}

\section{The replacement and the proofs of Theorems~\texorpdfstring{\ref{t:model}}{C} and~\texorpdfstring{\ref{t:thin}}{D}}\label{s:level}
This section introduces the replacement of $f_3$ on its exceptional sets, states the resulting bound  for the terms of each level, Proposition~\ref{p:level}, and deduces Theorems~\ref{t:model} and~\ref{t:thin}. Proposition~\ref{p:level} is proved in \S\ref{s:replacement}.

At level $k \geq 0$, the forest estimate of \S\ref{ss:forestest} applies to the part $g_{0,k}=f_3\ind_{\R\setminus {G_k}}$ of $f_3$ outside the exceptional set ${G_k}$, but not to
\[
 b_k\coloneqq f_3\ind_{{G_k}},
\]
for which no control at or above local $L^2$ is available. On each Whitney interval $H$ of ${G_k}$, the source $f_3\ind_H$ is replaced by its wave packet projection at the scale $\ell(H)$ onto the frequency bands of the trees of ${\mathcal{F}_k}$ which see $H$. This is a Fourier multiplier whose symbol equals $1$ on these bands, is supported on a set of measure $\lesssim\ell(H)^{-1}$ times their number, and varies at the scale $\ell(H)^{-1}$. It is the Gabor version, realized in \S\ref{s:gabor}, of the multi-frequency Calder\'on--Zygmund decomposition of \cite{NOT}*{Theorem~1.1}. The replacement is exact at the coarse scales of the trees which see $H$, and its errors stem from the spatial tails of the wave packets and of the projections.

\subsection{Band selection}\label{ss:bands}
In \S\S\ref{ss:bands}--\ref{ss:level} and in \S\S\ref{s:gabor}--\ref{s:replacement}, we fix $k\geq0$ and $f_2$ with $|f_2|\leq\ind_{E'}$, and $k$ is omitted from the explicit notation of some of the objects that depend on it.
For an interval $H$ and $\nu\in\Z$, let
\[
 \omega_{H,\nu}\coloneqq\ell(H)^{-1}\Big[\frac\nu2,\frac\nu2+1\Big],\qquad \Phi(H)\coloneqq\{\omega_{H,\nu}:\nu\in\Z\}.
\]
The \emph{frequency bins}  $\omega_{H,\nu}$ contain the supports of the functions $|\widehat\vartheta(\ell(H)\cdot-\frac\nu2)|^2$, where $\vartheta$ is the function of \S\ref{ss:frame}. For $\Omega\subset\R$, let
\[
\begin{split}
 &\Phi_\Omega(H)\coloneqq\{\omega\in\Phi(H):\omega\cap\Omega\neq\varnothing\},\\
 &\sigma_{H,\Omega}\coloneqq\sum_{\nu:\,\omega_{H,\nu}\in\Phi_\Omega(H)}\Big|\widehat\vartheta\Big(\ell(H)\,\cdot-\frac\nu2\Big)\Big|^2,\qquad
 S_{H,\Omega}\coloneqq T_{\sigma_{H,\Omega}} .
 \end{split}
\]
\begin{lemma}\label{l:bandmult}
Let $H$ be an interval, and let $\Omega\subset\R$ be bounded. Then \begin{itemize}
\item[\emph{(i)}]
$0\leq\sigma_{H,\Omega}\leq1$,
\item[\emph{(ii)}]
 $\sigma_{H,\Omega}=1$ on $\Omega$, 
 \item[\emph{(iii)}]$\left|\supp\sigma_{H,\Omega}\right|\leq\#\Phi_\Omega(H)\,\ell(H)^{-1}$, \item[\emph{(iv)}]$\|\partial^j\sigma_{H,\Omega}\|_\infty\lesssim_j\ell(H)^j$ for $j\geq0$.
 \end{itemize}
\end{lemma}
\begin{proof}
The functions $|\widehat\vartheta(\ell(H)\,\cdot-\frac\nu2)|^2$, $\nu\in\Z$, are supported in the intervals of $\Phi(H)$, at most three of which contain a given point, and add up to $1$. This gives the bounds on $\sigma_{H,\Omega}$, its support and its derivatives. If $\xi\in\Omega$, every interval of $\Phi(H)$ containing $\xi$ belongs to $\Phi_\Omega(H)$, so that $\sigma_{H,\Omega}(\xi)=1$.
\end{proof}
Thus $S_{H,\Omega}$ is a positive semidefinite contraction on $L^2(\R)$, which reproduces exactly the functions with Fourier support in $\Omega$. Together with the bounds of Lemma~\ref{l:bandmult}, this is all that is used of $S_{H,\Omega}$. Unless $\Omega=\varnothing$, the operator $S_{H,\Omega}$ is not idempotent, as the smooth function $\sigma_{H,\Omega}$ with compact support is not an indicator function. Nonetheless, we call it a \emph{wave packet projection} in view of its expansion in the Gabor frame, Lemma~\ref{l:projection} in \S\ref{s:gabor}.
The counting function of the enlarged tree tops
\[
 {\widetilde{N}_k}(x)\coloneqq\#\big\{T\in{\mathcal{F}_k}:\dist(x,I_T)<2^{1+\eps k}\ell(I_T)\big\},\qquad x\in\R,
\]
satisfies, by duality and the maximal theorem,
\begin{equation}\label{e:Ntilde}
 \left\|{\widetilde{N}_k}\right\|_p\lesssim_p2^{\eps k}\|N_k\|_p,\qquad 1<p<\infty,
\end{equation}
as $\{\dist(\cdot,I_T)<2^{1+\eps k}\ell(I_T)\}$ is an interval of length at most $2^{3+\eps k}\ell(I_T)$ containing $I_T$.

\begin{definition}\label{d:bands}
Let $H\in\cW_k$. A tri-tile $P$ is \emph{coarse} for $H$ if $2^{-M_3}\ell(I_P)\geq\ell(H)$, that is, if $\omega_{P_3}$ is not longer than the intervals of $\Phi(H)$, and \emph{fine} for $H$ otherwise. A tree $T\in{\mathcal{F}_k}$ \emph{sees} $H$ if
\[
 2^{-M_3}\ell(I_T)\geq\ell(H)\qquad\text{and}\qquad\dist(H,I_T)<2^{\eps k}\ell(I_T),
\]
and $\mathcal T_H$ is the set of the trees of ${\mathcal{F}_k}$ which see $H$. The \emph{band} $\Omega_H$ of $H$ is the union of the intervals of center $(\xi_T)_3$ and length $10C_0\,\ell(H)^{-1}$, $T\in\mathcal T_H$. The \emph{sources} at level $k$ and their \emph{projections} are
\[
 u_H\coloneqq f_3\ind_H,\qquad g_H\coloneqq S_{H,\Omega_H}u_H,\qquad H\in\cW_k,\qquad g_k\coloneqq\sum_{H\in\cW_k}g_H .
\]
\end{definition}
As the intervals of $\cW_k$ are disjoint and cover ${G_k}$, we have \begin{equation}
\label{e:bkext}
b_k=\sum_{H\in\cW_k}u_H.\end{equation}
Each $T\in\mathcal T_H$ contributes to $\Omega_H$ an interval which meets at most $20C_0+3$ intervals of $\Phi(H)$, and, if $x\in H$, then $\dist(x,I_T)<2^{\eps k}\ell(I_T)+\ell(H)\leq2^{1+\eps k}\ell(I_T)$. Hence
\begin{equation}\label{e:bandcount}
 \#\Phi_{\Omega_H}(H)\lesssim\#\mathcal T_H\leq\inf_H{\widetilde{N}_k},\qquad H\in\cW_k .
\end{equation}
We write \begin{equation}
\label{e:nh}
n_H\coloneqq\max\left\{1,\#\Phi_{\Omega_H}(H)\right\}.
\end{equation}
As $u_H$ is integrable and $\sigma_{H,\Omega_H}$ has compact support, $g_H$ is a bounded continuous function in $L^2(\R)$, and the series defining $g_k$ converges absolutely almost everywhere, by Proposition~\ref{p:level}(i) below.

\subsection{Exact coarse reproduction}\label{ss:reproduction}
As in \cite{Zyg}*{Lemma~3.2.1}, the replacement is exact on the coarse tri-tiles of the trees which see $H$. The following lemma records this fact and a pointwise bound for the error at the coarse scales.

\begin{lemma}\label{l:reproduction}
Let $H\in\cW_k$.
\begin{enumerate}[label=(\roman*),leftmargin=2em]
\item If $T\in\mathcal T_H$ and $P\in T$ is coarse for $H$, then $\pi_{P_3}u_H=\pi_{P_3}g_H$.
\item If $P\in\cP_k$ is coarse for $H$ and $\lambda\coloneqq2^{-M_3}\ell(I_P)$, then
\[
 |\pi_{P_3}(u_H-g_H)|\lesssim w_\lambda*|u_H| .
\]
\end{enumerate}
\end{lemma}

\begin{proof}
First, let us address (i). By Lemma~\ref{l:tree}(ii), $\omega_{P_3}$ lies in the interval of center $(\xi_T)_3$ and length $10C_0\ell(\omega_{P_3})\leq10C_0\ell(H)^{-1}$, hence in $\Omega_H$. By Lemma~\ref{l:bandmult}, $\sigma_{H,\Omega_H}=1$ on the support of the symbol of $\pi_{P_3}$, and $\pi_{P_3}S_{H,\Omega_H}=\pi_{P_3}$.

We then turn to (ii). Let $\lambda\coloneqq2^{-M_3}\ell(I_P)$. Writing  $m$ locally for the symbol of $\pi_{P_3}$, we have \[\pi_{P_3}(u_H-g_H)=T_{\widetilde m}u_H, \qquad\widetilde m\coloneqq m(1-\sigma_{H,\Omega_H}).\]  By Lemma~\ref{l:bandmult} and as $\ell(H)\leq\lambda$, the function $\widetilde m$ is supported in $\omega_{P_3}$, of length $\lambda^{-1}$, and $|\partial^j\widetilde m|\lesssim\lambda^j$ for $j\leq K$. Integration by parts bounds its kernel by a constant times $w_\lambda$, since $K\geq N$.
\end{proof}

\subsection{Error term decompositions}\label{ss:identity}
For a tri-tile $P$ and $u\in L^q(\R)+L^\infty(\R)$ write
\[
 \mathcal L_P(u)\coloneqq\int_\R\chi_{I_P,j_P}\,\pi_{P_1}f_1\,\pi_{P_2}f_2\,\pi_{P_3}u= \langle u,\Psi_P(f_1,f_2)\rangle,
\]where $\Psi_P(f_1,f_2)$ is the function of \S\ref{ss:cotlar}. From now on, we omit the dependence on the fixed arguments $f_1,f_2$ and write  $\Psi_P$  in place of $\Psi_P(f_1,f_2)$.  As $f_1\in L^r(\R)$, the function $\Psi_P$ is bounded and integrable.
With this definition, \[\Lambda_{\cP}(f_1,f_2,u)=\sum_{P\in\cP}\mathcal L_P(u).\]
The difference $\Lambda_{\cP_k}(f_1,f_2,b_k)-\Lambda_{\cP_k}(f_1,f_2,g_k)$ is the sum of $\mathcal L_P(u_H-g_H)$ over the pairs $(H,P)\in\cW_k\times\cP_k$, which are sorted by two independent alternatives. The first is whether $P$ is coarse or fine for $H$, and the second is whether the tree of ${\mathcal{F}_k}$ containing $P$, which we call the tree of $P$, sees $H$ or not. Accordingly, for each $H\in\cW_k$, the collection $\cP_k$ is the disjoint union of the collection $\cP^{\mathrm{see}}_H$ of the tri-tiles $P\in\cP_k$ which are coarse for $H$ and whose tree sees $H$, the collection $\cP^{\mathrm{rem}}_H$ of those which are coarse for $H$ and whose tree does not see $H$, and the collection $\cP^{\mathrm{fine}}_H$ of those which are fine for $H$.

\begin{lemma}\label{l:recombination}
The series
\begin{equation}\label{e:errors}
\begin{split}
 \mathcal E^u_k&\coloneqq\sum_{H\in\cW_k}\Lambda_{\cP^{\mathrm{fine}}_H}(f_1,f_2,u_H),\qquad
 \mathcal E^g_k\coloneqq\sum_{H\in\cW_k}\Lambda_{\cP^{\mathrm{fine}}_H}(f_1,f_2,g_H),\\
 \mathcal E^{\mathrm{rem}}_k&\coloneqq\sum_{H\in\cW_k}\Lambda_{\cP^{\mathrm{rem}}_H}(f_1,f_2,u_H-g_H)
\end{split}
\end{equation}
converge absolutely, and
\[
 \Lambda_{\cP_k}(f_1,f_2,b_k)=\Lambda_{\cP_k}(f_1,f_2,g_k)+\mathcal E^u_k-\mathcal E^g_k+\mathcal E^{\mathrm{rem}}_k .
\]
\end{lemma}
\begin{proof}
Let $P\in\cP_k$. By Proposition~\ref{p:level}(i), proved in \S\ref{ss:mainproof} independently of this lemma, the sum $U_k$ of the functions $|g_H|$, $H\in\cW_k$, lies in $L^{p_\gamma,1}(\R)$. As $\Psi_P$ is bounded and integrable, H\"older's inequality and \eqref{e:lorentzholder} give
\[
 \sum_{H\in\cW_k}|\mathcal L_P(u_H)|\leq\int_{{G_k}}|f_3|\,|\Psi_P|<\infty,\qquad
 \sum_{H\in\cW_k}|\mathcal L_P(g_H)|\leq\int_\R U_k\,|\Psi_P|<\infty ,
\]
where the first bound uses that the intervals of $\cW_k$ are disjoint and cover ${G_k}$. By dominated convergence, $\mathcal L_P(b_k)$ and $\mathcal L_P(g_k)$ are the sums of the series of the terms $\mathcal L_P(u_H)$ and $\mathcal L_P(g_H)$. As $\cP_k$ is finite, we obtain
\[
 \Lambda_{\cP_k}(f_1,f_2,b_k)-\Lambda_{\cP_k}(f_1,f_2,g_k)=\sum_{H\in\cW_k}\Lambda_{\cP_k}(f_1,f_2,u_H-g_H),
\]
with absolute convergence, and the series \eqref{e:errors} converge absolutely. For each $H$, the decomposition $\cP_k=\cP^{\mathrm{see}}_H\sqcup\cP^{\mathrm{rem}}_H\sqcup\cP^{\mathrm{fine}}_H$ splits the summand into three forms. The first one vanishes by Lemma~\ref{l:reproduction}(i), and the other two are the summands of $\mathcal E^{\mathrm{rem}}_k$ and of $\mathcal E^u_k-\mathcal E^g_k$.
\end{proof}
Table~\ref{tab:errors} lists the terms of the identity and the mechanisms which control them.
\begin{table}[ht]
\centering
\caption{The terms of the error identity, Lemma~\ref{l:recombination}, and the mechanisms which control them.}\label{tab:errors}
\renewcommand{\arraystretch}{1.2}
\begin{tabular}{@{}p{4.1cm}p{1.9cm}p{9.0cm}@{}}
\textbf{pairs} $(H,P)$ & \textbf{term} & \textbf{controlled by} \\\hline
$P\in\cP^{\mathrm{see}}_H$ & none & exact reproduction, Lemma~\ref{l:reproduction}(i)\\
$P\in\cP^{\mathrm{rem}}_H$ & $\mathcal E^{\mathrm{rem}}_k$ & decay of the cutoffs of $P$ at the distance of $H$, \S\ref{ss:remote}\\
$P\in\cP^{\mathrm{fine}}_H$, source $u_H$ & $\mathcal E^u_k$ & separation of $H$ from the support of $f_2$, \S\ref{ss:finesources}\\
$P\in\cP^{\mathrm{fine}}_H$, $g_H$ near $H$ & $\mathcal E^g_k$ & separation and localization of $g_H$, \S\ref{ss:fineprojections}\\
$P\in\cP^{\mathrm{fine}}_H$, $g_H$ far from $H$ & $\mathcal E^g_k$ & decay of $g_H$ and the Cotlar estimate, \S\ref{ss:fineprojections}
\end{tabular}
\end{table}
The mechanisms of the second, third and fourth rows of Table~\ref{tab:errors} are spatial. The top of a tree which contains a tri-tile coarse for $H$, but does not see $H$, lies at distance at least $2^{\eps k}$ times its length from $H$, and the tails of the cutoffs of its tri-tiles give decay in $k$. The function $f_2$ vanishes on the $2^{\eps k}\ell(H)$-neighborhood of $H$, while the broad coordinates of the fine tri-tiles act at spatial scales below $\ell(H)$. This separation controls $\mathcal E^u_k$, and the part of $\mathcal E^g_k$ coming from $g_H$ near $H$. The last mechanism also needs cancellation, as far from $H$, the projection $g_H$ is small but meets the support of $f_2$, and the fine tri-tiles of each tree, at the unboundedly many scales $\ell(I_P)<2^{M_3}\ell(H)$, must be summed with their cancellations. As this truncation level depends on $H$, the sum is controlled by a maximal estimate for the truncations of a single tree sum, Proposition~\ref{p:stm}.

\subsection{The level estimate}\label{ss:level}
The terms of level $k$ are bounded as follows. The condition on $\gamma$ \eqref{e:condgamma} in the statement below is used for (i) and (iii). The Whitney intervals with about $2^{2m}$ times the typical number $2^{\eps k+2k}$ of frequency bins have total length $O(2^{-2\rho m})$, by Proposition~\ref{p:thinforests}(iv). By Proposition~\ref{p:sums}, the $L^{p_\gamma,1}$ norm of the sum of their projections then carries the factor
\[
 2^{(\delta+2\gamma)m}\,\big(2^{-2\rho m}\big)^{\frac{1-\gamma}2}=2^{-(\rho-\delta-(\rho+2)\gamma)m},
\]
which the condition makes summable in $m$.

\begin{proposition}\label{p:level}
Let $k\geq0$ and $|f_2|\leq\ind_{E'}$. Assume that \begin{equation}
\label{e:condgamma}
\rho-\delta-(\rho+2)\gamma>0 .
\end{equation}
\begin{enumerate}[label=(\roman*),leftmargin=2em]
\item The function $\sum_{H\in\cW_k}|g_H|$ lies in $L^{p_\gamma,1}(\R)$.
\item $|\Lambda_{\cP_k}(f_1,f_2,g_{0,k})|\lesssim\Theta^2\,2^{\eps k}\,2^{-(1-2\rho\gamma)k}$;
\item $|\Lambda_{\cP_k}(f_1,f_2,g_k)|\lesssim\Theta^2\,2^{(1+\frac\delta2+\gamma)\eps k}\,2^{-(1-\delta-(2+2\rho)\gamma)k}$;
\item $|\Lambda_{\cP_k}(f_1,f_2,b_k)-\Lambda_{\cP_k}(f_1,f_2,g_k)|\lesssim\Theta^2\,2^{(2\rho+3)k}\,2^{-\frac{\eps Nk}4}$.
\end{enumerate}
\end{proposition}
Proposition~\ref{p:level} is proved in \S\ref{s:replacement}: items  (i) to (iii) in \S\ref{ss:mainproof}, and (iv) in \S\S\ref{ss:remote}--\ref{ss:fineprojections}. The main terms (ii) and (iii) are bounded by the forest estimate. Up to small losses, the rate in (iii) is $1-\delta=2-\frac2q$, as in \eqref{e:schematic}: the size of $f_1$ on $\cP_k$ is $O(2^{-k})$, and the projections lie in $L^2$ at the cost of the power $\frac1q-\frac12$ of the number of their frequency bins, which is $O(2^{2k})$ on average. The bound (iv) decays faster in $k$ than the bounds (ii) and (iii): it is $O(\Theta^2\,2^{-k})$ if $\eps N\geq8\rho+16$, and its rate is arbitrarily large if $N$ is chosen large after $\eps$.

\subsection{Choice of the parameters}\label{ss:parameters}
Let $0<\kappa\leq1$. We fix the parameters of \S\ref{s:exceptional} and the integer $N$ of \S\ref{ss:frequency} in the following order, depending only on $r$, $q$ and $\kappa$. The Lorentz exponent and the growth rate are
\[
 \gamma\coloneqq\frac{\kappa(1-\delta)}{8+8\rho},\qquad
 \eps\coloneqq\frac{\kappa\mu}4,\qquad\text{where }\mu\coloneqq1-\delta-(2+2\rho)\gamma=\Big(1-\frac\kappa4\Big)(1-\delta)
\]
is the rate of decay of the main term in Proposition~\ref{p:level}(iii). Thus $\gamma<\frac1{16}$ and $\eps<\frac14$, and \eqref{e:condgamma} holds, as $\rho-\delta-(\rho+2)\gamma=\mu+(\rho-1)+\rho\gamma$. The integer $N$ satisfies $\eps N\geq8\rho+16$, so that the error in Proposition~\ref{p:level}(iv) is $O(\Theta^2\,2^{-k})$. In particular $N>96$, which covers the numerical lower bounds on $N$ in \S\S\ref{s:replacement}--\ref{s:singletree} and in \S\ref{a:standard}. A further constraint on $N$ comes from the tree estimate, Proposition~\ref{p:tree}, which the forest estimate, Proposition~\ref{p:forest}, uses with $\theta_2=\theta_3=1-\gamma$. The latter  requires $N$ to be large depending on $\gamma$. Moreover, $N$ is large enough for Proposition~\ref{p:stm}, which uses Proposition~\ref{p:paraproduct} with the exponents $(4,4,2)$. The order of the bump functions is $K=N^3$, and the reduction of \cite{MTT}*{Section~2} requires \eqref{e:symbol} of order $N^5$, as in \S\ref{s:main}. Finally, the height $\Theta$ is so large that $|{G^\sharp}|\leq\frac12$, which is possible by Lemma~\ref{l:graded}(i).
With these choices, all the terms of level $k$ decay at the rate
\[
 \upsilon\coloneqq\mu-2\eps=\Big(1-\frac\kappa2\Big)\mu\geq(1-\kappa)(1-\delta).
\]
Indeed, let $k\geq0$ and $|f_2|\leq\ind_{E'}$. By Proposition~\ref{p:level}, the terms
\[
 |\Lambda_{\cP_k}(f_1,f_2,g_{0,k})|,\quad|\Lambda_{\cP_k}(f_1,f_2,g_k)|,\quad|\Lambda_{\cP_k}(f_1,f_2,b_k)-\Lambda_{\cP_k}(f_1,f_2,g_k)|
\]
are bounded by constant multiples of $\Theta^2$ times, respectively,
\[
 2^{-(1-2\rho\gamma-\eps)k},\quad2^{-(\mu-(1+\frac\delta2+\gamma)\eps)k},\quad2^{-(\frac{\eps N}4-2\rho-3)k}.
\]
As $1-2\rho\gamma=\mu+\delta+2\gamma$ and $\frac\delta2+\gamma<1$, the first two exponents are at least $\upsilon$, and the last one is at least $1>\upsilon$. Hence
\begin{equation}\label{e:rate}
 |\Lambda_{\cP_k}(f_1,f_2,g_{0,k})|+|\Lambda_{\cP_k}(f_1,f_2,b_k)|\lesssim\Theta^2\,2^{-\upsilon k},\qquad k\geq0 .
\end{equation}
The proof of Theorem~\ref{t:model} takes $\kappa=1$, and that of Theorem~\ref{t:thin} takes $\kappa$ small if $|E_1|\leq1$, so that $\upsilon$ is close to $1-\delta$.

\subsection{Proof of Theorem~\ref{t:model}}\label{ss:proofB}
Fix $\kappa=1$ in \S\ref{ss:parameters}. The choice of $\Theta$ ensures $|E'|\geq\frac12$, so that $E'$ is a major subset of $E$, as needed. Let $|f_2|\leq\ind_{E'}$. By Proposition~\ref{p:thinforests}(i), the tri-tiles of $\cP_{\mathrm{good}}\setminus\bigcup_k\cP_k$ do not contribute to $\Lambda_{\mathbf P}(f_1,f_2,f_3)$. For $k\geq0$ we write \[
f_3=g_{0,k}+b_k, \qquad b_k\coloneqq f_3\ind_{{G_k}}.\] We obtain the decomposition
\begin{equation}\label{e:outline}
 \Lambda_{\mathbf P}(f_1,f_2,f_3)=\Lambda_{\cP_{\mathrm{bad}}}(f_1,f_2,f_3)+\sum_{k\geq0}\Big(\Lambda_{\cP_k}(f_1,f_2,g_{0,k})+\Lambda_{\cP_k}(f_1,f_2,b_k)\Big),
\end{equation}
where only finitely many summands are nonzero. By Proposition~\ref{p:bad} with $s=2$ and $\Theta_s=\Theta$, and by Lemma~\ref{l:graded}(i), the first term is $\lesssim\Theta^2|G_0|\lesssim\Theta^2$. By \eqref{e:rate}, the sum over $k$ is $\lesssim\Theta^2$. Hence $|\Lambda_{\mathbf P}(f_1,f_2,f_3)|\lesssim\Theta^2$, and $\Theta$ depends only on $r$ and $q$. This proves Theorem~\ref{t:model}.

\subsection{Proof of Theorem~\ref{t:thin}}\label{ss:proofD}
Let $q,\alpha,E,E_1$ and $f_3$ be as in Theorem~\ref{t:thin}; we may assume $|E_1|>0$. Define $s$ by
\[
 \frac1s\coloneqq\frac32-\frac1q,\qquad\text{so that}\qquad 1<s<2,\qquad \alpha<\frac1s,\qquad \frac2s-1=1-\delta .
\]
On $E_1$, a function $f_1$ with $|f_1|\leq\ind_{E_1}$ can be written as $f_1=e^{i\theta}\cos\phi$, with $0\leq\phi\leq\frac\pi2$, and is then the average of the two functions $\ind_{E_1}e^{i(\theta\pm\phi)}$. As the forms are linear in $f_1$, it suffices to find a set $E'$, depending only on $q,\alpha,E,E_1$ and $f_3$, with $|E'|\geq\frac12$ and
\begin{equation}\label{e:thinclaim}
 |\Lambda_{\mathbf P}(u,f_2,f_3)|\lesssim|E_1|^\alpha\qquad\text{whenever }|u|=\ind_{E_1}\text{ and }|f_2|\leq\ind_{E'} .
\end{equation}
We run the argument of \S\ref{ss:proofB} for the normalized inputs $\tilde u\coloneqq|E_1|^{-\frac1r}u$, with $r>2$ and $0<\kappa\leq1$ chosen below, depending only on $q$ and $\alpha$. Then $\|\tilde u\|_r=1$ and
\[
 \Lambda_{\mathbf P}(u,f_2,f_3)=|E_1|^{\frac1r}\,\Lambda_{\mathbf P}(\tilde u,f_2,f_3).
\]
The input $\tilde u$ enters Definition~\ref{d:graded} only through $\M_2\tilde u=|E_1|^{-\frac1r}(\M\ind_{E_1})^{\frac12}$, which does not depend on $u$. Hence the sets ${G_k}$ and $E'$, with the parameters of \S\ref{ss:parameters}, depend only on $q,\alpha,E,E_1$ and $f_3$, and $|E'|\geq\frac12$. As all the constraints on $N$ in \S\ref{ss:parameters} are lower bounds, we fix $N$, and with it the models, large enough for the two choices of $r$ and $\kappa$ below. These choices, and with them $\Theta$, depend only on $q$ and $\alpha$, and in the rest of the proof the implicit constants may depend on $\Theta$.

\subsubsection*{Large sets} If $|E_1|>1$, no gain is needed. We choose $r\coloneqq\max\{3,\frac1\alpha\}$ and $\kappa\coloneqq1$. The proof of Theorem~\ref{t:model}, with $f_1\coloneqq\tilde u$, gives $|\Lambda_{\mathbf P}(\tilde u,f_2,f_3)|\lesssim1$ whenever $|f_2|\leq\ind_{E'}$, and therefore
\[
 |\Lambda_{\mathbf P}(u,f_2,f_3)|\lesssim|E_1|^{\frac1r}\leq|E_1|^\alpha .
\]

\subsubsection*{Small sets} Let $|E_1|\leq1$. The normalized input $\tilde u$ has norm one in $L^r$, but away from $G_0$ its averages are only of order $|E_1|^{\frac1r}$. This delays the selection of the forests, and both parts of the decomposition \eqref{e:outline} gain a power of $|E_1|$. The rate $\upsilon$ of \eqref{e:rate} satisfies $\upsilon\geq(1-\kappa)(1-\delta)$, and $(1+(1-\kappa)(1-\delta))/r$ tends to $\frac{2-\delta}2=\frac1s>\alpha$ as $r\to2$ and $\kappa\to0$. Hence we may choose $r>2$ and $0<\kappa\leq1$, depending only on $q$ and $\alpha$, such that
\[
 \frac{1+\upsilon}r\geq\alpha .
\]
Outside $G_0$ we have $\M_2\tilde u\leq\Theta$, that is, $\M\ind_{E_1}\leq\Theta^2|E_1|^{\frac2r}$, and therefore, as $\frac2s-1=1-\delta$,
\begin{equation}\label{e:thinmax}
 \M\tilde u\leq\Theta^2|E_1|^{\frac1r},\qquad \M_s\tilde u\leq\Theta^{\frac2s}|E_1|^{\frac{1-\delta}r}\qquad\text{outside }G_0 .
\end{equation}
Let $|f_2|\leq\ind_{E'}$, and consider the decomposition \eqref{e:outline} with $f_1=\tilde u$. For the bad tri-tiles, Proposition~\ref{p:bad} applies with $\frac1s+\frac1q=\frac32$ and $\Theta_s\coloneqq\Theta^{\frac2s}|E_1|^{\frac{1-\delta}r}$, by \eqref{e:thinmax}, and, together with Lemma~\ref{l:graded}(i), it gives
\[
 |\Lambda_{\cP_{\mathrm{bad}}}(\tilde u,f_2,f_3)|\lesssim|E_1|^{\frac{1-\delta}r} .
\]
For the good tri-tiles, each interval $I_P$, $P\in\cP_{\mathrm{good}}$, contains a point outside $G_0$, so that Lemma~\ref{l:initialsize} and \eqref{e:thinmax} give $\mathsf s_1(\cP_{\mathrm{good}};\tilde u)\lesssim|E_1|^{\frac1r}$. By Proposition~\ref{p:thinforests}(v), there is a constant $C$ such that the forest ${\mathcal{F}_k}$, and with it the terms of level $k$ in \eqref{e:outline}, vanishes unless $2^{-k}\leq C|E_1|^{\frac1r}$. Summing \eqref{e:rate} over the remaining levels, we obtain
\[
 \sum_{k\geq0}\Big(|\Lambda_{\cP_k}(\tilde u,f_2,g_{0,k})|+|\Lambda_{\cP_k}(\tilde u,f_2,b_k)|\Big)\lesssim\sum_{k:\,2^{-k}\leq C|E_1|^{\frac1r}}2^{-\upsilon k}\lesssim|E_1|^{\frac\upsilon r} .
\]
As $\upsilon\leq1-\delta$ and $|E_1|\leq1$, the two bounds give $|\Lambda_{\mathbf P}(\tilde u,f_2,f_3)|\lesssim|E_1|^{\frac\upsilon r}$, and therefore
\[
 |\Lambda_{\mathbf P}(u,f_2,f_3)|=|E_1|^{\frac1r}\,|\Lambda_{\mathbf P}(\tilde u,f_2,f_3)|\lesssim|E_1|^{\frac{1+\upsilon}r}\leq|E_1|^\alpha .
\]
This proves \eqref{e:thinclaim}, and Theorem~\ref{t:thin}.

\section{Wave packet projections}\label{s:gabor}
This section realizes the band multipliers of \S\ref{ss:bands} in the fixed-scale Gabor frame of \S\ref{ss:frame}, and estimates the localization of the projections and their sums. On each interval $H$, the complex exponentials of \cite{NOT} are replaced by the wave packets of the frame at the scale $\ell(H)$, and the frequencies vary with $H$, as those of the trees which see $H$. For a dyadic interval $H$, $\omega=\omega_{H,\nu}\in\Phi(H)$ and an interval $I$ with $\ell(I)=\ell(H)$, we write $\vartheta_{I,\omega}\coloneqq\vartheta_{I,\nu}$; the Fourier transform of $\vartheta_{I,\omega}$ is supported in $\omega$, and $|\widehat{\vartheta_{H,\omega}}|^2=|\widehat\vartheta(\ell(H)\,\cdot-\frac\nu2)|^2$.

\begin{lemma}\label{l:projection}
Let $H$ be a dyadic interval with $\ell(H)=2^{-m}$, and let $\Omega\subset\R$ be bounded. Then
\[
 S_{H,\Omega}f=\sum_{I\in\mathcal D_m}\ \sum_{\omega\in\Phi_\Omega(H)}|I|\,\langle f,\vartheta_{I,\omega}\rangle\,\vartheta_{I,\omega},\qquad f\in L^2(\R).
\]
\end{lemma}
\begin{proof}
By \eqref{e:frame}, the functions $|I|^{\frac12}\vartheta_{I,\nu}$ form a Parseval frame, so that the right-hand side converges in $L^2(\R)$ and defines a bounded operator on $L^2(\R)$. It suffices to consider $f\in\mathcal S(\R)$ and a single $\omega\in\Phi(H)$. Let $\varphi\coloneqq\vartheta_{H',\omega}$, where $H'$ is the interval of length $\ell(H)$ centered at $0$, and $\tilde\varphi(x)\coloneqq\overline{\varphi(-x)}$. Then $\vartheta_{I,\omega}=\varphi(\cdot-c_I)$ for $I\in\mathcal D_m$, and $\langle f,\vartheta_{I,\omega}\rangle=f*\tilde\varphi(c_I)$. The centers $c_I$ form the lattice $\ell(H)(\Z+\frac12)$, and the Poisson summation formula gives
\[
 \Big(\sum_{I\in\mathcal D_m}|I|\,\langle f,\vartheta_{I,\omega}\rangle\,\vartheta_{I,\omega}\Big)^{\wedge}(\xi)=\widehat\varphi(\xi)\sum_{b\in\Z}(-1)^b\widehat f\big(\xi-b\ell(H)^{-1}\big)\,\overline{\widehat\varphi\big(\xi-b\ell(H)^{-1}\big)} .
\]
As $\widehat\varphi$ is supported in $\omega$, which has length $\ell(H)^{-1}$, and vanishes at the endpoints of $\omega$, only $b=0$ contributes, and the right-hand side is $|\widehat\varphi|^2\widehat f=|\widehat{\vartheta_{H,\omega}}|^2\widehat f$. This proves the identity.
\end{proof}

The projection of a function supported on $H$ is localized near $H$ at every order, at the cost of a power of the number of frequency bins; compare \cite{Zyg}*{Lemma~3.2.1}.

\begin{lemma}\label{l:localprojection}
Let $H$ be a dyadic interval, $\Omega\subset\R$ bounded with $n\coloneqq\max(1,\#\Phi_\Omega(H))$, and $f\in L^q_{\mathrm{loc}}(\R)$. For every $D\geq0$,
\[
 \av{S_{H,\Omega}(f\ind_H)}{2,H,-D}\lesssim_Dn^{\frac\delta2}\av{f}{q,H},\qquad
 \av{S_{H,\Omega}(f\ind_H)}{\infty,H,-D}\lesssim_Dn^{\frac1q}\av{f}{q,H}.
\]
\end{lemma}
\begin{proof}
An affine change of variables reduces the lemma to the case $H=[-\frac12,\frac12]$, as the definitions of $\Phi(H)$ and $S_{H,\Omega}$ make sense for every interval. Then $\sigma\coloneqq\sigma_{H,\Omega}$ satisfies $|\supp\sigma|\leq n$ and $\|\partial^j\sigma\|_\infty\lesssim_j1$, by Lemma~\ref{l:bandmult}. Let $m$ be a function with $|m|\leq1$ and $|\supp m|\leq n$, and let $g\in L^q(\R)$. As $\frac12=\frac\delta2+\frac1{q'}$, Plancherel's theorem, H\"older's inequality and the Hausdorff--Young inequality give
\begin{equation}\label{e:localbasic}
 \|T_mg\|_2\leq\|m\|_{\frac2\delta}\|\widehat{g}\|_{q'}\leq n^{\frac\delta2}\|g\|_q,\qquad \|T_mg\|_\infty\leq\|m\|_q\|\widehat g\|_{q'}\leq n^{\frac1q}\|g\|_q .
\end{equation}
As $\widehat{xF}=\frac i{2\pi}\widehat F'$, we have $x\,T_mg=T_m(xg)+\frac i{2\pi}T_{m'}g$. By induction, for every integer $b\geq0$, the function $x^bS_{H,\Omega}(f\ind_H)$ is a linear combination of the functions $T_{\partial^l\sigma}(x^{b-l}f\ind_H)$, $0\leq l\leq b$, with coefficients depending only on $b$. As $|x|\leq\frac12$ on $H$, the bounds \eqref{e:localbasic} apply to each of them, and the claim follows with $b=0$ and $b=\lceil D\rceil$, as $\wchi_H^{-D}\lesssim_D1+|x|^{\lceil D\rceil}$.
\end{proof}

\begin{proposition}\label{p:sums}
Let $\mathcal H$ be a collection of pairwise disjoint dyadic intervals and $n\geq1$, and for $H\in\mathcal H$ let $\Omega_H\subset\R$ be bounded with $\#\Phi_{\Omega_H}(H)\leq n$. Let $f\in L^q_{\mathrm{loc}}(\R)$ with $\av{f}{q,H}\leq1$ for $H\in\mathcal H$. Then
\[
 U\coloneqq\sum_{H\in\mathcal H}\big|S_{H,\Omega_H}(f\ind_H)\big|,\qquad \mathsf S\coloneqq\sum_{H\in\mathcal H}|H|
\]
satisfy
\[
 \|U\|_2\lesssim n^{\frac\delta2}\,\mathsf S^{\frac12},\qquad \|U\|_4\lesssim n^{\frac1q}\,\mathsf S^{\frac14},\qquad \|U\|_{p_\gamma,1}\lesssim n^{\frac\delta2+\gamma}\,\mathsf S^{\frac1{p_\gamma}} .
\]
\end{proposition}
\begin{proof}
Let $F_H\coloneqq|S_{H,\Omega_H}(f\ind_H)|$. By Lemma~\ref{l:localprojection}, $\av{F_H}{2,H,-}\lesssim n^{\frac\delta2}$, and Lemma~\ref{l:disjoint}, applied to the finite subcollections of $\mathcal H$, gives the first bound. By Lemma~\ref{l:localprojection} with $D=2$, $F_H\lesssim n^{\frac1q}\wchi_H^2$. As the intervals of $\mathcal H$ are disjoint, \eqref{e:dualmax} gives
\[
 \Big\|\sum_{H\in\mathcal H}\wchi_H^2\Big\|_4\lesssim\mathsf S^{\frac14},
\]
and the second bound follows. If $2<p<4$, splitting the integral defining $\|U\|_{p,1}$ at $t=\|U\|_4^2/\|U\|_2$ and using Chebyshev's inequality in $L^2$ and $L^4$ gives
\[
 \|U\|_{p,1}\lesssim_p\|U\|_2^{\frac4p-1}\|U\|_4^{2-\frac4p} .
\]
For $p=p_\gamma$, the exponents are $1-2\gamma$ and $2\gamma$, and the third bound follows, as $(1-2\gamma)\frac\delta2+\frac{2\gamma}q=\frac\delta2+\gamma$.
\end{proof}

\section{Proof of the level estimate}\label{s:replacement}
This section proves Proposition~\ref{p:level}; $k$ and $f_2$ are fixed as in \S\ref{ss:bands}. Items (i) to (iii) are proved in \S\ref{ss:mainproof}. The three errors of Lemma~\ref{l:recombination}, as listed in Table~\ref{tab:errors}, are bounded in \S\S\ref{ss:remote}--\ref{ss:fineprojections}, which conclude with the proof of (iv). For the remote residual and the far parts of the projections, the thin coordinate is controlled by its size on the tri-tiles of $\cP_k$. Let $P\in\cP_k$, and let $T$ be its tree. As $I_P\subset E_{Q_P,T}$, the cutoff \eqref{e:treecutoff} of the box $Q_P$ in $T$ dominates $\chi_{I_P,j_P}$, and Lemma~\ref{l:thinpointwise} and Proposition~\ref{p:thinforests}(ii) give
\begin{equation}\label{e:thinbound}
 |\chi_{I_P,j_P}\,\pi_{P_1}f_1|\lesssim2^{-k}\Theta\,\chi_{I_P,j_P}^{\frac56},\qquad P\in\cP_k .
\end{equation}

\subsection{The main terms}\label{ss:mainproof}
The forest estimate applies directly to the part $g_{0,k}$ of $f_3$ outside the level $k$ exceptional set.
\begin{proof}[Proof of Proposition~\ref{p:level}(ii)]
If $h\in L^2(\R)\cap L^\infty(\R)$, Chebyshev's inequality gives
\[
 \|h\|_{p_\gamma,1}\leq p_\gamma\int_0^{\|h\|_\infty}\Big(\frac{\|h\|_2^2}{t^2}\Big)^{\frac{1-\gamma}2}\,\d t=\frac{p_\gamma}\gamma\|h\|_2^{1-\gamma}\|h\|_\infty^{\gamma}.
\]
By Lemma~\ref{l:graded}(ii), therefore,
\[
 \|g_{0,k}\|_{p_\gamma,1}\lesssim(2^{\eps k}\Theta)^{\frac{(2-q)(1-\gamma)}2+\gamma}\leq2^{\eps k}\Theta .
\]
We may assume ${\mathcal{F}_k}\neq\varnothing$, as otherwise $\cP_k=\varnothing$. By Proposition~\ref{p:thinforests}, $\cP_k$ is then a consecutive block, with $\mathsf s_1(\cP_k;f_1)\lesssim2^{-k}\Theta$ by (ii) and $\mathsf M_k\lesssim2^{2\rho k}$ by (iv), and Proposition~\ref{p:forest} gives the claim.
\end{proof}

\begin{proof}[Proof of Proposition~\ref{p:level}(i) and (iii)]
Let $\cW^0$ be the set of the $H\in\cW_k$ with $n_H\leq2^{\eps k+2k}$, and, for $m\geq1$, let $\cW^m$ be the set of those with $2^{\eps k+2(k+m-1)}<n_H\leq2^{\eps k+2(k+m)}$. Let $\mathsf S^m$ be the total length of the intervals of $\cW^m$, and $U^m\coloneqq\sum_{H\in\cW^m}|g_H|$.
By \eqref{e:Ntilde} and Proposition~\ref{p:thinforests}(iv), $\|{\widetilde{N}_k}\|_\rho\lesssim2^{\eps k+2k}$. The intervals of $\cW^m$, $m\geq1$, are disjoint and contained in $\{{\widetilde{N}_k}>C^{-1}2^{\eps k+2(k+m-1)}\}$, where $C$ is the implicit constant in \eqref{e:bandcount}, and Chebyshev's inequality gives $\mathsf S^m\lesssim2^{-2\rho m}$; also $\mathsf S^0\leq|{G_k}|\lesssim1$. By Lemma~\ref{l:graded}(ii), Proposition~\ref{p:sums} applies to $f_3/(C'2^{\eps k}\Theta)$, for an admissible constant $C'$, with $n=2^{\eps k+2(k+m)}$, and gives, as $2\rho/p_\gamma=\rho(1-\gamma)$,
\[
 \|U^m\|_{p_\gamma,1}\lesssim2^{\eps k}\Theta\,2^{(\eps k+2k+2m)(\frac\delta2+\gamma)}\,2^{-\rho(1-\gamma)m}=2^{(1+\frac\delta2+\gamma)\eps k}\,\Theta\,2^{(\delta+2\gamma)k}\,2^{-(\rho-\delta-(\rho+2)\gamma)m}.
\]
The last exponent is negative, and summing over $m\geq0$ we obtain
\[
 \|g_k\|_{p_\gamma,1}\leq\Big\|\sum_{H\in\cW_k}|g_H|\Big\|_{p_\gamma,1}\leq\sum_{m\geq0}\|U^m\|_{p_\gamma,1}\lesssim2^{(1+\frac\delta2+\gamma)\eps k}\,\Theta\,2^{(\delta+2\gamma)k} .
\]
If ${\mathcal{F}_k}=\varnothing$, the form vanishes. Otherwise, Proposition~\ref{p:forest} applies to $\cP_k$, with $\mathsf s_1(\cP_k;f_1)\lesssim2^{-k}\Theta$ and $\mathsf M_k\lesssim2^{2\rho k}$ by Proposition~\ref{p:thinforests}(ii) and (iv), and gives the claim.
\end{proof}

\subsection{The remote coarse residual}\label{ss:remote}
The tri-tiles of $\cP^{\mathrm{rem}}_H$ lie in trees whose tops are far from $H$, compared with their length. At the distance of $H$, the tails of the cutoffs of these tri-tiles pay for the height of the sources and for a crude summation over the trees.

\begin{proposition}\label{p:Crem}
The remote coarse residual satisfies
\[
 |\mathcal E^{\mathrm{rem}}_k|\lesssim\Theta^2\,2^{2\rho k}\,2^{-\frac{\eps Nk}2}.
\]
\end{proposition}
\begin{proof}
Fix $H\in\cW_k$ and a tree $T\in{\mathcal{F}_k}\setminus\mathcal T_H$ which contains tri-tiles of $\cP^{\mathrm{rem}}_H$. As $T$ contains a tri-tile coarse for $H$, it satisfies $2^{-M_3}\ell(I_T)\geq\ell(H)$, the first condition in the definition of $\mathcal T_H$. As $T$ does not see $H$, the second condition fails, and
\begin{equation}\label{e:remote}
 \dist(H,I_T)\geq2^{\eps k}\ell(I_T)\geq2^{\eps k}\ell(H).
\end{equation}
Let $P\in T\cap\cP^{\mathrm{rem}}_H$, and $\lambda\coloneqq2^{-M_3}\ell(I_P)$. By \eqref{e:thinbound}, by the bound $|f_2|\leq1$, and by Lemma~\ref{l:reproduction}(ii),
\[
 |\chi_{I_P,j_P}\,\pi_{P_1}f_1|\lesssim2^{-k}\Theta\,\chi_{I_P,j_P}^{\frac56},\qquad
 |\pi_{P_2}f_2|\lesssim1,\qquad
 |\pi_{P_3}(u_H-g_H)|\lesssim w_\lambda*|u_H| .
\]
As $\chi_{I_P,j_P}^{\frac56}\lesssim\wchi_{I_P}^{N-2}$, by \eqref{e:eta}, and $\wchi_{I_P}(y)\leq\wchi_{I_P}(x)(1+|x-y|/\ell(I_P))$, the convolution with $w_\lambda$, where $\lambda\leq\ell(I_P)$, costs two of its $N$ orders of decay; as $I_P\subset I_T$,
\[
 w_\lambda*\chi_{I_P,j_P}^{\frac56}\lesssim\wchi_{I_P}^{N-2}\leq\Big(\frac{\ell(I_P)}{\dist(H,I_T)}\Big)^{N-2}\qquad\text{on }H .
\]
By Lemma~\ref{l:graded}(ii), $\|u_H\|_1\leq\ell(H)\av{f_3}{q,H}\lesssim2^{\eps k}\Theta\,\ell(H)$. Therefore
\[
 |\mathcal L_P(u_H-g_H)|\lesssim2^{-k}\Theta\int_H|u_H|\,\big(w_\lambda*\chi_{I_P,j_P}^{\frac56}\big)\lesssim2^{(\eps-1)k}\,\Theta^2\,\ell(H)\Big(\frac{\ell(I_P)}{\dist(H,I_T)}\Big)^{N-2}.
\]
For each length $t$, the tree $T$ contains at most $\ell(I_T)/t$ tri-tiles $P$ with $\ell(I_P)=t$, by Lemma~\ref{l:tree}(i). Summing over the lengths $t=2^{-Jj}\leq\ell(I_T)$, which form a geometric sequence, we obtain
\[
 \sum_{P\in T\cap\cP^{\mathrm{rem}}_H}\Big(\frac{\ell(I_P)}{\dist(H,I_T)}\Big)^{N-2}\leq\sum_{t\leq\ell(I_T)}\frac{\ell(I_T)}t\Big(\frac t{\dist(H,I_T)}\Big)^{N-2}\lesssim\Big(\frac{\ell(I_T)}{\dist(H,I_T)}\Big)^{N-2}.
\]
If $x\in H$, then $\dist(x,I_T)\leq\dist(H,I_T)+\ell(H)\leq2\dist(H,I_T)$, by \eqref{e:remote}. Hence, using \eqref{e:remote} once more,
\[
 \frac{\ell(I_T)}{\dist(H,I_T)}\leq3\,\wchi_{I_T}(x)\quad(x\in H),\qquad
 \ell(H)\Big(\frac{\ell(I_T)}{\dist(H,I_T)}\Big)^{N-2}\lesssim2^{-\frac{\eps k(N-2)}2}\int_H\wchi_{I_T}^{\frac{N-2}2} .
\]
We sum over the trees $T$, and then over the disjoint intervals $H$. As the integral of $\wchi_{I_T}^{\frac{N-2}2}$ over $\R$ is $\lesssim|I_T|$, we obtain
\[
 |\mathcal E^{\mathrm{rem}}_k|\lesssim2^{(\eps-1)k}\,2^{-\frac{\eps k(N-2)}2}\,\Theta^2\,\mathsf M_k ,
\]
and the bound $\mathsf M_k\lesssim2^{2\rho k}$ of Proposition~\ref{p:thinforests}(iv) concludes the proof, as $2\eps<1$.
\end{proof}

\subsection{The sources at fine scales}\label{ss:finesources}
The following estimate quantifies the separation of $H$ from the support of $f_2$. In its applications, $\lambda$ is the spatial scale of the broad coordinates of a fine tri-tile.

\begin{lemma}\label{l:separation}
Let $H\in\cW_k$, $0<\lambda\leq\ell(H)$ and $1\leq b,p\leq2$. If $u\in L^p(\R)$ vanishes at every point at distance at least $2^{\eps k-1}\ell(H)$ from $H$, then
\[
 \int_\R\mathrm S_{\lambda,b}f_2\;\mathrm S_{\lambda,p}u\lesssim\big(2^{\eps k}\ell(H)\big)^{\frac1{p'}}\Big[\frac\lambda{2^{\eps k}\ell(H)}\Big]^{\frac{N-1}2}\|u\|_p .
\]
\end{lemma}
\begin{proof}
By Lemma~\ref{l:graded}(iii), the function $f_2$ vanishes at every point at distance less than $2^{\eps k}\ell(H)$ from $H$. We split $\R$ halfway between the supports of $u$ and $f_2$, into
\[
 A\coloneqq\big\{x\in\R:\dist(x,H)<3\cdot2^{\eps k-2}\ell(H)\big\},\qquad |A|\leq3\cdot2^{\eps k}\ell(H),
\]
and its complement. The points of $A$ lie at distance at least $2^{\eps k-2}\ell(H)$ from the support of $f_2$, and each $x\notin A$ lies at distance at least $\frac13\dist(x,H)$ from the support of $u$. The integral of $w_\lambda$ outside the interval of center $0$ and length $2^{\eps k-1}\ell(H)$ is $\lesssim[\lambda/(2^{\eps k}\ell(H))]^{N-1}$, and $|f_2|\leq1$. Hence
\[
 \mathrm S_{\lambda,b}f_2\lesssim\Big[\frac\lambda{2^{\eps k}\ell(H)}\Big]^{\frac{N-1}b}\ \text{ on }A,\qquad
 \mathrm S_{\lambda,b}f_2\lesssim1,\qquad
 \mathrm S_{\lambda,p}u(x)\lesssim\frac{\|u\|_p}{\lambda^{\frac1p}}\Big(\frac\lambda{\dist(x,H)}\Big)^{\frac Np}\ \text{ for }x\notin A .
\]
Moreover $\|\mathrm S_{\lambda,p}u\|_p\leq\|w_\lambda\|_1^{\frac1p}\|u\|_p\lesssim\|u\|_p$. On $A$, H\"older's inequality and the first bound give the first estimate below. Outside $A$, the last two bounds and the integration of $\dist(x,H)^{-\frac Np}$ over $\R\setminus A$ give the second one:
\begin{align*}
 \int_A\mathrm S_{\lambda,b}f_2\,\mathrm S_{\lambda,p}u&\lesssim|A|^{\frac1{p'}}\Big[\frac\lambda{2^{\eps k}\ell(H)}\Big]^{\frac{N-1}b}\|u\|_p,\\
 \int_{\R\setminus A}\mathrm S_{\lambda,b}f_2\,\mathrm S_{\lambda,p}u&\lesssim\big(2^{\eps k}\ell(H)\big)^{\frac1{p'}}\Big[\frac\lambda{2^{\eps k}\ell(H)}\Big]^{\frac{N-1}p}\|u\|_p .
\end{align*}
As $b,p\leq2$ and $\lambda\leq2^{\eps k}\ell(H)$, the lemma follows.
\end{proof}

At the scale $\lambda=2^{-M_3}\ell(I_P)$ of a fine tri-tile, the separation produces the factor $2^{-\frac{\eps k(N-1)}2}$, which more than compensates for the height $2^{\eps k}\Theta$ of the sources.

\begin{proposition}\label{l:Fu}
Let $H\in\cW_k$, and let $u\in L^q(\R)$ vanish at every point at distance at least $2^{\eps k-1}\ell(H)$ from $H$. Then
\begin{equation}\label{e:finenear}
 \sum_{P\in\cP^{\mathrm{fine}}_H}|\mathcal L_P(u)|\lesssim\Theta\,\big(2^{\eps k}\ell(H)\big)^{\frac1{q'}}\,2^{-\frac{\eps k(N-1)}2}\,\|u\|_q .
\end{equation}
In particular, the original sources at fine scales satisfy
\[
 |\mathcal E^u_k|\lesssim\Theta^2\,2^{-\frac{\eps Nk}4}\,|{G_k}| .
\]
\end{proposition}
\begin{proof}
Fix a length $t=2^{-Jj}$ with $\lambda\coloneqq2^{-M_3}t<\ell(H)$. Let $I$ be a $J$-dyadic interval of length $t$ with $I\not\subset G_0$, so that $I$ contains a point where $\M_2f_1\leq\Theta$. By \eqref{e:badpointwise} with $s=2$, for which $\frac1a=\frac32-\frac1q$, and as $\chi_{I,j}\lesssim\wchi_I^{N^2-1}$ by \eqref{e:eta}, while $\wchi_I^{\frac N2}\,\mathrm S_{t,2}f_1\leq\av{f_1}{2,I,+N/2}\lesssim\inf_{3I}\M_2f_1\leq\Theta$ by \eqref{e:Sweight} and \eqref{e:tailmax},
\[
 \sum_{P:\,I_P=I}\big|\chi_{I,j}\,\pi_{P_1}f_1\,\pi_{P_2}f_2\,\pi_{P_3}u\big|\lesssim\chi_{I,j}\,\mathrm S_{t,2}f_1\;\mathrm S_{\lambda,a}f_2\;\mathrm S_{\lambda,q}u\lesssim\Theta\,\wchi_I^2\;\mathrm S_{\lambda,a}f_2\;\mathrm S_{\lambda,q}u .
\]
The intervals of length $t$ tile $\R$, so that their functions $\wchi_I^2$ add up to at most a constant. Integrating, and applying Lemma~\ref{l:separation} with $b=a$ and $p=q$, we obtain
\[
 \sum_{\substack{P\in\cP_{\mathrm{good}}\\ \ell(I_P)=t}}|\mathcal L_P(u)|\lesssim\Theta\int_\R\mathrm S_{\lambda,a}f_2\;\mathrm S_{\lambda,q}u\lesssim\Theta\,\big(2^{\eps k}\ell(H)\big)^{\frac1{q'}}\Big[\frac\lambda{2^{\eps k}\ell(H)}\Big]^{\frac{N-1}2}\|u\|_q .
\]
The tri-tiles of $\cP^{\mathrm{fine}}_H$ are good, with $2^{-M_3}\ell(I_P)<\ell(H)$, and their lengths form a geometric sequence. Summing over these lengths, we obtain \eqref{e:finenear}. By Lemma~\ref{l:graded}(ii), $\|u_H\|_q\lesssim2^{\eps k}\Theta\,\ell(H)^{\frac1q}$, and \eqref{e:finenear} with $u=u_H$ gives
\[
 \sum_{P\in\cP^{\mathrm{fine}}_H}|\mathcal L_P(u_H)|\lesssim\Theta^2\,\ell(H)\,2^{\eps k(1+\frac1{q'})}\,2^{-\frac{\eps k(N-1)}2}\leq\Theta^2\,2^{-\frac{\eps Nk}4}\,\ell(H),
\]
as $N\geq10$. We sum over the disjoint intervals $H\subset {G_k}$.
\end{proof}

\subsection{The projections at fine scales}\label{ss:fineprojections}
The error $\mathcal E^g_k$ pairs the projections $g_H$, which form the $L^2$ part of the decomposition of $b_k$, with the fine tri-tiles, at which the replacement is not exact. As in \cite{Zyg}, it is handled by $L^2$ estimates with extra decay, along the last two rows of Table~\ref{tab:errors}.

\begin{proposition}\label{p:Fg}
The projections at fine scales satisfy
\[
 |\mathcal E^g_k|\lesssim\Theta^2\,2^{(2\rho+3)k}\,2^{-\frac{\eps Nk}2}.
\]
\end{proposition}
\begin{proof}
Let $H\in\cW_k$ with $\mathcal T_H\neq\varnothing$; otherwise $g_H=0$. We split  \[
g_H=g_H^{\mathrm{near}}+g_H^{\mathrm{far}}, \qquad
 g_H^{\mathrm{near}}\coloneqq g_H\ind_{ 2^{\eps k} H} .
\]
As $\Omega_H\neq\varnothing$, \eqref{e:bandcount} gives $n_H\lesssim\inf_H{\widetilde{N}_k}$. By Lemma~\ref{l:localprojection} and Lemma~\ref{l:graded}(ii), for every $D\geq0$,
\begin{equation}\label{e:gHbounds}
 \|g_H\|_2\lesssim n_H^{\frac\delta2}\,2^{\eps k}\Theta\,\ell(H)^{\frac12},\qquad
 |g_H|\leq\av{g_H}{\infty,H,-D}\,\wchi_H^D\lesssim_D n_H^{\frac1q}\,2^{\eps k}\Theta\,\wchi_H^D .
\end{equation}

\subsubsection*{The near part} The function $g_H^{\mathrm{near}}$ vanishes at every point at distance at least $2^{\eps k-1}\ell(H)$ from $H$, and H\"older's inequality on $2^{\eps k}H$ gives $\|g_H^{\mathrm{near}}\|_q\leq(2^{\eps k}\ell(H))^{\frac1q-\frac12}\|g_H\|_2$. Hence \eqref{e:finenear}, \eqref{e:gHbounds} and \eqref{e:bandcount} give
\[
 \sum_{P\in\cP^{\mathrm{fine}}_H}|\mathcal L_P(g_H^{\mathrm{near}})|\lesssim\Theta\,\big(2^{\eps k}\ell(H)\big)^{\frac12}\,2^{-\frac{\eps k(N-1)}2}\,\|g_H\|_2\lesssim2^{-\frac{\eps k(N-4)}2}\,\Theta^2\int_H{\widetilde{N}_k}^{\frac\delta2} .
\]
By H\"older's inequality, as $|{G_k}|\lesssim1$, and by \eqref{e:Ntilde} and Proposition~\ref{p:thinforests}(iv),
\[
 \int_{{G_k}}{\widetilde{N}_k}^{\frac\delta2}\lesssim\|{\widetilde{N}_k}\|_\rho^{\frac\delta2}\lesssim2^{(\eps+2)k} .
\]
Summing over $H$, the near parts contribute $\lesssim\Theta^2\,2^{(2+3\eps)k}\,2^{-\frac{\eps Nk}2}$.

\subsubsection*{The far part} Let
\[
 U^{\mathrm{far}}\coloneqq\sum_{H\in\cW_k}|g_H^{\mathrm{far}}|,\qquad \Psi^\star_T\coloneqq\sup_{s>0}|\Psi_{T,<s}|,
\]
where $\Psi_{T,<s}$ is the truncation \eqref{e:Psitrunc} of the tree sum of $T$, defined in \S\ref{ss:cotlar}. As $\cP_k$ is the disjoint union of the trees of ${\mathcal{F}_k}$, and the tri-tiles of a tree $T$ which are fine for $H$ are those $P\in T$ with $\ell(I_P)<2^{M_3}\ell(H)$, we have
\[
 \Big|\sum_{H\in\cW_k}\Lambda_{\cP^{\mathrm{fine}}_H}(f_1,f_2,g_H^{\mathrm{far}})\Big|=\Big|\sum_{T\in{\mathcal{F}_k}}\ \sum_{H\in\cW_k}\big\langle g_H^{\mathrm{far}},\Psi_{T,<2^{M_3}\ell(H)}\big\rangle\Big|\leq\sum_{T\in{\mathcal{F}_k}}\int_\R U^{\mathrm{far}}\Psi^\star_T .
\]
By the Cauchy--Schwarz inequality, by Proposition~\ref{p:stm}, which applies as the trees of ${\mathcal{F}_k}$ are convex and $|f_2|\leq1$, and by Proposition~\ref{p:thinforests}(ii),
\[
 \int_\R U^{\mathrm{far}}\Psi^\star_T\leq|I_T|^{\frac12}\av{\Psi^\star_T}{2,I_T,-}\big\|\wchi_{I_T}^{10}U^{\mathrm{far}}\big\|_2\lesssim2^{-k}\Theta|I_T|^{\frac12}\big\|\wchi_{I_T}^{10}U^{\mathrm{far}}\big\|_2 .
\]
As $\sum_{T\in{\mathcal{F}_k}}|I_T|=\|N_k\|_1\leq\mathsf M_k$, the Cauchy--Schwarz and H\"older inequalities give
\[
 \sum_{T\in{\mathcal{F}_k}}\int_\R U^{\mathrm{far}}\Psi^\star_T\lesssim2^{-k}\Theta\,\mathsf M_k^{\frac12}\Big(\int_\R (U^{\mathrm{far}})^2\sum_{T\in{\mathcal{F}_k}}\wchi_{I_T}^{20}\Big)^{\frac12}\leq2^{-k}\Theta\mathsf M_k^{\frac12}\|U^{\mathrm{far}}\|_4\,\Big\|\sum_{T\in{\mathcal{F}_k}}\wchi_{I_T}^{20}\Big\|_2^{\frac12} .
\]
By \eqref{e:dualmax} and Proposition~\ref{p:thinforests}(iv), the last factor is at most a constant times $\|N_k\|_2^{\frac12}\lesssim2^k\mathsf M_k^{\frac14}$. On the support of $g_H^{\mathrm{far}}$, which lies outside $2^{\eps k}H$, we have $\wchi_H\leq2^{1-\eps k}$, and \eqref{e:gHbounds} with $D=N$ gives
\[
 |g_H^{\mathrm{far}}|\lesssim n_H^{\frac1q}\,2^{\eps k}\Theta\,2^{-\eps(N-2)k}\,\wchi_H^2 .
\]
By \eqref{e:dualmax}, as the intervals $H$ are disjoint and $n_H\lesssim\inf_H{\widetilde{N}_k}$, and by \eqref{e:Ntilde} and Proposition~\ref{p:thinforests}(iv),
\[
 \|U^{\mathrm{far}}\|_4\lesssim2^{\eps k}\Theta\,2^{-\eps(N-2)k}\,\big\|{\widetilde{N}_k}^{\frac1q}\ind_{{G_k}}\big\|_4\leq2^{\eps k}\Theta\,2^{-\eps(N-2)k}\|{\widetilde{N}_k}\|_{4/q}^{\frac1q}\lesssim2^{\eps k}\Theta\,2^{-\eps(N-2)k}\,2^{\frac{(\eps+2)k}q}\mathsf M_k^{\frac14}.
\]
Collecting these bounds, we see that the far parts contribute at most a constant times
\[
 2^{-k}\Theta\,\mathsf M_k^{\frac12}\cdot2^{\eps k}\Theta\,2^{-\eps(N-2)k}\,2^{\frac{(\eps+2)k}q}\mathsf M_k^{\frac14}\cdot2^k\mathsf M_k^{\frac14}\leq\Theta^2\,2^{(2+4\eps)k}\,2^{-\eps Nk}\,\mathsf M_k\lesssim\Theta^2\,2^{(2\rho+3)k}\,2^{-\eps Nk},
\]
as $q>1$ and $4\eps<1$. Together with the near parts, this proves the claim.
\end{proof}

\begin{proof}[Proof of Proposition~\ref{p:level}(iv)]
By Lemma~\ref{l:recombination}, the difference of the two forms is $\mathcal E^u_k-\mathcal E^g_k+\mathcal E^{\mathrm{rem}}_k$. As $|{G_k}|\lesssim1$, Propositions~\ref{l:Fu}, \ref{p:Fg} and~\ref{p:Crem} bound these errors by constant multiples of
\[
 \Theta^2\,2^{-\frac{\eps Nk}4},\qquad\Theta^2\,2^{(2\rho+3)k}\,2^{-\frac{\eps Nk}2},\qquad\Theta^2\,2^{2\rho k}\,2^{-\frac{\eps Nk}2},
\]
respectively, and each of them is at most $\Theta^2\,2^{(2\rho+3)k}\,2^{-\frac{\eps Nk}4}$.
\end{proof}

\section{A Cotlar estimate for tree sums}\label{s:singletree}
This section proves Proposition~\ref{p:stm}. Throughout, $T$ is a convex tree, $f_1\in L^{p_0}(\R)$ for some $2\leq p_0<\infty$, and, by homogeneity, $|f_2|\leq1$.

\subsection{Localization}\label{ss:stmsetup}
Let $\sigma\coloneqq \mathsf s_1(T;f_1)$. By Remark~\ref{r:modulation} with $\zeta=\xi_T$, which multiplies all the functions $\Psi_P$, $P\in T$, by the same unimodular function, we may assume that $\xi_T=0$. By Lemma~\ref{l:tree}(iii),
\[
 \Psi_{T,<s}=\sum_{\substack{A\subset \{1,2,3\}, A \neq\varnothing\\ T_A \neq \varnothing}}\Psi_{T_A,<s},\qquad \mathsf s_1(T_A;f_1)\leq\sigma,
\]
 and the $T_A$ are trees with the top data and the cutoffs $\wchi_j$ of $T$. We fix such an $A$, let $J_A\coloneqq J_{T_A}$, and let $a_{j,i}$ be the symbol of $\pi_{j,i}$, $j\in J_A$. By \eqref{e:chiadd}, the functions $\Psi_P$ with $P\in T_A$ and $Q_P=Q^j$ add up to the \emph{$j$-th summand}
$
 \pi_{j,3}^*\big(\overline{\wchi_j\,\pi_{j,1}f_1\,\pi_{j,2}f_2}\big),
$
and the truncations of the sum over $T_A$ are its tails
\[
 \Psi_n\coloneqq\sum_{\substack{j\in J_A\\j\geq n}}\pi_{j,3}^*\big(\overline{\wchi_j\,\pi_{j,1}f_1\,\pi_{j,2}f_2}\big),\qquad n\in J_A .
\]
Let $\Psi_A\coloneqq\Psi_{\min J_A}$ be the untruncated sum, and
\[
 \Psi^\star_A\coloneqq\max_{n\in J_A}|\Psi_n|=\sup_{s>0}|\Psi_{T_A,<s}|
\]
the maximal truncation. Proposition~\ref{p:stm} follows if we show that
\begin{equation}
\label{e:theonetoprove}
 \av{\Psi^\star_A}{2,I_T,-}\lesssim\sigma.
\end{equation}

The boxes have side lengths $\ell(Q^j_i)=2^{M_i+Jj}$, where $M_1=0$ and $|M_2-M_3|\leq1$, and the scales $2^{Jj}$, $j\in J_A$, differ by factors of at least $2^J$, which is much larger than the powers of $C_0$ occurring below. By Lemma~\ref{l:tree}(ii), and as the tri-tiles of $T_A$ are $i$-lacunary for $i\in A$,
\begin{equation}\label{e:symbolsupport}
 \supp a_{j,i}\subset\bigl[-5C_0\,\ell(Q^j_i),5C_0\,\ell(Q^j_i)\bigr],\qquad \supp a_{j,i}\cap\big(-\tfrac12\ell(Q^j_i),\tfrac12\ell(Q^j_i)\big)=\varnothing\quad\text{if }i\in A .
\end{equation}
By Lemma~\ref{l:thinpointwise}, as $\wchi_j\leq\chi_{I_T,j}$, and by \eqref{e:chiadd}, the thin factors decay away from $I_T$ at their spatial scales, that is
\begin{equation}\label{e:thindecay}
 |\wchi_j\,\pi_{j,1}f_1|\lesssim\sigma\,\wchi_j^{\frac56}\leq\sigma\,\chi_{I_T,j}^{\frac56}\lesssim\sigma\big(1+2^{Jj}\dist(\cdot,I_T)\big)^{-N},\qquad j\in J_A .
\end{equation}

\begin{lemma}\label{l:stmlocal}
With the notation above,
\[
 \Psi^\star_A(x)\lesssim\sigma\,\wchi_{I_T}(x)^{N-2},\qquad x\notin3I_T .
\]
\end{lemma}
\begin{proof}
The kernel of $\pi_{j,3}^*$ is bounded by a constant times $w_{2^{-M_3-Jj}}$, where $2^{-M_3-Jj}\leq2^{-Jj}$, and $|\pi_{j,2}f_2|\lesssim1$. Hence, by \eqref{e:thindecay},
\[
 \big|\pi_{j,3}^*\big(\overline{\wchi_j\,\pi_{j,1}f_1\,\pi_{j,2}f_2}\big)\big|\lesssim\sigma\big(1+2^{Jj}\dist(\cdot,I_T)\big)^{2-N},\qquad j\in J_A .
\]
As $\Psi^\star_A$ is at most the sum of the absolute values of the summands, and the numbers $2^{Jj}\ell(I_T)\geq1$ grow geometrically in $j\in J_A$, the claim follows by summing over $j$.
\end{proof}
As $N\gg 1$ by \S\ref{ss:parameters}, Lemma~\ref{l:stmlocal} takes care of the contribution of $\R\setminus3I_T$ to \eqref{e:theonetoprove}. As $\wchi_{I_T}\geq\frac12$ on $3I_T$, it remains to show that
\begin{equation}\label{e:stmglobal}
 \|\Psi^\star_A\|_2\lesssim\sigma|I_T|^{\frac12}.
\end{equation}
Similarly, only the values of $f_2$ near $I_T$ matter. The maximal truncation $\Psi^\star_A$ is sublinear in $f_2$, and at most the sum of the absolute values of the summands. As $\|\pi_{j,3}^*h\|_2\leq\|h\|_2$, the contribution of $f_2\ind_{\R\setminus3I_T}$ to the left side of \eqref{e:stmglobal} is therefore at most
\begin{equation}\label{e:flat}
 \sum_{j\in J_A}\big\|\wchi_j\pi_{j,1}f_1\cdot\pi_{j,2}\big(f_2\ind_{\R\setminus3I_T}\big)\big\|_2\lesssim\sigma|I_T|^{\frac12}.
\end{equation}
Indeed, the kernel of $\pi_{j,2}$ is bounded by a constant times $w_{2^{-M_2-Jj}}$, where $2^{-M_2-Jj}\leq2^{-Jj}$, so that
\[
 \big|\pi_{j,2}\big(f_2\ind_{\R\setminus3I_T}\big)\big|\lesssim1\quad\text{on }\R,\qquad \big|\pi_{j,2}\big(f_2\ind_{\R\setminus3I_T}\big)\big|\lesssim\big(2^{Jj}\ell(I_T)\big)^{1-N}\quad\text{on }2I_T .
\]
Splitting the $L^2$ norm over $2I_T$ and its complement, and using \eqref{e:thindecay}, the $j$-th term of \eqref{e:flat} is $\lesssim\sigma|I_T|^{\frac12}(2^{Jj}\ell(I_T))^{1-N}$, and the numbers $2^{Jj}\ell(I_T)\geq1$ grow geometrically in $j\in J_A$. Thus we may and will assume that $f_2$ vanishes outside $3I_T$, and in particular
\[
 \|f_2\|_p\lesssim|I_T|^{\frac1p},\qquad 1\leq p<\infty .
\]

\subsection{Cotlar's identity}\label{ss:stmcotlar}
For $\kappa>0$, let $L_\kappa$ be the Fourier multiplier with symbol $\psi_0(\cdot/\kappa)$, where $\psi_0$ is a real-valued even smooth function, equal to $1$ on $[-1,1]$ and supported in $[-2,2]$. Then $L_\kappa$ commutes with complex conjugation, and $|L_\kappa h|\lesssim\M h$. For $n\in J_A$, let
\[
 L_n\coloneqq L_{\kappa_n},\qquad \kappa_n\coloneqq5C_0\,2^{M_3+J(n-1)}.
\]
By \eqref{e:symbolsupport}, the $j$-th summand has Fourier support in $[-5C_0\,2^{M_3+Jj},5C_0\,2^{M_3+Jj}]$, which is contained in $[-\kappa_n,\kappa_n]$ if $j<n$. Thus $L_n$ leaves the summands with $j<n$ unchanged. As in Cotlar's argument, the truncation $\Psi_n$ is therefore the untruncated sum minus its low-pass part, plus the low-pass part of $\Psi_n$ itself:
\begin{equation}\label{e:cotlar}
 \Psi_n=\Psi_A-L_n\Psi_A+L_n\Psi_n,\quad n\in J_A,\qquad\text{so that}\qquad\Psi^\star_A\lesssim|\Psi_A|+\M\Psi_A+\sup_{n\in J_A}|L_n\Psi_n| .
\end{equation}
By the maximal theorem, \eqref{e:stmglobal} follows from the next two lemmas, which bound the untruncated sum and the low-pass parts of the truncations.

\begin{lemma}\label{l:stmuntrunc}
With the notation above, $\|\Psi_A\|_2\lesssim\sigma|I_T|^{\frac12}$.
\end{lemma}

\begin{lemma}\label{l:stmlowpass}
With the notation above,
\[
 \Big\|\sup_{n\in J_A}|L_n\Psi_n|\Big\|_2\lesssim\sigma|I_T|^{\frac12}.
\]
\end{lemma}
\begin{proof}[Proof of Proposition~\ref{p:stm}]
By Lemma~\ref{l:stmlocal}, it suffices to prove the $L^2$ bound \eqref{e:stmglobal} for each set $A$, and, by \eqref{e:flat}, for $f_2$ vanishing outside $3I_T$. It follows from \eqref{e:cotlar}, the maximal theorem and Lemmas~\ref{l:stmuntrunc} and~\ref{l:stmlowpass}.
\end{proof}
We prove Lemmas~\ref{l:stmuntrunc} and~\ref{l:stmlowpass} in \S\ref{ss:stmnotlac} if the thin coordinate is not lacunary, that is, if $1\notin A$, and in \S\S\ref{ss:stmlac}--\ref{ss:stmlowpass} if $1\in A$.

\subsection{Nonlacunary thin coordinate}\label{ss:stmnotlac}
\begin{proof}[Proof of Lemmas~\ref{l:stmuntrunc} and~\ref{l:stmlowpass} for $1\notin A$]
Let $1\notin A$. As the thin coordinate is not lacunary, $\supp a_{j,1}\subset[-\frac32\cdot2^{Jj},\frac32\cdot2^{Jj}]$, so that, by \eqref{e:chiadd} and the degenerate regime \eqref{e:degenerate}, the thin factors have frequencies much lower than those of the broad coordinates:
\[
 \supp\widehat{\wchi_j\pi_{j,1}f_1}\subset\big[-2\cdot2^{Jj},2\cdot2^{Jj}\big]\subset\big[-2^{M_3+Jj-5},2^{M_3+Jj-5}\big].
\]
Let
\[
 m_j\coloneqq a_{j,2}\quad\text{if }2\in A,\qquad m_j\coloneqq\big(1-\psi_0(2^{4-M_3-Jj}\,\cdot)\big)\,a_{j,2}\quad\text{if }2\notin A ,
\]
which vanishes on $(-2^{M_3+Jj-4},2^{M_3+Jj-4})$ in both cases. We claim that
\begin{equation}\label{e:lacout}
 \pi_{j,3}^*\big(\overline{\wchi_j\pi_{j,1}f_1\,\pi_{j,2}f_2}\big)=\pi_{j,3}^*\big(\overline{\wchi_j\pi_{j,1}f_1\,T_{m_j}f_2}\big),
\end{equation}
and that this function has Fourier support in the annulus
\[
 \mathcal O_j\coloneqq\big\{2^{M_3+Jj-3}\leq|\xi|\leq5C_0\,2^{M_3+Jj}\big\}.
\]
Indeed, if $2\notin A$, then $3\in A$, and $a_{j,3}$ vanishes on $(-2^{M_3+Jj-1},2^{M_3+Jj-1})$, which contains the frequencies of the product of $\wchi_j\pi_{j,1}f_1$ with the part of $\pi_{j,2}f_2$ removed by $m_j$. The Fourier support follows from \eqref{e:symbolsupport}, from that of $\wchi_j\pi_{j,1}f_1$, and from the vanishing of $a_{j,2}$ if $2\in A$, or of $a_{j,3}$ if $3\in A$, near the origin.

The annuli $\mathcal O_j$, $j\in J_A$, are pairwise disjoint, and the symbol of $L_n$ vanishes on those with $j\geq n$, as $2\kappa_n<2^{M_3+Jn-3}$. Hence $L_n\Psi_n=0$ for every $n\in J_A$, which proves Lemma~\ref{l:stmlowpass}. By \eqref{e:symbolsupport}, the symbols $m_j$ are supported in the annuli $\{2^{M_3+Jj-4}\leq|\xi|\leq5C_0\,2^{M_2+Jj}\}$, which are pairwise disjoint, as $|M_2-M_3|\leq1$; moreover, $|m_j|\lesssim1$. By orthogonality and by \eqref{e:thindecay},
\[
 \|\Psi_A\|_2\leq\Big(\sum_{j\in J_A}\big\|\wchi_j\pi_{j,1}f_1\,T_{m_j}f_2\big\|_2^2\Big)^{\frac12}\lesssim\sigma\Big(\sum_{j\in J_A}\big\|T_{m_j}f_2\big\|_2^2\Big)^{\frac12}\lesssim\sigma\|f_2\|_2\lesssim\sigma|I_T|^{\frac12},
\]
which proves Lemma~\ref{l:stmuntrunc}.
\end{proof}

\subsection{Lacunary thin coordinate: the untruncated sum}\label{ss:stmlac}
Let $1\in A$. Let $\psi$ be a smooth function with $0\leq\psi\leq1$, supported in $\{C_0^{-2}\leq|\xi|\leq C_0^2\}$ and equal to $1$ on $\{\frac1{10}\leq|\xi|\leq5000C_0\}$, and let $\Delta_j$ be the Fourier multiplier with symbol $\psi(2^{-Jj}\,\cdot)$. These symbols have pairwise disjoint supports. By Proposition~\ref{p:thinprojection}, the symbol of $\Delta_j$ equals $1$ on the Fourier support of $\wchi_j\pi_{j,1}f_1$, and vanishes on those of $\wchi_{j'}\pi_{j',1}f_1$, $j'\neq j$. Hence, for the function $\Pi f_1$ defined there,
\[
 \wchi_j\,\pi_{j,1}f_1=\Delta_j\Pi f_1,\quad j\in J_A,\qquad \|\Pi f_1\|_p\lesssim\sigma|I_T|^{\frac1p},\quad p=2,4 .
\]
Thus the thin factors, whose spatial cutoffs $\wchi_j$ vary with $j$, are Littlewood--Paley pieces of the single function $\Pi f_1$, and
\[
 \Psi_A=\sum_{j\in J_A}\pi_{j,3}^*\big(\overline{\Delta_j\Pi f_1\cdot\pi_{j,2}f_2}\big)
\]
involves only Fourier multipliers of the fixed functions $\Pi f_1$ and $f_2$. This is the structure of the paraproducts of Proposition~\ref{p:paraproduct}.

\begin{proof}[Proof of Lemma~\ref{l:stmuntrunc} for $1\in A$]
For $g\in L^2(\R)$,
\[
 \langle g,\Psi_A\rangle=\sum_{j\in J_A}\int_\R\Delta_j\Pi f_1\cdot\pi_{j,2}f_2\cdot\pi_{j,3}g .
\]
By the choice of $\psi$ and by \eqref{e:symbolsupport}, the symbols of $\Delta_j$, $\pi_{j,2}$ and $\pi_{j,3}$, divided by admissible constants, are bump functions adapted to the intervals
\[
 \big\{|\xi|\leq C_0^2\,2^{Jj}\big\},\qquad\big\{|\xi|\leq5C_0\,2^{M_2+Jj}\big\},\qquad\big\{|\xi|\leq5C_0\,2^{M_3+Jj}\big\},
\]
and the symbol of $\Delta_j$ vanishes at the origin. Proposition~\ref{p:paraproduct}, applied with the exponents $(4,4,2)$ and the offsets $2\log_2C_0$, $M_2+\log_2(5C_0)$ and $M_3+\log_2(5C_0)$, with these symbols at the indices $Jj$, $j\in J_A$, and with zero symbols at the other indices, bounds this sum, uniformly in $M_2$ and $M_3$, by a constant times
\[
 \|\Pi f_1\|_4\|f_2\|_4\|g\|_2\lesssim\sigma|I_T|^{\frac12}\|g\|_2 .
\]
\end{proof}

\subsection{Lacunary thin coordinate: the low-pass parts}\label{ss:stmlowpass}
We keep $1\in A$ and the notation of \S\ref{ss:stmlac}. In the low-pass parts of the truncations, the broad symbols may be frozen at the origin, by the following standard observation. If $a$ is a function with $|\partial^ka|\leq\varrho^{-k}$ for $0\leq k\leq2$, and $0<\kappa\leq\varrho$, then
\begin{equation}\label{e:freeze}
 \big|L_\kappa T_ah-a(0)\,L_\kappa h\big|\lesssim\frac\kappa\varrho\,\M h .
\end{equation}
Indeed, $L_\kappa T_a-a(0)L_\kappa$ is the multiplier with symbol $\psi_0(\cdot/\kappa)\,(a-a(0))$, which is supported in $[-2\kappa,2\kappa]$, and whose derivatives of order $k\leq2$ are bounded by constant multiples of $\frac\kappa\varrho\,\kappa^{-k}$; hence its kernel is bounded by a constant times $\frac\kappa\varrho\,\kappa\,(1+\kappa|x|)^{-2}$.

\begin{proof}[Proof of Lemma~\ref{l:stmlowpass} for $1\in A$]
Let $\widetilde\psi$ be a smooth function, supported in $\{C_0^{-4}\leq|\xi|\leq C_0^4\}$ and equal to $1$ on $\{C_0^{-3}\leq|\xi|\leq C_0^3\}$, and let $D_j$ be the composition of $\pi_{j,2}$ with the Fourier multiplier with symbol $\widetilde\psi(2^{-Jj}\,\cdot)$. We show that
\begin{equation}\label{e:lowpass}
 \sup_{n\in J_A}|L_n\Psi_n|\lesssim\mathsf V+\M\mathsf W+\M\M\mathsf F,
\end{equation}
where
\[
 \mathsf V\coloneqq\Big(\sum_{j\in J_A}\big(\M\Delta_j\Pi f_1\big)^2\Big)^{\frac12},\qquad
 \mathsf W\coloneqq\sum_{j\in J_A}|\Delta_j\Pi f_1|\,|D_jf_2|,\qquad
 \mathsf F\coloneqq\sum_{j\in J_A}a_{j,2}(0)\,a_{j,3}(0)\,\Delta_j\Pi f_1 .
\]
These three functions have norms $\lesssim\sigma|I_T|^{\frac12}$ in $L^2(\R)$, so that \eqref{e:lowpass} implies Lemma~\ref{l:stmlowpass}. For $\mathsf V$ and $\mathsf F$, this follows from the maximal theorem and the orthogonality of the pieces $\Delta_j\Pi f_1$, as $\|\Pi f_1\|_2\lesssim\sigma|I_T|^{\frac12}$. The symbols of the $\Delta_j$ and of the $D_j$ are supported in pairwise disjoint annuli, and, as $\ell(Q^j_2)\geq2^{Jj}$, their derivatives of order $k\leq K$ are bounded by constant multiples of $2^{-Jjk}$, uniformly in $M_2$. By the Cauchy--Schwarz and H\"older inequalities, and the Littlewood--Paley inequality in $L^4(\R)$ for both families,
\[
 \|\mathsf W\|_2\lesssim\Big\|\Big(\sum_{j\in J_A}|\Delta_j\Pi f_1|^2\Big)^{\frac12}\Big\|_4\,\Big\|\Big(\sum_{j\in J_A}|D_jf_2|^2\Big)^{\frac12}\Big\|_4\lesssim\|\Pi f_1\|_4\|f_2\|_4\lesssim\sigma|I_T|^{\frac12}.
\]

We turn to the proof of \eqref{e:lowpass}, and fix $n\in J_A$. Recall that the symbol of $L_n$ is supported in $[-2\kappa_n,2\kappa_n]$, and that
\[
 \supp\widehat{\Delta_j\Pi f_1}\subset\big\{C_0^{-2}\,2^{Jj}\leq|\xi|\leq C_0^2\,2^{Jj}\big\},\qquad j\in J_A .
\]
\subsubsection*{The third symbol} If $j\geq n$, then $\kappa_n\leq2^{-J(j-n)}\ell(Q^j_3)$, and \eqref{e:freeze} applies to the symbol of $\pi_{j,3}^*$, the complex conjugate of $a_{j,3}$. As $L_n$ commutes with complex conjugation, and $|\pi_{j,2}f_2|\lesssim1$,
\[
 \Big|\overline{L_n\Psi_n}-\sum_{\substack{j\in J_A\\j\geq n}}a_{j,3}(0)\,L_n\big(\Delta_j\Pi f_1\cdot\pi_{j,2}f_2\big)\Big|\lesssim\sum_{\substack{j\in J_A\\j\geq n}}2^{-J(j-n)}\M\Delta_j\Pi f_1\lesssim\mathsf V .
\]
If $3\in A$, then $a_{j,3}(0)=0$, and the main terms on the left vanish. Thus \eqref{e:lowpass} holds when $3\in A$. We henceforth assume $3\notin A$ and split the remaining indices into deep and intermediate scales: an index $j\geq n$ is \emph{deep} if $2^{Jj}\geq C_0^3\kappa_n$, and \emph{intermediate} otherwise.
\subsubsection*{The deep scales} If $j$ is deep, only the frequencies of $\pi_{j,2}f_2$ in $\{C_0^{-3}\,2^{Jj}\leq|\xi|\leq C_0^3\,2^{Jj}\}$ contribute to the low-pass part, so that
\[
 L_n\big(\Delta_j\Pi f_1\cdot\pi_{j,2}f_2\big)=L_n\big(\Delta_j\Pi f_1\cdot D_jf_2\big).
\]
As $|a_{j,3}(0)|\leq1$ and $|L_nh|\lesssim\M h$, the deep scales contribute
\[ 
 \Big|\sum_{\substack{j\in J_A,\ j\geq n\\2^{Jj}\geq C_0^3\kappa_n}}a_{j,3}(0)\,L_n\big(\Delta_j\Pi f_1\cdot D_jf_2\big)\Big|
 =\Big|L_n\Big(\sum_{\substack{j\in J_A,\ j\geq n\\2^{Jj}\geq C_0^3\kappa_n}}a_{j,3}(0)\,\Delta_j\Pi f_1\cdot D_jf_2\Big)\Big|\lesssim\M\mathsf W .
\]
\subsubsection*{The intermediate scales} These are the indices $j\in J_A$ with $n\leq j<n'$, where $n'$ is the least integer with $2^{Jn'}\geq C_0^3\kappa_n$; note that $n'\geq n$, as $C_0^3\kappa_n>2^{J(n-1)}$, and that the number of intermediate scales grows with $M_3$. Let $j$ be intermediate. As $C_0^2\,2^{Jj}<C_0^5\kappa_n$, only the frequencies of $\pi_{j,2}f_2$ in $[-C_0^6\kappa_n,C_0^6\kappa_n]$ contribute to the low-pass part, and, with $\widetilde L_n\coloneqq L_{C_0^6\kappa_n}$,
\[
 L_n\big(\Delta_j\Pi f_1\cdot\pi_{j,2}f_2\big)=L_n\big(\Delta_j\Pi f_1\cdot\widetilde L_n\pi_{j,2}f_2\big).
\]
On these frequencies, the symbol $a_{j,2}$, which varies at the scale $\ell(Q^j_2)$, may be frozen at the origin. Indeed, as $|M_2-M_3|\leq1$,
\[
 C_0^6\kappa_n=5C_0^7\,2^{M_3+J(n-1)}\leq2^{-J(j-n)}\,2^{M_2+Jj}=2^{-J(j-n)}\,\ell(Q^j_2),
\]
and \eqref{e:freeze}, with $\kappa=C_0^6\kappa_n$ and $\varrho=\ell(Q^j_2)$, gives, as $|f_2|\leq1$,
\[
 \big|\widetilde L_n\pi_{j,2}f_2-a_{j,2}(0)\,\widetilde L_nf_2\big|\lesssim2^{-J(j-n)}\M f_2\leq2^{-J(j-n)} .
\]
Multiplying by $\Delta_j\Pi f_1$ and applying $L_n$, and as $L_n(\Delta_j\Pi f_1\cdot\widetilde L_nf_2)=L_n(\Delta_j\Pi f_1\cdot f_2)$ by the same support argument, we obtain
\[
 L_n\big(\Delta_j\Pi f_1\cdot\pi_{j,2}f_2\big)=a_{j,2}(0)\,L_n\big(\Delta_j\Pi f_1\cdot f_2\big)+O\big(2^{-J(j-n)}\M\Delta_j\Pi f_1\big),
\]
and the errors add up to $O(\mathsf V)$, as for the third symbol. After this second freezing, the factor $f_2$ does not depend on $j$, and the main terms of the intermediate scales collapse into a single low-pass part:
\[
 \sum_{\substack{j\in J_A\\n\leq j<n'}}a_{j,2}(0)\,a_{j,3}(0)\,L_n\big(\Delta_j\Pi f_1\cdot f_2\big)=L_n\big(f_2\,\mathsf F_n\big),\qquad
 \mathsf F_n\coloneqq\sum_{\substack{j\in J_A\\n\leq j<n'}}a_{j,2}(0)\,a_{j,3}(0)\,\Delta_j\Pi f_1 .
\]
As the coefficients $a_{j,2}(0)a_{j,3}(0)$ do not depend on $n$, $\mathsf F_n$ is a block of consecutive pieces of the single function $\mathsf F$, which vanishes unless $A=\{1\}$, and such a block is the difference of two low-pass parts of $\mathsf F$. Indeed, for $l\in\Z$, by the Fourier supports of the pieces $\Delta_j\Pi f_1$, and as $2^J>2C_0^4$, the symbol of $L_{C_0^2\,2^{J(l-1)}}$ equals $1$ on those of the pieces with $j<l$, and vanishes on those of the pieces with $j\geq l$. Thus the sum $\mathsf F_{<l}$ of the pieces of $\mathsf F$ with $j<l$ equals $L_{C_0^2\,2^{J(l-1)}}\mathsf F$, and
\[
 \mathsf F_n=\mathsf F_{<n'}-\mathsf F_{<n},\qquad\text{so that}\qquad|\mathsf F_n|\lesssim\M\mathsf F ,
\]
uniformly in $n$, however many intermediate scales there are. As $|f_2|\leq1$ and $|L_nh|\lesssim\M h$,
\[
 \big|L_n\big(f_2\,\mathsf F_n\big)\big|\lesssim\M\mathsf F_n\lesssim\M\M\mathsf F ,
\]
and the intermediate scales contribute $\lesssim\M\M\mathsf F$. This proves \eqref{e:lowpass}, and Lemma~\ref{l:stmlowpass}.
\end{proof}

\section{Proofs of Theorems~\texorpdfstring{\ref{t:main}}{A} and~\texorpdfstring{\ref{t:bht}}{B}}\label{s:proof}
Theorems~\ref{t:model} and~\ref{t:thin} imply strip estimates for the operators $B_m$. Theorem~\ref{t:main} follows from them by duality and interpolation, compare \cite{MTT-JAMS}*{Section~3}, and Theorem~\ref{t:bht} follows from Theorem~\ref{t:main} and the nondegenerate theory. In this section, implicit constants depend only on the exponents, and $(a,b)$ stands for the reciprocals $(\frac1{p_1},\frac1{p_2})$ of the exponents of Theorems~\ref{t:main} and~\ref{t:bht}, which concern the open pentagon
\[
 \mathcal X\coloneqq\big\{(a,b):0<a<1,\ 0<b<1,\ a+b<\tfrac32\big\}.
\]
Let $\mathcal R$ be the set of the points $(a,b)\in(0,1)^2$ for which there is an order ${\mathsf{N}}$ such that
\[
 \|B_m(f_1,f_2)\|_{\frac{1}{a+b}}\lesssim\|f_1\|_{{\frac 1a}}\|f_2\|_{{\frac 1b}},\qquad f_1,f_2\in\mathcal S(\R),
\]
uniformly in the vectors $v$ which satisfy \eqref{e:vnormal} and \eqref{e:degenerate} and in the symbols $m$ which satisfy \eqref{e:symbol} of order ${\mathsf{N}}$. As \eqref{e:symbol} of a given order implies \eqref{e:symbol} of every smaller order, finitely many points of $\mathcal R$ admit a common order. We use two properties of $\mathcal R$.

\subsubsection*{Convexity of \texorpdfstring{$\mathcal R^\circ$}{the interior of R}}
Let $\{x_j=(a_j,b_j) :j=1,2,3\}\subset (0,1)^2$ be noncollinear. Suppose that, uniformly in $v$ and in the symbols $m$ which satisfy \eqref{e:symbol} of some order,
\begin{equation}\label{e:rwt}
 \|B_m(f_1,f_2)\|_{\frac{1}{a_j+b_j},\infty}\lesssim|E_1|^{a_j}|E_2|^{b_j},\qquad j=1,2,3,
\end{equation}
whenever $|f_1|\leq\ind_{E_1}$ and $|f_2|\leq\ind_{E_2}$. Then the open triangle with vertices $x_1,x_2,x_3$ is contained in $\mathcal R$, by the multilinear Marcinkiewicz interpolation theorem \cite{GLLZ}*{Theorem~1.1, Corollary~1.1}, which allows target exponents below $1$. As the bounds of $\mathcal R$ imply \eqref{e:rwt}, the interior $\mathcal R^\circ$ of $\mathcal R$ is convex.

\subsubsection*{Symmetry of \texorpdfstring{$\mathcal R\cap\mathcal U$}{the intersection of R and U}}
The affine involution $\mathsf X(a,b)\coloneqq(a,1-a-b)$ maps the triangle $\mathcal U\coloneqq\{(a,b):a,b>0,\ a+b<1\}$ onto itself, and exchanges the exponents $\frac1b$ and $\frac1{1-a-b}$ of the second input and of the dual function, which lie in $(1,\infty)$ on $\mathcal U$. Hence $\mathsf X(\mathcal R\cap\mathcal U)=\mathcal R\cap\mathcal U$, by duality and by the symmetry in the broad coordinates noted in \S\ref{s:main}.

\begin{proposition}\label{p:strip}
The open sets
\[
 \mathcal Z_1\coloneqq\big(0,\tfrac12\big)\times\big(\tfrac12,1\big),\qquad
 \mathcal Z_2\coloneqq\big\{(a,b):\tfrac12<a,b<1,\ a+b<\tfrac32\big\}
\]
are contained in $\mathcal R$.
\end{proposition}
The inclusion $\mathcal Z_1\subset\mathcal R$ is the strip estimate \eqref{e:introstrip}.
\begin{proof}
As $\mathcal Z_1$ and $\mathcal Z_2$ are open, by the interpolation statement above it suffices to prove \eqref{e:rwt} at each point $(a,b)\in\mathcal Z_1\cup\mathcal Z_2$, for the symbols of an order depending only on $(a,b)$. Let $r\coloneqq\frac1a$, $q\coloneqq\frac1b$ and $\frac1p\coloneqq a+b$, and let $m$ satisfy \eqref{e:symbol} of the order $N^5$ chosen in \S\ref{ss:parameters} for $r$ and $q$ if $(a,b)\in\mathcal Z_1$, and in \S\ref{ss:proofD} for $q$ and $\alpha\coloneqq a$ if $(a,b)\in\mathcal Z_2$.

Let $|E|=1$, $|f_1|\leq\ind_{E_1}$ and $\|f_2\|_q=1$. If $(a,b)\in\mathcal Z_1$, Theorem~\ref{t:model}, as $\|f_1\|_r\leq|E_1|^a$, and, if $(a,b)\in\mathcal Z_2$, Theorem~\ref{t:thin} give, with the roles of $f_2$ and $f_3$ exchanged as in \S\ref{s:main}, a set $E'\subset E$ with $|E'|\geq\frac12$ such that
\[
 |\Lambda_{\mathbf P}(f_1,f_2,f_3)|\lesssim|E_1|^a\qquad\text{whenever }|f_3|\leq\ind_{E'},
\]
for all models with the vector $v$. The reduction of \cite{MTT}*{Sections~2--3} writes $\Lambda_m$ as a limit of linear combinations of such forms $\Lambda_{\mathbf P}$, with coefficients whose absolute values add up to $\lesssim1$, the passages to the limit being justified by dominated convergence. As $E'$ is the same for all models, including those whose frequency parameters lie in another translate of $\Z$ (\S\ref{ss:frequency}), the same bound holds for $\Lambda_m$. By homogeneity and by the dilation invariance of \eqref{e:symbol}, for every $E$ with $0<|E|<\infty$ there is then a set $E'\subset E$ with $|E'|\geq\frac12|E|$ such that $|\Lambda_m(f_1,f_2,f_3)|\lesssim|E_1|^a\|f_2\|_q|E|^{1-\frac1p}$ whenever $|f_3|\leq\ind_{E'}$. With $B\coloneqq B_m(f_1,f_2)$, $E\coloneqq\{|B|>t\}$ and $f_3\coloneqq\ind_{E'}\overline B/|B|$, this gives
\[
 t|E|\leq2\int_{E'}|B|\lesssim|E_1|^a\|f_2\|_q|E|^{1-\frac1p},
\]
that is, $\|B_m(f_1,f_2)\|_{p,\infty}\lesssim|E_1|^a\|f_2\|_q$, and \eqref{e:rwt} follows at $(a,b)$.
\end{proof}

\subsection{Proof of Theorem~\ref{t:main}}\label{ss:classproof}
\begin{figure}[ht]
\centering
\begin{tikzpicture}[scale=5,>=Stealth,font=\small]
 % regions given by the strip estimates, and the image of Z_1\cap U under \mathsf X
 \fill[blue!13] (0,0.5) rectangle (0.5,1);
 \fill[blue!13] (0.5,0.5) -- (1,0.5) -- (0.5,1) -- cycle;
 \fill[red!13] (0,0) -- (0,0.5) -- (0.5,0) -- cycle;
 \draw[blue!55!black] (0,0.5) -- (0.5,0.5) -- (0.5,1) (0.5,0.5) -- (1,0.5);
 \draw[red!55!black] (0,0.5) -- (0.5,0);
 % axes
 \draw[->] (-0.04,0) -- (1.16,0) node[right] {$a$};
 \draw[->] (0,-0.04) -- (0,1.13) node[above] {$b$};
 % the pentagon X, the triangle U, and the line fixed by \mathsf X
 \draw[thick] (0,0) -- (1,0) -- (1,0.5) -- (0.5,1) -- (0,1) -- cycle;
 \draw[dashed] (1,0) -- (0,1);
 \draw[dotted] (1,0) -- (0,0.5);
 % ticks
 \foreach \y/\l in {1/1,0.5/\frac12} \draw (0.012,\y) -- (-0.012,\y) node[left] {$\l$};
 \node[below left,inner sep=1.5pt] at (0,0) {$0$};
 \node[below left,inner sep=1.5pt] at (0.5,0) {$\frac12$};
 \node[below right,inner sep=1.5pt] at (1,0) {$1$};
 % labels of the regions
 \node at (0.3,0.87) {$\mathcal Z_1$};
 \node at (0.64,0.63) {$\mathcal Z_2$};
 \node at (0.33,0.42) {$\mathcal U$};
 \draw (0.76,0.74) -- (0.9,0.86) node[right] {$\mathcal X$};
 % the segment from (a_0,0) to z, and the image of Y
 \coordinate (A0) at (0.6,0);
 \coordinate (Y) at ({1-0.4/1.8},{0.4/1.8});
 \coordinate (PY) at ({1-0.4/1.8},0);
 \coordinate (Z) at (1,0.5);
 \draw (A0) -- (Z);
 \draw[->,shorten >=2pt] (Y) -- (PY);
 \foreach \p in {A0,Y,PY,Z} \fill (\p) circle (0.012);
 \draw (A0) -- ++(-0.05,0.12) node[above,inner sep=2pt] {$(a_0,0)$};
 \node[right,inner sep=4pt] at (Y) {$Y$};
 \node[below,inner sep=3pt] at (PY) {$\mathsf X(Y)$};
 \node[right,inner sep=3pt] at (Z) {$z$};
\end{tikzpicture}
\caption{The proof of Theorem~\ref{t:main} in the coordinates $(a,b)$ of \S\ref{s:proof}. Proposition~\ref{p:strip} gives $\mathcal Z_1,\mathcal Z_2\subset\mathcal R$. The involution $\mathsf X$ fixes the dotted line $\{a+2b=1\}$, maps $\mathcal R\cap\mathcal U$ onto itself, and maps $\mathcal Z_1\cap\mathcal U$ onto the shaded triangle below the dotted line. The segment from $(a_0,0)$ to $z$, followed by $\mathsf X$, moves $(a_0,0)$ to $\mathsf X(Y)$.}\label{f:regions}
\end{figure}
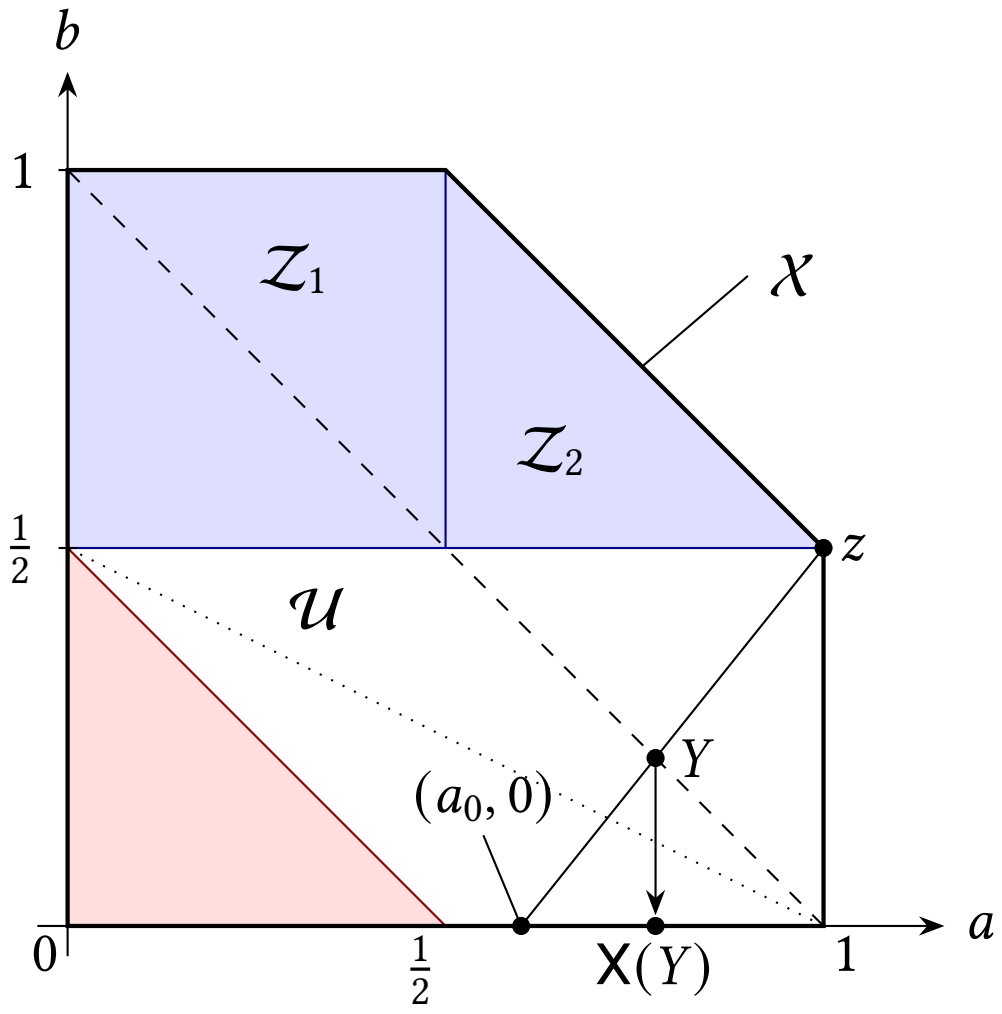

We show that $\mathcal U\subset\mathcal R$; see Figure~\ref{f:regions}. By the convexity of $\mathcal R^\circ$ and the symmetry of $\mathcal R\cap\mathcal U$, the set $\mathcal K\coloneqq\mathcal R^\circ\cap\mathcal U$ is open and convex, and $\mathsf X(\mathcal K)=\mathcal K$; hence its closure $\overline{\mathcal K}$ is convex, and $\mathsf X(\overline{\mathcal K})=\overline{\mathcal K}$. By Proposition~\ref{p:strip}, $\mathcal K$ contains $\mathcal Z_1\cap\mathcal U$, and therefore
\[
 \mathsf X(\mathcal Z_1\cap\mathcal U)=\big\{(a,b):0<a<\tfrac12,\ b>0,\ a+b<\tfrac12\big\},
\]
so that $\overline{\mathcal K}$ contains the points $(0,1)$, $(0,0)$ and $(\frac12,0)$. As $\overline{\mathcal K}$ is convex, it suffices to show that $(1,0)\in\overline{\mathcal K}$: then $\overline{\mathcal K}$ contains the closure of $\mathcal U$, and $\mathcal K=\mathcal U$, as $\mathcal K$ is open and convex. Let $a_0$ be the largest number with $(a_0,0)\in\overline{\mathcal K}$, and suppose that $d\coloneqq1-a_0>0$. The segment from $(a_0,0)$ to the point $z\coloneqq(1,\frac12)$ of the closure of $\mathcal Z_2$ lies in the closure of $\mathcal R^\circ$, and meets the line $\{a+b=1\}$ at
\[
 Y\coloneqq\Big(1-\frac d{1+2d},\ \frac d{1+2d}\Big).
\]
Its points between $(a_0,0)$ and $Y$ lie in $\mathcal U$, hence in $\overline{\mathcal K}$, as $\mathcal U$ is open; so does $Y$. Therefore $\overline{\mathcal K}$ contains $\mathsf X(Y)=(1-\frac d{1+2d},0)$, which contradicts the choice of $a_0$. Thus $\mathcal R^\circ$ contains $\mathcal Z_2\cup\mathcal U$, and therefore its convex hull, which is $\mathcal X$. This proves Theorem~\ref{t:main}.

\subsection{Proof of Theorem~\ref{t:bht}}\label{ss:full}
If $0<\beta\leq2^{-6}$, then $B_\beta=-\pi i\,B_{m_\beta}$, where $v_\beta$ and $m_\beta$ satisfy the assumptions of Theorem~\ref{t:main}, by \S\ref{s:intro}, and Theorem~\ref{t:main} gives the bounds of Theorem~\ref{t:bht} for these $\beta$. For $2^{-6}<\beta\leq1$, the entries of $v_\beta$ have comparable size, and bounds uniform in these $\beta$ hold on $\mathcal U$, by the theorems of Lacey and Thiele \cites{LT97,LT99}, see \cite{Li06}*{Section~1} and \cite{MTT}*{Theorem~1.1 and Section~1}, or by the sparse bounds of \cite{CDPO}*{Theorem~2}. They also hold on $\mathcal Z_2$, by \cite{Li06}*{Theorem~1}: in the notation
\[
 H_{\alpha_1,\alpha_2}(f_1,f_2)(x)\coloneqq\pv\int_\R f_1(x-\alpha_1t)\,f_2(x-\alpha_2t)\,\frac{\d t}t
\]
of \cite{Li06}, we have $B_\beta=H_{1,-\beta}$, and the ratio $\alpha_2/\alpha_1=-\beta$ lies at distance at least $1$ from $1$. By interpolation, as in the convexity of $\mathcal R^\circ$, these bounds extend to the convex hull of $\mathcal Z_2\cup\mathcal U$, which is $\mathcal X$. This proves Theorem~\ref{t:bht}. As $B_\beta(f,g)=-B_{1/\beta}(g,f)$ for $\beta>0$, and $\mathcal X$ is symmetric in $a$ and $b$, the bounds of Theorem~\ref{t:bht} hold uniformly in $\beta>0$.

\section{Proofs of previously known time-frequency facts}\label{a:standard}
This section contains, for completeness, the proofs of those estimates of time-frequency analysis that are already present in spirit within the literature, but appear in this work in a  modified form. We provide a proof, or a sketch when this feels more appropriate. These are  the weighted packing lemma, the single-scale estimate, the bound for the bad tri-tiles, the initial thin size, the thin forest decomposition and the forest estimate, together with an estimate for counting functions. The arguments are standard. They are included to show that the constants do not depend on the vector $v$, and, for Lemma~\ref{l:initialsize}, that the initial thin size is controlled by averages in $L^1$ for the sizes of \S\ref{ss:sizes}.

\subsection{Weighted packing}\label{ss:packing}
Lemma~\ref{l:packing} is applied to the thin input $f_1$, which is unbounded and with which the trees are also selected. Thus the global estimate of Proposition~\ref{p:selection} cannot simply be applied to a localization of $f_1$, which would change the selected trees. Instead, the proof localizes the almost orthogonality of the functions which witness the selection. The Gram estimate from the proof of \cite{MTT}*{Proposition~10.1} is combined with a bound for their spatial moments.

\begin{proof}[Proof of Lemma~\ref{l:packing}]
The second bound follows from \eqref{e:tailmax}. As the sizes are positively homogeneous of degree one in $u$, the selection pass at threshold $\tau$ for $u$ is the selection pass at threshold $1$ for $u/\tau$, and \eqref{e:bmo} for $u/\tau$ and $\tau=1$ is \eqref{e:bmo} divided by $\tau^2$. Hence we may assume that $\tau=1$. Let $\bT'$ be a set of trees $T\in\bT$ with $I_T\subset I$. We show that
\[
 \mathsf S\lesssim\int|u|^2\wchi_I^2, \qquad  \mathsf S\coloneqq\sum_{T\in\bT'}|I_T|.
\]
By reflection, we may assume that the sign is $+$. By the selection rule, $1\leq\size_{1,+}(T;u)\leq2$ for $T\in\bT$. We may assume that either the first summand of $\size_{1,+}(T;u)$ in \eqref{e:size} is at least $\frac12$ for every $T\in\bT'$, or the second one is.
\subsubsection*{Witnesses at the tri-tiles} In the first case, the proof of \cite{MTT}*{Proposition~10.1}, through \cite{MTT}*{(104)--(106)}, provides for each tri-tile $P$ of the trees of $\bT'$ a number $\alpha_P\geq0$ and a function $h_P$ with $\alpha_P=\langle u,h_P\rangle$. The norms $\|\alpha\|_{\ell^2(T)}$ of the coefficients of the tri-tiles of the trees $T\in\bT'$ satisfy
\[
 \frac{|I_T|}8\leq\|\alpha\|_{\ell^2(T)}^2\leq4|I_T| .
\]
Moreover,
\[
 h_P=\sum_{s\geq0}2^{-s}h_{P,s},\qquad h_{P,s}=T_{m_{P,s}}\big(\wchi_{I_P}^{10}g_P\big),\qquad \|g_P\|_2=1,
\]
where $m_{P,s}$ is a bump function supported in $10\omega_{P_1}$ and adapted to the interval
\[
 \omega^+_{P,s}\coloneqq\big[(\xi_T)_1+2^{-s}\,5000C_0\,\ell(\omega_{P_1}),\,(\xi_T)_1+2^{2-s}\,5000C_0\,\ell(\omega_{P_1})\big]
\]
of \cite{MTT}*{Section~4}, $T$ is the tree of $\bT'$ which contains $P$, and $\ell(\omega_{P_1})=\ell(I_P)^{-1}$. Thus $h_{P,s}$ has Fourier support in $\omega^+_{P,s}$, on the positive side of the top frequency $(\xi_T)_1$. For coefficients $\kappa=\{\kappa_P\}$ with $|\kappa_P|\leq1$, let
\[
 h_s^\kappa\coloneqq\sum_P\kappa_P\alpha_Ph_{P,s},
\]
the sum over the tri-tiles of the trees of $\bT'$. The proof of \cite{MTT}*{(108)}, together with the symmetry in $P$ and $P'$, gives
\[
 \sum_{P,P'}\alpha_P\alpha_{P'}|\langle h_{P,s},h_{P',s}\rangle|\lesssim2^s\mathsf S ;
\]
by the proof of Proposition~\ref{p:selection}, it only uses properties of the selected trees which hold for $\bT'$. It uses the signed supports: if $P\in T$, $P'\in T'$, $\ell(\omega_{P_1})<\ell(\omega_{P'_1})$ and $\langle h_{P,s},h_{P',s}\rangle\neq0$, then $10\omega_{P_1}$ meets $10\omega_{P'_1}$ and $\omega^+_{P,s}$ meets the corresponding interval of $P'$, so that the hypotheses of \cite{MTT}*{Lemma~4.17} hold, which gives $I_{P'}\cap I_T=\varnothing$. Hence
\begin{equation}\label{e:gram}
 \|h_s^\kappa\|_2\lesssim2^{\frac s2}\mathsf S^{\frac12} .
\end{equation}
Let $h\coloneqq\sum_P\alpha_Ph_P$, and let $\|\alpha\|_{\ell^2}$ be the norm of all the coefficients $\alpha_P$. Then
\[
 \frac{\mathsf S}8\leq\|\alpha\|_{\ell^2}^2=\langle u,h\rangle\leq\|\wchi_Iu\|_2\,\|\wchi_I^{-1}h\|_2 ,
\]
and it suffices to show that $\|\wchi_I^{-1}h\|_2\lesssim\mathsf S^{\frac12}$. Let $h_s$ be the function $h_s^\kappa$ with $\kappa_P=1$ for all $P$. Then
\[
 \wchi_I^{-1}\leq1+\frac{|x-c_I|}{\ell(I)},\qquad h=\sum_{s\geq0}2^{-s}h_s,\qquad \|h_s\|_2\lesssim2^{\frac s2}\mathsf S^{\frac12},
\]
the last bound by \eqref{e:gram}. Hence it suffices to show, for $s\geq0$,
\begin{equation}\label{e:moment}
 \Big\|\frac{x-c_I}{\ell(I)}\,h_s\Big\|_2\lesssim2^{\frac s2}\mathsf S^{\frac12}.
\end{equation}
With $\kappa_P\coloneqq(c_{I_P}-c_I)/\ell(I)$, we have $|\kappa_P|\leq1$, and
\[
 (x-c_I)h_s-\ell(I)h_s^\kappa=\sum_P\alpha_P(x-c_{I_P})h_{P,s} .
\]
By \eqref{e:gram}, it remains to estimate this sum. Let $\ell_s\coloneqq2^s\ell(I_P)$. The kernel $\check m_{P,s}$ of $T_{m_{P,s}}$ and the function $\wchi_{I_P}^{10}g_P$ satisfy
\[
 \|\check m_{P,s}\|_2\lesssim\ell_s^{-\frac12},\qquad \|x\,\check m_{P,s}\|_2\lesssim\ell_s^{\frac12},\qquad \|\wchi^{10}_{I_P}g_P\|_1\lesssim\ell(I_P)^{\frac12},\qquad \big\|(x-c_{I_P})\wchi_{I_P}^{10}g_P\big\|_1\lesssim\ell(I_P)^{\frac32}.
\]
Writing $x-c_{I_P}=(x-y)+(y-c_{I_P})$ inside the convolution, Young's inequality gives
\[
 \|(x-c_{I_P})h_{P,s}\|_2\lesssim\ell_s^{\frac12}\ell(I_P)^{\frac12}+\ell_s^{-\frac12}\ell(I_P)^{\frac32}\lesssim2^{\frac s2}\ell(I_P).
\]
Fix a length $t$, and let
\[
 \widetilde h_{s,t}\coloneqq\sum_{\ell(I_P)=t}\alpha_P(x-c_{I_P})h_{P,s},\qquad \mathsf A_t\coloneqq\sum_{\ell(I_P)=t}\alpha_P^2 .
\]
The Fourier support of $(x-c_{I_P})h_{P,s}$ lies in $10\omega_{P_1}$. By Definition~\ref{d:model}\ref{i:sparse}--\ref{i:sparse2}, a frequency lies in the intervals $10\omega_{P_1}$ of at most one box at the scale $t$, and the tri-tiles $P$ with this box and $\ell(I_P)=t$ have distinct intervals $I_P\subset I$. Thus these Fourier supports overlap at most $\ell(I)/t$ times, and
\[
 \|\widetilde h_{s,t}\|_2^2\lesssim\frac{\ell(I)}t\,\mathsf A_t\,2^st^2=2^s\,\ell(I)\,t\,\mathsf A_t .
\]
As the lengths $t\leq\ell(I)$ form a geometric sequence, and the sum of the $\mathsf A_t$ is $\|\alpha\|_{\ell^2}^2\leq4\mathsf S$, the Cauchy--Schwarz inequality gives
\[
 \frac1{\ell(I)}\sum_{t\leq\ell(I)}\|\widetilde h_{s,t}\|_2\lesssim2^{\frac s2}\sum_{t\leq\ell(I)}\Big(\frac t{\ell(I)}\Big)^{\frac12}\mathsf A_t^{\frac12}\lesssim2^{\frac s2}\mathsf S^{\frac12},
\]
which completes the proof of \eqref{e:moment}.
\subsubsection*{Witnesses at the tops} In the second case, the proof of \cite{MTT}*{Proposition~10.1}, through \cite{MTT}*{(111)--(112)}, provides for each $T\in\bT'$ a number $\alpha_T\geq0$ with $\alpha_T^2\simeq|I_T|$, and a function $h_T$ with $\alpha_T=\langle u,h_T\rangle$, where
\[
 h_T=\sum_{s\geq0}2^{-s}h_{T,s},\qquad h_{T,s}=T_{m_{T,s}}\big(\wchi_{I_T}^{10}g_T\big),\qquad \|g_T\|_2=1,
\]
and $m_{T,s}$ is a bump function supported in $10\omega_{1,T}$ and adapted to the interval
\[
 \omega^+_{1,T,s}\coloneqq\big[(\xi_T)_1+2^{-s}\,10\,\ell(\omega_{1,T}),\,(\xi_T)_1+2^{2-s}\,10\,\ell(\omega_{1,T})\big]
\]
of \cite{MTT}*{Section~4}. The bound on the Gram sum of these functions, and hence \eqref{e:gram} with $T$ in place of $P$, is proved after \cite{MTT}*{(112)}, and the argument above applies with $T$ in place of $P$, except for the overlap bound. For the latter, fix $t$ and a frequency, and let $\bT''$ be the set of the trees $T\in\bT'$ with $\ell(I_T)=t$ such that the Fourier support of $h_{T,s}$ contains this frequency. If $T_1,T_2,T_3\in\bT''$ are distinct, the hypotheses of \cite{MTT}*{Lemma~4.18} hold with $T_0\coloneqq T_1$, and that lemma gives $I_{T_1}\cap I_{T_2}\cap I_{T_3}=\varnothing$. As these intervals are dyadic of length $t$ and contained in $I$, there are at most $2\ell(I)/t$ trees in $\bT''$. This completes the proof.
\end{proof}

\subsection{Single scales and the bad tri-tiles}\label{ss:abad}
The single-scale estimate is a weighted Bessel inequality. The bound for the bad tri-tiles uses the separation of their intervals from the support of $f_2$, which gives a power of the ratio of the scales.

\begin{proof}[Proof of Lemma~\ref{l:singlescale}]
Fix $x$, and let $k_\nu$ be the kernel of $\pi_\nu$. As $|k_\nu|\lesssim w_\lambda$, the case $p=1$ is immediate. For $p=2$, let $d$ be the integer with $N\leq4d<N+4$. The functions $y\mapsto k_\nu(x-y)(1+(x-y)^2/\lambda^2)^d$ have pairwise disjoint Fourier supports, because multiplication by a polynomial does not enlarge Fourier supports, and their $L^2$ norms are $\lesssim\lambda^{-\frac12}$, because $K\geq2d+1$. Bessel's inequality gives
\[
 \big\|\{\pi_\nu f(x)\}_\nu\big\|_{\ell^2}^2\lesssim\frac1\lambda\int_\R|f(y)|^2\Big(1+\frac{(x-y)^2}{\lambda^2}\Big)^{-2d}\,\d y\lesssim\mathrm S_{\lambda,2}f(x)^2 .
\]
The two cases are bounds for the linear map $f\mapsto\{\pi_\nu f(x)\}_\nu$ from $L^p(w_\lambda(x-y)\,\d y)$ to $\ell^{p'}$, and the Riesz--Thorin theorem gives the cases $1<p<2$.
\end{proof}

\begin{proof}[Proof of Proposition~\ref{p:bad}]
Let $B\in\mathcal B_0$, let $I\subset B$ be a $J$-dyadic interval of length $2^{-Jj}$, and $\lambda\coloneqq2^{-M_3}\ell(I)$. By Definition~\ref{d:graded}, $f_2$ vanishes on the interior of $3B$. By the triangle inequality, and as $\lambda\leq\ell(I)$,
\[
 \wchi_I(x)\Big(1+\frac{|x-y|}\lambda\Big)^{-1}\leq\frac{\ell(I)}{\ell(B)}\quad(y\in\supp f_2),\qquad\text{hence}\qquad \chi_{I,j}\,\mathrm S_{\lambda,a}f_2\lesssim\Big(\frac{\ell(I)}{\ell(B)}\Big)^{\frac N4}\wchi_I^N ,
\]
by integrating $w_\lambda(x-y)$ over $y\in\supp f_2$, and as $\chi_{I,j}\lesssim\wchi_I^{N^2-1}$ by \eqref{e:eta}. As $\wchi_I\leq\wchi_B$, and $3B$ contains the dyadic parent of $B$, which is not contained in $G_0$, \eqref{e:tailmax} bounds the averages of $f_1$ and $f_3$ in \eqref{e:Sweight} by constant multiples of $(\ell(B)/\ell(I))^{\frac1s}\Theta_s$ and $(\ell(B)/\ell(I))^{\frac1q}\Theta$. Altogether, \eqref{e:badpointwise} and \eqref{e:Sweight} give, with $N\geq10$ and as $\frac1s+\frac1q\leq\frac32$,
\[
 \sum_{P:\,I_P=I}\int_\R\Big|\chi_{I,j}\prod_{i=1}^3\pi_{P_i}f_i\Big|\lesssim\Theta_s\Theta\,\ell(I)\Big(\frac{\ell(I)}{\ell(B)}\Big)^{\frac N4-\frac1s-\frac1q}\leq\Theta_s\Theta\,\frac{\ell(I)^2}{\ell(B)} .
\]
Every bad tri-tile has its interval in a unique $B\in\mathcal B_0$. Summing over the $J$-dyadic intervals $I\subset B$, one length at a time, and then over $B\in\mathcal B_0$, we obtain the bound $\Theta_s\Theta$ times the total length of the intervals of $\mathcal B_0$, which is at most $|G_0|$.
\end{proof}

\subsection{The initial thin size}\label{ss:athin}
The proof of Lemma~\ref{l:initialsize} follows that of \cite{DPLMV}*{Lemma~3.12}, in \cite{DPLMV}*{Section~7}, with the sizes of \S\ref{ss:sizes} in place of the energies; compare also the proof of \cite{DF}*{Proposition~3.11}. After a reduction to a single tree, the top term of the size is bounded directly, and the sum over the tri-tiles is a Carleson sum, which is controlled through an $L^2$ bound, a weak-type bound and a John--Nirenberg argument.

\begin{proof}[Proof of Lemma~\ref{l:initialsize}]
Let $\lambda>0$ be such that each interval $I_P$, $P\in\cP$, contains a point where $\M f\leq\lambda$, and let $T\subset\cP$ be a tree. We show that $\size_1(T;f)\lesssim\lambda$. Replacing $f$ by $\Mod_{-(\xi_T)_1}f$ and the symbols $m$ by $m(\cdot+(\xi_T)_1)$ changes neither $|T_mf|$ nor $\M f$, so that we may assume $(\xi_T)_1=0$. Let $P\in T$, $t\coloneqq\ell(I_P)=\ell(\omega_{P_1})^{-1}$ and $m\in\mathfrak M(\omega_{P_1},0)$. By Lemma~\ref{l:tree}(ii), the pieces $m_s$ in \eqref{e:dyadicsymbol} vanish unless $2^{-s}\lesssim1$, and the kernel of $T_{m_s}$ is a bump function at the scale $2^st$, with $L^1$ norm $\lesssim1$. Summing over $s$,
\begin{equation}\label{e:thinkernel}
 |\check m(x)|\lesssim\frac t{(t+|x|)^2},\qquad |\check m'(x)|\lesssim\frac t{(t+|x|)^3},\qquad \|T_m\|_{L^2\to L^2}\lesssim1 .
\end{equation}
If $\ell(I)=t$, then $\wchi_I(x)\,t\leq(t+|x-y|)\,\wchi_I(y)$, and \eqref{e:thinkernel} and \eqref{e:tailmax} give
\begin{equation}\label{e:L1tail}
 \wchi_I^2\,|T_mg|\lesssim\av{g}{1,I,+2}\lesssim\inf_{3I}\M g,\qquad g\in L^2(\R)+L^\infty(\R) .
\end{equation}
The same holds for $m\in\mathfrak M(\omega_{1,T},0)$ and $\ell(I)=\ell(I_T)$. As $\av{F}{2,I,+}\lesssim\|\wchi_I^2F\|_\infty$, the second summand of $\size_1(T;f)$ in \eqref{e:size} is thus $\lesssim\lambda$.

For the first summand, let $a_P(g)\coloneqq\|g\|_{P_1,0}^2$ for $P\in T$. As the maximal intervals among the $I_P$, $P\in T$, are pairwise disjoint and contained in $I_T$, it suffices to show that
\begin{equation}\label{e:carleson}
 \mathsf B\coloneqq\max_{P_0\in T}\ \frac1{|I_{P_0}|}\sum_{\substack{P\in T\\ I_P\subset I_{P_0}}}a_P(f)\lesssim\lambda^2 .
\end{equation}
By Lemma~\ref{l:tree}(i), the tri-tiles $P\in T$ with $x\in I_P$ have distinct lengths $\ell(I_P)$, which are powers of $2^{-J}$. Hence the square functions
\[
 \mathsf G_Ig\coloneqq\Big(\sum_{\substack{P\in T\\ I_P\subset I}}\frac{a_P(g)}{|I_P|}\ind_{I_P}\Big)^{\frac12}
\]
are bounded on $L^2(\R)$, uniformly in the interval $I$, by the almost orthogonality of the operators $T_{m_s}$ for a fixed $s$, which act at the frequencies $|\xi|\simeq2^{-s}\ell(I_P)^{-1}$ and on the pairwise disjoint intervals $I_P$ of a given length. By \eqref{e:thinkernel} and the Calder\'on--Zygmund decomposition, they also map $L^1(\R)$ to $L^{1,\infty}(\R)$.

Let $P_0\in T$ and $I_0\coloneqq I_{P_0}$. If $I_P\subset I_0$, then $\wchi_{I_P}\leq2\ell(I_P)\ell(I_0)^{-1}\wchi_{I_0}$ outside $3I_0$, and \eqref{e:L1tail} and \eqref{e:tailmax} give
\[
 \wchi_{I_P}^2\,\big|T_m(f\ind_{\R\setminus3I_0})\big|\lesssim\frac{\ell(I_P)}{\ell(I_0)}\,\lambda,\qquad\text{hence}\qquad \mathsf G_{I_0}(f\ind_{\R\setminus3I_0})\lesssim\lambda\quad\text{on }I_0 .
\]
As $\mathsf G_{I_0}$ is sublinear and $\|f\ind_{3I_0}\|_1\leq3\lambda|I_0|$, the weak-type bound gives an admissible constant $A$ such that
\[
 \big|\{x\in I_0:\mathsf G_{I_0}f(x)>A\lambda\}\big|\leq\frac{|I_0|}2 .
\]
The maximal intervals $I_P\subset I_0$, $P\in T$, such that
\[
 \sum_{\substack{P'\in T\\ I_P\subset I_{P'}\subset I_0}}\frac{a_{P'}(f)}{|I_{P'}|}>A^2\lambda^2
\]
are pairwise disjoint and contained in this set, as $(\mathsf G_{I_0}f)^2$ is at least this sum on $I_P$. The tri-tiles $P$ with $I_P\subset I_0$ and $I_P$ contained in none of them contribute at most $A^2\lambda^2|I_0|$ to the sum in \eqref{e:carleson}, and the others at most $\frac12\mathsf B|I_0|$. Hence $\mathsf B\leq A^2\lambda^2+\frac12\mathsf B$, which gives \eqref{e:carleson}, as $\mathsf B$ is finite.

For the last claim, $I_P\not\subset G_0$ for $P\in\cP_{\mathrm{good}}$, and $\M f_1\leq\M_2f_1\leq\Theta$ outside $G_0$.
\end{proof}

\subsection{Counting functions}\label{ss:acount}
The moments of the counting functions of the tops in Proposition~\ref{p:thinforests} follow from the packing bound \eqref{e:bmo} by a good-$\lambda$ inequality and by a John--Nirenberg inequality.

\begin{lemma}\label{l:counting}
Let $\mathcal J$ be a finite family of dyadic intervals, possibly with repetitions, with counting function $N_{\mathcal J}$. For a dyadic interval $V$, let $N_{\mathcal J,V}$ be the counting function of the intervals of $\mathcal J$ contained in $V$, and let $0<p<\infty$.
\begin{enumerate}[label=(\roman*),leftmargin=2em]
\item If $g\geq0$ and $\|N_{\mathcal J,V}\|_1\leq|V|\inf_Vg$ for every dyadic interval $V$, then $\|N_{\mathcal J}\|_p\lesssim_p\|g\|_p$.
\item If $A>0$ and $\|N_{\mathcal J,V}\|_1\leq A|V|$ for every dyadic interval $V$, then $\|N_{\mathcal J}\|_p^p\lesssim_pA^p|\{N_{\mathcal J}>0\}|$.
\end{enumerate}
\end{lemma}
\begin{proof}
Let $\lambda\geq0$, and let $V$ be a maximal dyadic interval contained in $\{N_{\mathcal J}>\lambda\}$, which is a finite union of dyadic intervals. Every interval of $\mathcal J$ which meets $V$ is either contained in $V$, or contains the dyadic parent of $V$, which contains a point where $N_{\mathcal J}\leq\lambda$. Hence $N_{\mathcal J}\leq\lambda+N_{\mathcal J,V}$ on $V$. The intervals $V$ partition $\{N_{\mathcal J}>\lambda\}$, and Chebyshev's inequality on each of them gives, under the assumption of (i) with $\lambda>0$, and under that of (ii), respectively,
\[
 |\{N_{\mathcal J}>2\lambda\}|\leq\kappa\,|\{N_{\mathcal J}>\lambda\}|+|\{g>\kappa\lambda\}|,\quad\kappa>0,\qquad |\{N_{\mathcal J}>\lambda+2A\}|\leq\tfrac12|\{N_{\mathcal J}>\lambda\}| ;
\]
in the first case, the intervals $V$ which do not meet $\{g\leq\kappa\lambda\}$ are contained in $\{g>\kappa\lambda\}$. As $N_{\mathcal J}$ is bounded with bounded support, (i) follows by integrating the first bound against $p\lambda^{p-1}\,\d\lambda$, with $\kappa\coloneqq2^{-p-1}$, and (ii) by iterating the second one from $\lambda=0$.
\end{proof}

\subsection{Proof of Proposition~\ref{p:thinforests}}\label{ss:thinproof}
Besides Lemmas~\ref{l:initialsize} and~\ref{l:packing}, the proof uses the estimate for counting functions of Lemma~\ref{l:counting}.
\begin{proof}
By Lemma~\ref{l:initialsize}, there is an admissible constant $C_1\geq1$ such that $\mathsf s_1(\cP_{\mathrm{good}};f_1)\leq C_1\Theta$. Let $\sigma_k\coloneqq C_12^{-k}\Theta$. The process runs in stages $k=0,1,2,\ldots$. At the beginning of stage $k$, the current collection $\cP^{(k)}$ is convex, with $\mathsf s_1(\cP^{(k)};f_1)\leq\sigma_k$; initially $\cP^{(0)}=\cP_{\mathrm{good}}$. Stage $k$ is the reduction step of Definition~\ref{d:reduction} with $i=1$ and $u=f_1$ at level $\sigma_k$, starting from $\cP^{(k)}$, and $\cP^{(k+1)}$ is its final collection, which satisfies $\mathsf s_1(\cP^{(k+1)};f_1)\leq\sigma_{k+1}$ by \eqref{e:reduction}. Let ${\mathcal{F}_k}$ be the set of the trees selected in stage $k$. Only finitely many trees are selected, as $\mathbf P$ is finite.

Statement (ii) holds because $\cP_k\subset\cP^{(k)}$. For (i), let $P$ be a good tri-tile which is never selected. Then $P\in\cP^{(k)}$ for every $k$, so that $\mathsf s_1(\{P\};f_1)=0$, where $\{P\}$ is a tree with the top data $(\xi_P,I_P)$ of Lemma~\ref{l:convex}(iii). By Lemma~\ref{l:thinpointwise}, $\chi_{I_P,j_P}^{\frac16}\pi_{P_1}f_1=0$, and $\chi_{I_P,j_P}>0$ as $\eta>0$.

Stage $k$ consists of $2l_0$ selection passes. Their thresholds $\tau$ satisfy $\tau\geq C_22^{-l_0}\sigma_k\gtrsim2^{-k}\Theta$, and each of them starts from a collection whose signed size, for the sign of the pass, is at most $2\tau$. Hence Lemma~\ref{l:packing} applies to each pass. Let $\bT$ be the set of the trees selected by a pass with threshold $\tau$, and $N_{\bT}$ the counting function of their tops. By \eqref{e:bmo} with $u=f_1$, and by Lemma~\ref{l:counting}(i), applied with $g$ a suitable admissible multiple of $\tau^{-2}\M(|f_1|^2)$, and the maximal theorem in $L^\rho$,
\[
 \sum_{\substack{T\in\bT\\ I_T\subset I}}|I_T|\lesssim\frac{|I|}{\tau^2}\inf_I\M\big(|f_1|^2\big),\qquad
 \|N_{\bT}\|_\rho\lesssim\frac{\|f_1\|_{2\rho}^2}{\tau^2}\leq\frac1{\tau^2},
\]
for every interval $I$. If the sum on the left is not empty, then $I$ contains the interval of a good tri-tile, hence a point where $\M_2f_1\leq\Theta$, and $\inf_I\M(|f_1|^2)\leq\Theta^2$. Summing over the passes, we obtain (iii) and, as $\Theta\geq1$, $\|N_k\|_\rho\lesssim2^{2k}$. As $N_k$ is integer valued, $\|N_k\|_1\leq\|N_k\|_\rho^\rho$, which gives the second bound in (iv). The last bound follows from (iii) and Lemma~\ref{l:counting}(ii), as $|\{N_k>0\}|\leq\mathsf M_k$.

Finally, the passes of stage $k$ have thresholds $\tau\geq C_22^{-l_0}\sigma_k$, and select a tree $T\subset\cP_{\mathrm{good}}$ only if $\tau\leq\size_{1,\pm}(T;f_1)\leq C_2\mathsf s_1(\cP_{\mathrm{good}};f_1)$. Hence (v) holds with $c_0\coloneqq2^{-l_0}C_1$.
\end{proof}

\subsection{The forest estimate}\label{ss:forestproof}
Proposition~\ref{p:tree} applies only to convex trees, while the selection in the broad coordinates starts from the block, which is the difference of two convex collections and need not be convex, and neither need the trees selected from it. The following lemma splits the selected trees into convex ones. With it, the proof is the standard one, as in \cite{OT}*{Proposition~3.2} and \cite{DPT}*{Proposition~6.2}: the block is partitioned into trees according to the sizes of $f_2$ and $a$ at the levels $2^{-n}$, Proposition~\ref{p:tree} is applied to each tree, and the bound extends to $L^{p_\gamma,1}$ by the layer cake formula. For top data $(\xi,I)$, let $\mathbf P(\xi,I)$ be the maximal tree in $\mathbf P$ with top data $(\xi,I)$; the maximal tree with these top data in any collection is the intersection of the collection with $\mathbf P(\xi,I)$. By Lemma~\ref{l:convex}(iii), $\mathbf P(\xi,I)$ is downward closed, and $\mathbf P(\xi_P,I_P)=\{P'\in\mathbf P:P'\leq P\}$ for $P\in\mathbf P$.

\begin{lemma}\label{l:refinement}
Let $\mathcal K$ be a consecutive block with trees $\mathcal F$, let $\mathsf M\geq\sum_{T\in\mathcal F}|I_T|$, and let $u_2,u_3\in L^2(\R)\cap L^\infty(\R)$ with $\|u_2\|_2,\|u_3\|_2\leq1$. Let $n_0<n_1$ be integers such that $\mathsf s_2(\mathcal K;u_2)+\mathsf s_3(\mathcal K;u_3)\leq2^{-n_0}$. Then $\mathcal K$ is partitioned into convex trees,
\[
 \mathcal K=\bigsqcup_{n=n_0}^{n_1}\ \bigsqcup_{S\in\mathcal G_n}S,
\]
such that $\mathsf s_2(S;u_2)+\mathsf s_3(S;u_3)\lesssim2^{-n}$ for $S\in\mathcal G_n$, and
\[
 \sum_{S\in\mathcal G_n}|I_S|\lesssim2^{2n}\quad(n_0\leq n<n_1),\qquad \sum_{S\in\mathcal G_{n_1}}|I_S|\leq\mathsf M .
\]
\end{lemma}
\begin{proof}
Let $T_1,T_2,\ldots$ be the trees of the greedy selection process, starting from a convex collection $\cP$, of which $\mathcal K=T_{k_1}\cup\cdots\cup T_{k_2}$ is a consecutive block. By Lemma~\ref{l:convex}(i), the collections $\mathcal A\coloneqq\cP\setminus(T_1\cup\cdots\cup T_{k_1-1})$ and $\mathcal B\coloneqq\mathcal A\setminus\mathcal K$ are convex.

\subsubsection*{Splitting} Let $\mathcal N\supset\mathcal B$ be convex, and let $S\coloneqq(\mathcal N\setminus\mathcal B)\cap\mathbf P(\xi,I)$ be nonempty. Let $\mathcal V$ be the set of the maximal intervals among the $I_P$, $P\in S$, and for $V\in\mathcal V$ let $P_V\in S$ be the tri-tile with $I_{P_V}=V$, which is unique by Lemma~\ref{l:tree}(i). We claim that
\begin{equation}\label{e:split}
 S=\bigsqcup_{V\in\mathcal V}S_V,\qquad S_V\coloneqq\{P\in S:I_P\subset V\}=\mathcal N\cap\mathbf P(\xi_{P_V},V).
\end{equation}
Let $P\in S$ with $I_P\subsetneq V$. The intervals $\overline\omega_{P_i}$ and $\overline\omega_{(P_V)_{i'}}$ which contain $\overline\omega_{\xi,I}$ intersect, and $j_P>j_{P_V}$; Definition~\ref{d:model}\ref{i:gooddyadic} gives $\overline\omega_{(P_V)_i}\subset\overline\omega_{P_i}$, that is, $P\leq P_V$. Conversely, if $P\in\mathcal N$ and $P\leq P_V$, then $P\in\mathbf P(\xi,I)$, which is downward closed, and $P\notin\mathcal B$, otherwise $P_V\in\mathcal B$ by convexity. This proves \eqref{e:split}. Thus each $S_V$ is the maximal tree in $\mathcal N$ with top data $(\xi_{P_V},V)$, and, as the intervals of $\mathcal V$ are disjoint, removing the trees $S_V$ one at a time is a greedy selection process starting from $\mathcal N$, with final collection $\mathcal N\setminus S$. By Lemma~\ref{l:convex}(i), the trees $S_V$ and the collection $\mathcal N\setminus S\supset\mathcal B$ are convex. Moreover $\sum_{V\in\mathcal V}\ell(V)\leq\ell(I)$.

\subsubsection*{Levels \texorpdfstring{$n_0\leq n<n_1$}{n0 <= n < n1}} Let $\mathcal N_{n_0}\coloneqq\mathcal A$, so that $\mathcal K=\mathcal N_{n_0}\setminus\mathcal B$. Given a convex $\mathcal N_n\supset\mathcal B$ with $\mathsf s_2(\mathcal N_n\setminus\mathcal B;u_2)+\mathsf s_3(\mathcal N_n\setminus\mathcal B;u_3)\leq2^{-n}$, we run, starting from $\mathcal N_n\setminus\mathcal B$, the reduction steps of Definition~\ref{d:reduction} at level $2^{-n}$ with $(i,u)=(2,u_2)$ and then with $(i,u)=(3,u_3)$. Each selected tree is the maximal tree in the current collection, which has the form $\mathcal N\setminus\mathcal B$ with $\mathcal N\supset\mathcal B$ convex, and we replace it by the convex trees $S_V$ of \eqref{e:split}; by the splitting, the next collection has the same form. Let $\mathcal G_n$ be the set of the trees $S_V$ so obtained, and $\mathcal N_{n+1}\setminus\mathcal B$ the final collection. By \eqref{e:reduction}, and as the second step does not increase $\mathsf s_2$, we have $\mathsf s_2(\mathcal N_{n+1}\setminus\mathcal B;u_2)+\mathsf s_3(\mathcal N_{n+1}\setminus\mathcal B;u_3)\leq2^{-n-1}$. The sizes of the trees of $\mathcal G_n$ are at most those of $\mathcal N_n\setminus\mathcal B$. By Proposition~\ref{p:selection}, which applies to the collections $\mathcal N\setminus\mathcal B$ although they need not be convex, the total length of the tops of the selected trees, and hence $\sum_{S\in\mathcal G_n}|I_S|$, is $\lesssim2^{2n}(\|u_2\|_2^2+\|u_3\|_2^2)$.

\subsubsection*{Level \texorpdfstring{$n_1$}{n1}} Let $\mathcal K'\coloneqq\mathcal N_{n_1}\setminus\mathcal B$, and $T_k'\coloneqq\mathcal K'\cap T_k$ for $k_1\leq k\leq k_2$. Let $(\xi^{(k)},I^{(k)})$ be the top data of $T_k$, and \[\mathcal A_k\coloneqq\mathcal A\setminus(T_{k_1}\cup\cdots\cup T_{k-1}),\] so that $T_k=\mathcal A_k\cap\mathbf P(\xi^{(k)},I^{(k)})$. As $\mathcal N_{n_1}\subset\mathcal A$ and $\mathcal B\cap\mathcal K=\varnothing$,
\[
 \mathcal N_{n_1}\setminus(T_{k_1}'\cup\cdots\cup T_{k-1}')=\mathcal N_{n_1}\cap\mathcal A_k ,
\]
whose maximal tree with top data $(\xi^{(k)},I^{(k)})$ is $\mathcal N_{n_1}\cap T_k=T_k'$. Thus the nonempty $T_k'$ are the trees of a greedy selection process starting from the convex collection $\mathcal N_{n_1}$, hence convex. The lengths of their tops add up to at most $\mathsf M$, and their sizes are at most those of $\mathcal K'$. Let $\mathcal G_{n_1}$ be the set of the nonempty $T_k'$. As $\mathcal K'=\bigsqcup_kT_k'$, the lemma is proved.
\end{proof}

\begin{proof}[Proof of Proposition~\ref{p:forest}]
As $\mathcal K$ is finite, $\Lambda_{\mathcal K}(f_1,f_2,a)=\int_\R a\Psi$ for some $\Psi\in L^1(\R)\cap L^\infty(\R)$ and all $a$. By the layer cake formula $a=\int_0^\infty\sgn(a)\ind_{\{|a|>t\}}\,\d t$ and Fubini's theorem, as
\[
 \|a\|_{p_\gamma,1}=p_\gamma\int_0^\infty\big|\{|a|>t\}\big|^{\frac{1-\gamma}2}\,\d t,
\]
it suffices to show that
\begin{equation}\label{e:forestrestricted}
 |\Lambda_{\mathcal K}(f_1,f_2,a)|\lesssim\sigma\,\mathsf M^\gamma\,\mathsf A^{\frac{1-\gamma}2},\qquad\mathsf A\coloneqq|\{a\neq0\}|\in(0,\infty),
\end{equation}
whenever $|a|$ takes only the values $0$ and $1$. We apply Lemma~\ref{l:refinement} to
\[
 u_2\coloneqq f_2,\qquad u_3\coloneqq\mathsf A^{-\frac12}a,\qquad \|u_2\|_2\leq1,\qquad \|u_3\|_2=1,
\]
with $2^{-n_0}\simeq1+\mathsf A^{-\frac12}$, as allowed by Lemma~\ref{l:sizebounds}(ii), and $2^{2n_1}\simeq\mathsf M$. For $S\in\mathcal G_n$, by Lemmas~\ref{l:refinement} and~\ref{l:sizebounds}(ii),
\[
 \mathsf s_1(S;f_1)\leq\sigma,\qquad \mathsf s_2(S;u_2)\lesssim\min(1,2^{-n}),\qquad \mathsf s_3(S;u_3)\lesssim2^{-n},
\]
and Proposition~\ref{p:tree} with $\theta_2=\theta_3=1-\gamma$, as $\|u_2\|_\infty\leq1$ and $\|u_3\|_\infty=\mathsf A^{-\frac12}$, gives
\[
 |\Lambda_S(f_1,f_2,a)|=\mathsf A^{\frac12}\,|\Lambda_S(f_1,u_2,u_3)|\lesssim\sigma\,\mathsf A^{\frac{1-\gamma}2}\,|I_S|\min(1,2^{-n})^{1-\gamma}\,2^{-(1-\gamma)n}.
\]
Summing over $S\in\mathcal G_n$ by Lemma~\ref{l:refinement}, and then over $n_0\leq n\leq n_1$, we obtain, as $\mathsf M\geq1$,
\[
 \frac{|\Lambda_{\mathcal K}(f_1,f_2,a)|}{\sigma\,\mathsf A^{\frac{1-\gamma}2}}\lesssim\sum_{n\leq0}2^{(1+\gamma)n}+\sum_{0<n<n_1}2^{2\gamma n}+\mathsf M\,2^{-2(1-\gamma)n_1}\lesssim\mathsf M^\gamma ,
\]
which is \eqref{e:forestrestricted}.
\end{proof}

\subsection*{Declaration of generative AI and AI-assisted technologies
in the manuscript preparation process}
The author used Claude
(Anthropic) to assist in   improving the presentation and the proofs from the author's first full draft, in
checking the mathematical arguments, cross-references and citations,
and in preparing and editing the final \LaTeX{} source. The author reviewed
and edited the manuscript, independently verified the mathematical
arguments and references, and takes full responsibility for the
content of the article.

%%%%%%%%%%%%%%%%%%%%%%%%%%%%%%%%%%%%%%%%%%%%
% Appendix, added in December 2026
%%%%%%%%%%%%%%%%%%%%%%%%%%%%%%%%%%%%%%%%%%%%
 
\appendix
\section{Theorem~\texorpdfstring{\ref{t:main}}{A} from the two-scale estimates of Grafakos and Li}\label{a:GL}
\subsection{Context}
The main body of this paper was completed and submitted in October 2026. In December 2026, Grafakos and Li posted their work \cite{GL26} on the bilinear ball multiplier. In this appendix, written after the appearance of their paper, we use the two-scale estimates of \cite{GL26} to give a second proof of Theorem~\ref{t:main}.

The author claims no novelty for the observation that bounds for the bilinear disc multiplier imply uniform bounds for the bilinear Hilbert transforms. By approximating half-planes by translates and dilates of the disc, Grafakos and Li obtain these bounds in the local $L^2$ range in \cite{GL06}*{Section~1} and in the open Banach triangle in \cite{GL26}*{Corollary~1.7}. See also \cite{ST23}*{p.~2014} and, for the connection between convex sets and their tangent half-planes, \cite{FST24}*{Section~1}.

\subsection{The symbol estimates}
For the class of multipliers \eqref{e:symbol} we start from the direct proof for half-planes in \cite{GL26}*{Section~11.6}. Two observations are relevant to Theorem~\ref{t:main}. The coefficients of the forms of \cite{GL26}*{Theorem~4.2} are arbitrary bounded measurable functions of the frequency parameter and the scale. Thus one may use the Fourier expansion of \cite{GL26}*{Section~4.3} also for the symbols of \eqref{e:symbol}, with $\mathsf N=10$ independently of the exponents. Furthermore, in our case only one of the two inputs acts at the finer spatial scale. We may thus use the square estimate of \cite{GL26}*{(8.15)} for the third function, and sum over the spatial levels of the other broad coordinate alone. This gives the range $\frac23<p\leq1$, see \S\S\ref{ss:GLlocal}--\ref{ss:GLdistr}.

\label{ss:GLline}
Let $v$ satisfy \eqref{e:vnormal} and \eqref{e:degenerate}, and let $m$ satisfy \eqref{e:symbol} of order $\mathsf N=10$. Changing the sign of $v$ and interchanging the broad coordinates if necessary, we have, in the notation of \S\ref{s:intro},
\[
 v=v_\beta=\Big(1,\frac1\beta,-\frac{1+\beta}\beta\Big),\qquad
 2^{M_2}=\frac1\beta,\qquad 0<\beta\leq2^{-6}.
\]
Denote by $\iota$ the permutation thus made. We keep the names of the functions in \eqref{e:form}, so that $f_1,f_2$ are the inputs of $B_m$ and $f_3$ is the testing function. Thus $\iota(1)=1$ and the function in coordinate $a$ is $f_{\iota(a)}$.

As $|v_3|=\max_i|v_i|$, the independent coordinates of \S\ref{s:main} are now $\xi_1,\xi_2$. The number $\xi_3/v_3=\beta(\xi_1+\xi_2)/(1+\beta)$ lies between $\xi_1$ and $\beta\xi_2$. Consequently, writing $\Delta\coloneqq\xi_1-\beta\xi_2$, we have
\[
 d_v(\xi,\Gamma')=\inf_{u\in\R}\max_{1\leq i\leq3}\Big|\frac{\xi_i}{v_i}-u\Big|=\frac{|\Delta|}2 ,
\]
whence, by \eqref{e:symbol},
\begin{equation}\label{e:GLder}
 |\partial_1^i\partial_2^jm(\xi)|\lesssim \beta^j|\Delta|^{-i-j},\qquad i+j\leq10,\quad \xi\in\Gamma\setminus\Gamma'.
\end{equation}
We use a common dyadic scale for the two broad coordinates. Set
\[
 \kappa\coloneqq\lceil M_2\rceil,\qquad \delta\coloneqq2^{-\kappa},\qquad
 \delta\leq\beta<2\delta.
\]
Parametrize $\Gamma'$ by $\gamma(u)\coloneqq uv_\beta$ and let $u_*\coloneqq\beta\xi_2$. As in \cite{GL26}*{Section~11.6}, let $\vartheta,\rho$ be nonnegative smooth functions supported within $10^{-8}$ of $1,0$, respectively, with $\int_0^\infty\vartheta(s)\,\frac{\d s}s=\int_\R\rho=1$. For $\Delta\neq0$, integrating first in $u$ gives
\begin{equation}\label{e:GLresolution}
 m(\xi)=\sum_{\sigma=\pm1}\int_0^\infty\int_\R m(\xi)\vartheta(\sigma t\Delta)\rho(t(u-u_*))\,\d u\,\d t .
\end{equation}
For fixed $\sigma,u,t$ introduce the coordinates $z=(z_1,z_2)$ on $\Gamma$ given by
\[
 z_1\coloneqq t(\xi_1-u)-\sigma,\qquad z_2\coloneqq\delta t\Big(\xi_2-\frac u\beta\Big).
\]
The inverse map is
\[
 \xi(z)=\gamma(u)+\frac1t\Big(z_1+\sigma,\frac{z_2}{\delta},-z_1-\sigma-\frac{z_2}{\delta}\Big).
\]
As $t\Delta=z_1+\sigma-(\beta/\delta)z_2$ and $t(u-u_*)=-(\beta/\delta)z_2$, we may write \eqref{e:GLresolution} in the form
\begin{equation*}
 \tag{\theequation\ensuremath{{}^{\prime}}}\label{e:GLnormalized}
 \begin{aligned}
 m(\xi)&=\sum_{\sigma=\pm1}\int_0^\infty\int_\R
 m_{\sigma,u,t}\Big(t(\xi_1-u)-\sigma,\delta t\Big(\xi_2-\frac u\beta\Big)\Big)\,\d u\,\d t,\\
 m_{\sigma,u,t}(z_1,z_2)&\coloneqq m(\xi(z))\,
 \vartheta\Big(1+\sigma\Big(z_1-\frac\beta\delta z_2\Big)\Big)
 \rho\Big(-\frac\beta\delta z_2\Big).
 \end{aligned}
\end{equation*}
On the joint support of the two cutoffs $|\Delta|\simeq t^{-1}$ and $|z_i|<10^{-6}$, $i=1,2$. As $\partial_{z_1}=t^{-1}\partial_1$ and $\partial_{z_2}=(\delta t)^{-1}\partial_2$, \eqref{e:GLder} bounds $|\partial_{z_1}^i\partial_{z_2}^j[m(\xi(z))]|$ there by a constant times $(\beta/\delta)^j$, for $i+j\leq10$.

\subsection{Reduction to the forms of Grafakos and Li}\label{ss:GLmodel}
For fixed $\sigma,u,t$, expand $m_{\sigma,u,t}$ of \eqref{e:GLnormalized} in a Fourier series on $[-\frac12,\frac12]^2$. Suppressing $\sigma$ from the notation, write
\[
 a_{k,l}(u,t)\coloneqq\int_{[-\frac12,\frac12]^2}m_{\sigma,u,t}(z_1,z_2)
 e^{-2\pi i(kz_1+lz_2)}\,\d z_1\,\d z_2 .
\]
The coefficients satisfy
\[
 |a_{k,l}(u,t)|\leq C\langle k\rangle^{-5}\langle l\rangle^{-5},\qquad k,l\in\Z,\quad \langle k\rangle\coloneqq1+|k| ,
\]
by up to five integrations by parts in each variable. The constant is independent of $u,t,\beta$ and $\sigma$. Multiply the series by $\psi_1(z_1)\psi_2(z_2)$, where the smooth cutoffs $\psi_1,\psi_2$ equal one on $\{|z|\leq10^{-6}\}$ and vanish on $\{|z|>2\cdot10^{-6}\}$. This recovers $m_{\sigma,u,t}$ on the whole plane. On $\Gamma$ we have
\[
 z_3\coloneqq\delta t(\xi_3-\gamma_3(u))+\delta\sigma=-\delta z_1-z_2 .
\]
We may therefore insert $\psi_3(z_3)$, where the smooth cutoff $\psi_3$ equals one on $\{|z|\leq4\cdot10^{-6}\}$ and is supported in $\{|z|\leq2\cdot10^{-5}\}$. The functions
\[
 \varphi_1\coloneqq\langle k\rangle^{-3}\Mod_k\psi_1,\qquad
 \varphi_2\coloneqq\langle l\rangle^{-3}\Mod_l\psi_2,\qquad \varphi_3\coloneqq\psi_3
\]
have uniformly bounded $\mathcal C^3$ norms.

For a bounded interval $U$ and a finite interval $\mathcal J$ of integers, restrict the integration in \eqref{e:GLnormalized} to $u\in U$ and $2^{-j}\leq t<2^{1-j}$, $j\in\mathcal J$. Write $m_{\mathrm{tr}}$ for the resulting symbol in the original coordinates. For fixed $\sigma,k,l$, let
\[
 c(u,t)\coloneqq C^{-1}\langle k\rangle^5\langle l\rangle^5a_{k,l}(u,t)\ind_U(u),\qquad |c|\leq1 .
\]
As in \eqref{e:treecutoff}, we index the multipliers by the functions on which they act. Namely, $\pi_{u,t,\iota(a)}$ is the Fourier multiplier with symbol $\varphi_a(z_a)$ in the variable $\xi_a$. By Fourier inversion on $\Gamma$, $\Lambda_{m_{\mathrm{tr}}}$ is the sum, with coefficients $C\langle k\rangle^{-2}\langle l\rangle^{-2}$, of the forms
\begin{equation}\label{e:GLmodel}
 \Lambda(f_1,f_2,f_3)\coloneqq\sum_{j\in\mathcal J}\int_\R\int_{2^{-j}}^{2^{1-j}}\int_U
 c(u,t)\prod_{i=1}^3\pi_{u,t,i}f_i(x)\,\d u\,\d t\,\d x .
\end{equation}
In \eqref{e:GLnormalized} we have only changed the coordinates in which we expand the symbol. Both $\d u\,\d t$ and the measure $\d\xi$ in \eqref{e:form} are unchanged.

These are the forms of \cite{GL26}*{Theorem~4.2} for a single arc. Indeed, $\delta\gamma_2'=\delta/\beta\in(\frac12,1]$ and $-\delta\gamma_3'=\delta+\delta/\beta$ on $\R$. We may enlarge $U$ twice with successive margins $2\cdot10^5\,2^{\max\mathcal J}$, and the disjointness condition is vacuous. For $p>1$ the cited theorem, applied with the corresponding permutation of $p_1,p_2,p'$, followed by summation in $k,l$ and duality, gives Theorem~\ref{t:main} for $m_{\mathrm{tr}}$.

\subsection{A local estimate}\label{ss:GLlocal}
We prove the estimate for a sum of the forms \eqref{e:GLmodel} over a finite family of arcs $\nu$ as in \cite{GL26}*{Theorem~4.2}. Thus $\gamma_\nu,U_\nu,\mathcal J_\nu,\delta_\nu=2^{-\kappa_\nu}$, the coefficients and the multipliers are subject to the support, slope and separation hypotheses therein. The $\mathcal C^3$ norms of the $\varphi_i$ are uniformly bounded, so the normalization in \cite{GL26}*{(8.2)} costs a fixed factor. We keep $\iota$ fixed and still denote the form by $\Lambda$.

Recall from \S\ref{ss:frame} that $\mathcal D_j$ consists of the dyadic intervals of length $2^{-j}$. For fixed $\nu$, $j\in\mathcal J_\nu$ and $x\in\R$, let $L_i=L_i(x,j)$ be the dyadic interval containing $x$ associated with $f_i$, so that
\[
 L_1\in\mathcal D_j,\qquad L_2=L_3\in\mathcal D_{j+\kappa_\nu},\qquad L_2\subseteq L_1 .
\]
We take the intervals half-open. In the case of the line, $\ell(L_{\iota(a)})\simeq 2^{-j-M_a}$, $1\leq a\leq3$.

Let $\frac23<p\leq1$ and fix $1<r_i<p_i$, $i=1,2$, with
\[
 s\coloneqq\frac1{r_1}+\frac1{r_2}<\frac32 .
\]
Let $f_1,f_2\in\mathcal S(\R)$ be nonzero and $|f_3|\leq\ind_F$ for a nonempty bounded measurable set $F$. For an interval $I$, let
\[
 A_i(I)\coloneqq\inf_I\M_{r_i}f_i,\quad A_I\coloneqq A_1(I)A_2(I),\quad
 B_I\coloneqq\sup_{x\in F}\wchi_I(x)^{\frac12}
 =\Big(1+\frac{\dist(I,F)}{\ell(I)}\Big)^{-\frac12}.
\]
We claim that there is a $\frac12$-sparse collection $\mathcal S$ of dyadic intervals such that
\begin{equation}\label{e:GLlocal}
 |\Lambda(f_1,f_2,f_3)|\lesssim\sum_{I\in\mathcal S}|I|A_I B_I .
\end{equation}
Let $j_0\coloneqq\min_\nu\min\mathcal J_\nu$. For fixed exponents and dyadic grid, $\mathcal S$ depends only on $f_1,f_2$ and $j_0$. In particular, we use the same collection for all $F$ and all Fourier coefficients.

Start with $\mathcal D_{j_0}$. The children of $I$ are the maximal dyadic subintervals $R$ with $A_i(R)>CA_i(I)$ for some $i=1,2$. By \cite{GL26}*{(11.2)}, for $C$ large their total length is at most $\frac12|I|$. Iteration gives $\mathcal S$. Assign $L_1$ to the smallest $I\in\mathcal S$ containing it, as in \cite{GL26}*{Section~11.2}. Then $A_i(L_1)\leq CA_i(I)$ for $i=1,2$. However, $L_1$ may contain a child of $I$ and $L_2$ may lie in that child. Thus $A_2(L_2)$ still needs to be estimated, see \S\ref{ss:GLproof}.

\subsection{The selection for the third function}\label{ss:GLtest}
We use the notation for the top data of Definition~\ref{d:tree}. We recall what a tree covers in the model of \cite{GL26}*{Section~8.1}. Fix $i$ and a collection of admissible dyadic intervals for $f_i$. An index consists of an arc $\nu$, a scale $j\in\mathcal J_\nu$, parameters $2^{-j}\leq t<2^{1-j}$, $u\in U_\nu^{**}$, and an admissible interval $L_i$ at that scale. Here $U_\nu^{**}$ is the second enlargement of $U_\nu$ in \cite{GL26}*{Theorem~4.2}. A tree $T$ on the arc $\nu$ has top data $(\xi_T,I_T)$ with $I_T$ dyadic and $\xi_T=\gamma_\nu(u_T)$ on the extended arc. It covers precisely the indices on that arc for which
\[
 L_i\subseteq I_T,\qquad t|u-u_T|\leq10^4 .
\]
Thus the selection is made on the full set of admissible indices, including those where $c$ vanishes. For the line, $u_T=t_{\xi_T}$ in the notation of \S\ref{s:trees}. We record the correspondence with \cite{GL26}, where $b$ refers to the line of Section~11.6 therein.
\[
 \begin{array}{c|cccccc}
 \text{Grafakos--Li}& b & \beta_\nu&T&P_{a,u,t}&\mathcal T&(J_{\mathcal T},a_{\mathcal T})\\[2pt]
 \text{Here}&\beta&\delta_\nu=2^{-\kappa_\nu}&2^{-j}&\pi_{u,t,\iota(a)}&T&(I_T,u_T)
 \end{array}
\]

The following variant of \cite{GL26}*{Lemma~8.1} is the analogue of the weighted packing estimate \eqref{e:bmo} for the selection in the coordinate of $f_3$.
\begin{lemma}\label{l:GLtest}
Let $I$ be dyadic, $|f_3|\leq\ind_F$ and $\lambda>0$. Take any collection of dyadic subintervals of $I$ as the admissible intervals for $f_3$. There is a finite family $\bT$ of trees for which assertions {\rm(1), (2)} of \cite{GL26}*{Lemma~8.1} hold on the uncovered indices, and
\begin{equation}\label{e:GLpack}
 \frac{\lambda^2}{|K|}\sum_{\substack{T\in\bT\\I_T\subseteq K}}|I_T|
 \lesssim B_I^2,\qquad K\subseteq I\text{ dyadic}.
\end{equation}
The top intervals lie in $I$ and are counted with multiplicity.
\end{lemma}
\begin{proof}
Run the two selections of \cite{GL26}*{Section~8}, one for each sign. The hypothesis on the infimum of the maximal function first enters in \cite{GL26}*{(8.12)}. As in \S\ref{ss:packing}, we localize the estimate for the functions witnessing the selection.

Let $\bT'$ be a nonempty finite initial segment of either selection. Choose a dyadic $K\subseteq I$ maximizing $\mathsf S(K)/|K|$, where
\[
 \mathsf S(K)\coloneqq\sum_{\substack{T\in\bT'\\I_T\subseteq K}}|I_T|.
\]
Write $w_K(x)\coloneqq1+i(x-c_K)/\ell(K)$, with $c_K$ the center of $K$. For the trees in this sum let $G$ be the function of Step~4 of the proof of \cite{GL26}*{Lemma~8.1}. Write $G=w_K h$, so that $h$ is the same sum with each $w_K\psi_P$ replaced by $\psi_P$. By \cite{GL26}*{(8.14)--(8.15)},
\[
 \lambda^2\mathsf S(K)\leq|\langle f_3,h\rangle|,\qquad
 \|\wchi_K^{-1}h\|_2\simeq\|G\|_2\lesssim\lambda\mathsf S(K)^{\frac12}.
\]
Indeed, $\langle f_3/\overline{w_K},G\rangle=\langle f_3,h\rangle$, and the square estimate (8.15) uses the separation of Step~3 and the decay of the weighted packets in (8.13), independently of (8.12). Hence, by Cauchy--Schwarz,
\[
 \frac{\lambda^2\mathsf S(K)}{|K|}
 \lesssim\av{f_3}{2,K,+1}^2\leq\av{\ind_F}{2,K,+1}^2
 \lesssim B_K^2\leq B_I^2 .
\]
For the penultimate inequality, use $\wchi_K\simeq|w_K|^{-1}$ and integrate over $|x-c_K|\geq\dist(K,F)$. This proves \eqref{e:GLpack} for every initial segment, without the higher moment estimate of Step~5.

Each top contains an admissible interval of length at least the smallest spatial scale of the finite model. Thus \eqref{e:GLpack} with $K=I$ implies termination. Step~1 now gives both assertions on the uncovered indices. Plancherel applies since $f_3\in L^2(\R)$. Moreover $\widehat f_3$ is smooth, so $\pi_{u,t,3}f_3$ is Schwartz for the smooth multipliers of \S\ref{ss:GLmodel}, uniformly in $u,t$ for each fixed model.
\end{proof}

\subsection{Proof of the local estimate}\label{ss:GLproof}
Fix $I\in\mathcal S$ and abbreviate $A_i\coloneqq A_i(I)$, $i=1,2$. We give the changes to \cite{GL26}*{Sections~9--11}.

\subsubsection*{Spatial levels.}
For $f_1$ take as admissible the intervals $L_1$ assigned to $I$, so that $A_1(L_1)\leq CA_1$. To estimate $A_2(L_2)$, put
\[
 D(L)\coloneqq\Big(\frac{A_2(L)}{CA_2}\Big)^{r_2},\qquad L\subseteq I\text{ dyadic}.
\]
Say that $L$ has level zero if $D(L)\leq1$ and level $n\geq1$ if $2^{n-1}<D(L)\leq2^n$. Let $\mathcal R_0\coloneqq\{I\}$ and, for $n\geq1$, let $\mathcal R_n$ consist of the maximal dyadic subintervals $R$ of $I$ with $D(R)>2^{n-1}$. These intervals are pairwise disjoint at each level, and by \cite{GL26}*{(11.2)}
\[
 \Omega_n\coloneqq\bigcup_{R\in\mathcal R_n}R,\qquad
 |\Omega_n|\lesssim 2^{-n}|I|.
\]
On each $R\in\mathcal R_n$ take as admissible for both $f_2$ and $f_3$ the dyadic subintervals of $R$ of level $n$. Thus $A_2(L_2)\leq CA_2 2^{n/r_2}$, while Lemma~\ref{l:GLtest} applies to $f_3$ with $B_R\leq B_I$.

We make this restriction on $L_2=L_3$ before intersecting with the condition on $L_1$. For fixed $x,\nu$, the $j$ for which $L_1$ is assigned to $I$ are consecutive. The same holds for the $j$ for which $L_2$ has level $n$, by monotonicity of $D$ along a chain. Their intersection is thus an interval of scales, possibly empty. For fixed $\nu,j$, both conditions are constant on the intervals of $\mathcal D_{j+\kappa_\nu}$. These are the spatial hypotheses of \cite{GL26}*{Lemma~9.1 and Section~10}.

\subsubsection*{Selection levels.}
Set $q_3\coloneqq2$. For $i=1,2$ take $1<d_i<\min(2,r_i)$ and $q_i>d_i'$ so that $\sum_{i=1}^3\frac1{q_i}>1$. This is possible, as
\[
 \sum_{i=1}^2\min\Big(\frac12,1-\frac1{r_i}\Big)>\frac12
\]
by $s<\frac32$ if $r_1,r_2\leq2$, and by $r_i>1$ otherwise. Write
\[
 (H_1,H_2,H_3)\coloneqq(CA_1,CA_2 2^{n/r_2},B_I),\qquad
 \lambda_{i,m}\coloneqq C_i H_i 2^{-m-1},\qquad m\geq-1 .
\]
At threshold $\lambda_{i,m}$ apply \cite{GL26}*{Lemma~8.1} for $i=1,2$ and Lemma~\ref{l:GLtest} for $i=3$. The initial interval is $I$ for $i=1$, and we make a separate selection on each $R\in\mathcal R_n$ for $i=2,3$. In each case the Carleson constant of the tops is $\lesssim C_i^{-q_i}2^{q_i(m+1)}$ on the initial interval. For $i=2,3$ the same bound holds on $I$ by disjointness of the $R$.

Let $\bT_{i,m}$ consist of all trees selected for $f_i$ through level $m$, with repetitions. Taking $C_i$ sufficiently large and summing the geometric series gives
\[
 \frac1{|K|}\sum_{\substack{T\in\bT_{i,m}\\I_T\subseteq K}}|I_T|
 \leq 2^{q_im},\qquad K\subseteq I\text{ dyadic}.
\]
Taking $K=I_T$ shows in particular that $\bT_{i,-1}$ is empty. An index has level $m\geq0$ if it is covered by $\bT_{i,m}$ for the first time at $m$. It is uncovered at threshold $\lambda_{i,m-1}=2\lambda_{i,m}$, so both uncovered-index estimates hold at this threshold. Indices never covered have zero packet value by the first of these estimates. This justifies the use of $q_3=2$ in \cite{GL26}*{Section~9}. Indeed, only the bound for the tops and the two uncovered-index estimates are used there, see also \cite{GL26}*{Remark~9.2}.

\subsubsection*{Summation over the trees.}
Choose $w>4$ so large that
\[
 \alpha_i\coloneqq\frac1{q_i}-\frac1w>0,\qquad
 a\coloneqq\sum_{i=1}^3\alpha_i>1,\qquad
 1-\frac2w>\frac1{r_2}.
\]
Fix the three selection levels $\vec m=(m_1,m_2,m_3)$ and write
\[
 \bT_i\coloneqq\bT_{i,m_i},\qquad \Xi_i\coloneqq2^{q_im_i},\qquad \lambda_i\coloneqq\lambda_{i,m_i}.
\]
The majorants of \cite{GL26}*{Lemma~9.1} satisfy, by (9.2) therein,
\[
 \|W_1\|_{L^w(I)}\lesssim\lambda_1(\Xi_1|I|)^{\frac1w},\qquad
 \|W_i\|_{L^w(I)}\lesssim\lambda_i(\Xi_i|\Omega_n|)^{\frac1w},\quad i=2,3 .
\]
For $i=2,3$ we have summed the $w$-th powers over $R\in\mathcal R_n$.

Denote by $\Lambda_{I,n,\vec m}$ the part of $\Lambda$ at the fixed levels. Fix any $i\in\{1,2,3\}$ and assign each index to the first tree covering it in a fixed enumeration of $\bT_i$. The spatial projection of the part assigned to $T$ lies in $\Omega_n\cap I_T$. Thus the estimate for one tree \cite{GL26}*{(10.1)}, summed over $T\in\bT_i$, gives
\[
 |\Lambda_{I,n,\vec m}|\lesssim\int_{\Omega_n} Y_i\prod_{k=1}^3 W_k,\qquad
 Y_i\coloneqq\sum_{T\in\bT_i}\ind_{I_T}(1+N_T),
\]
where $N_T$ is the function in that estimate, with $\av{N_T}{2w,I_T}\lesssim_w 1$.

We recall the deduction of \cite{GL26}*{(11.5)} in our notation. By the packing bound for $\bT_i$ and Lemma~\ref{l:counting}{\rm(ii)}, the counting function of the tops satisfies
\[
 N_{\bT_i}\coloneqq\sum_{T\in\bT_i}\ind_{I_T},\qquad
 \|N_{\bT_i}\|_w\lesssim\Xi_i|I|^{\frac1w}.
\]
For $h\geq0$ and $d\coloneqq(2w)'<w'$, H\"older's inequality gives
\[
 \int_I Y_i h\lesssim\sum_{T\in\bT_i}|I_T|\av{h}{d,I_T}
 \leq\int_I N_{\bT_i}\M_d h\lesssim\Xi_i|I|^{\frac1w}\|h\|_{w'} .
\]
Hence $\|Y_i\|_{L^w(I)}\lesssim\Xi_i|I|^{1/w}$. The $W_k$ are independent of the choice of $i$. Applying H\"older's inequality on $\Omega_n$ and taking the minimum in $i$ gives
\[
 \begin{split}
 |\Lambda_{I,n,\vec m}|
 &\lesssim |I|2^{-n(1-\frac2w)}\min_i\Xi_i\prod_{k=1}^3\lambda_k\Xi_k^{\frac1w}\\
 &\lesssim |I|A_I B_I\,2^{-n(1-\frac2w-\frac1{r_2})}
 \prod_{k=1}^3\Xi_k^{-\alpha_k(1-\frac1a)} ,
 \end{split}
\]
as $\min_i\Xi_i\leq\prod_k\Xi_k^{\alpha_k/a}$. Summing first in $\vec m$, then in $n$ and $I$, proves \eqref{e:GLlocal}.

If $f_3$ were in the thin coordinate, both inputs would enter $D$ in this argument. Summability in $n$ would require $1-\frac2w>\frac1{r_1}+\frac1{r_2}$, which is impossible for $p\leq1$, compare \cite{GL26}*{Remark~1.8 and (11.6)}.

\subsection{The distribution function}\label{ss:GLdistr}
We show that \eqref{e:GLlocal} implies the strong estimate of Theorem~\ref{t:main} for any locally integrable $g$ satisfying
\begin{equation}\label{e:GLpair}
 \Big|\int_\R g f_3\Big|\lesssim\sum_{I\in\mathcal S}|I|A_I B_I,\qquad |f_3|\leq\ind_F ,
\end{equation}
with the same $\mathcal S$ for all bounded measurable $F$. For $g=B_{m_{\mathrm{tr}}}(f_1,f_2)$, the Fourier inversion in \S\ref{ss:GLmodel} holds also for these $f_3$, by absolute convergence at fixed truncation. Thus \eqref{e:GLpair} follows by summing \eqref{e:GLlocal} in the two signs and the Fourier coefficients, before taking the $L^p$ quasi-norm.

Write $V\coloneqq(\M_{r_1}f_1)(\M_{r_2}f_2)$. As $A_I\leq V$ on $I$ and the sets obtained by removing the children from each $I$ are pairwise disjoint, we have
\begin{equation}\label{e:GLsparse}
 \sum_{I\in\mathcal S}|I|A_I^p\leq2\|V\|_p^p\lesssim\|f_1\|_{p_1}^p\|f_2\|_{p_2}^p
\end{equation}
by H\"older's inequality and the maximal theorem. For $p=1$, test \eqref{e:GLpair} against the conjugate phase of $g$ on $[-R,R]$, use $B_I\leq1$ and let $R\to\infty$.

Suppose $\frac23<p<1$. For $\alpha,R>0$ take
\[
 F\coloneqq\{|g|>\alpha\}\cap\{V\leq\alpha\}\cap[-R,R],\qquad
 f_3\coloneqq\ind_F\frac{\overline g}{|g|},
\]
where the quotient is taken to be zero off $F$. If $F\neq\varnothing$, for each $I$ choose $y\in F$ with $\wchi_I(y)\geq\frac12 B_I^2$. There is an interval $K$ containing $I$ and $y$ with $\ell(K)\lesssim B_I^{-2}\ell(I)$. By \cite{GL26}*{(11.2)},
\[
 A_i(I)\lesssim\Big(\frac{\ell(K)}{\ell(I)}\Big)^{\frac1{r_i}}\M_{r_i}f_i(y).
\]
Indeed, if $\frac12A_i(I)>4\M_{r_i}f_i(y)$ we apply the local weak type estimate on $K$ at height $\frac12A_i(I)$, observing that the level set contains $I$. Otherwise the inequality is immediate. Consequently $A_I\lesssim B_I^{-2s}\alpha$, whence
\[
 B_I\lesssim\min\Big\{1,\Big(\frac\alpha{A_I}\Big)^\tau\Big\},\qquad
 \tau\coloneqq\frac1{2s}>\frac13>1-p .
\]
We use this estimate in \eqref{e:GLpair} to bound $\alpha|F|\leq\int_F|g|$, the case $F=\varnothing$ being immediate. Letting $R\to\infty$, we obtain
\[
 \alpha|\{|g|>\alpha\}|\leq\alpha|\{V>\alpha\}|+
 C\sum_{I\in\mathcal S}|I|A_I\min\Big\{1,\Big(\frac\alpha{A_I}\Big)^\tau\Big\}.
\]
The collection $\mathcal S$ is independent of $\alpha$. Multiply by $\alpha^{p-2}$, integrate and apply Tonelli, using for $A>0$
\[
 \int_0^\infty\alpha^{p-2}A\min\Big\{1,\Big(\frac\alpha A\Big)^\tau\Big\}\,\d\alpha=A^p\Big(\frac1{p+\tau-1}+\frac1{1-p}\Big) .
\]
The layer cake formula and \eqref{e:GLsparse} give $\|g\|_p\lesssim\|f_1\|_{p_1}\|f_2\|_{p_2}$.

We have thus proved the bound for $B_{m_{\mathrm{tr}}}$ in the full range of Theorem~\ref{t:main}. Let the truncations exhaust $\R\times(0,\infty)$. The cutoffs in \eqref{e:GLresolution} are nonnegative, so that $|m_{\mathrm{tr}}|\leq|m|$ and $m_{\mathrm{tr}}\to m$ off $\Gamma'$. For Schwartz inputs, dominated convergence in frequency gives pointwise convergence of the outputs. Fatou's lemma concludes the proof.

\subsection*{Declaration of generative AI and AI-assisted technologies in the preparation of this appendix}
The author was aware of the possibility of deriving uniform estimates for bilinear multipliers singular along a line from estimates for the disc multiplier, compare \cite{GL06}, or suitable variants. This appendix was then written by generative AI under the author's direction. ChatGPT (OpenAI) was used to write the local estimate \eqref{e:GLlocal} and the distribution function argument of \S\ref{ss:GLdistr}, to write the first draft of the appendix and to check and revise the argument against \cite{GL26}. Claude (Anthropic) was used to check the proofs and to edit the text and the \LaTeX{} source. The author takes all responsibility for the content of this appendix. The use of AI in the main text  is described at the end of \S\ref{a:standard}.

\bibliographystyle{plain}
\bibliography{UnifMultipliers}
\end{document}